\documentclass[11pt,a4paper]{article}
\usepackage[margin=25mm,headheight=14pt,headsep=15pt]{geometry}
\usepackage[T1]{fontenc}
\usepackage{lmodern}
\usepackage{amsmath,amssymb,amsthm,mathtools,bm,mathrsfs}
\usepackage{microtype,booktabs,array,graphicx,placeins}
\usepackage{algorithm,algpseudocode}
\usepackage[font=small,labelfont=bf,labelsep=period]{caption}
\usepackage[numbers,sort&compress]{natbib}

\usepackage{xcolor}
\definecolor{linkblue}{RGB}{22,66,112}
\usepackage{hyperref}
\usepackage{bookmark}
\hypersetup{
  colorlinks=true,allcolors=linkblue,bookmarksnumbered=true,
  bookmarksopen=true,bookmarksopenlevel=1,
  pdftitle={Uniform Error Expansions to Arbitrary Order for Vectorial Lattice Boltzmann Approximations of the Incompressible Navier--Stokes Equations},
  pdfauthor={Bangwei She, Yuyang Xu, and Jin Zhao}
}
\providecommand{\doi}[1]{\url{https://doi.org/#1}}

\newtheorem{theorem}{Theorem}[section]
\newtheorem{lemma}[theorem]{Lemma}
\newtheorem{proposition}[theorem]{Proposition}
\newtheorem{corollary}[theorem]{Corollary}
\theoremstyle{remark}
\newtheorem{remark}[theorem]{Remark}
\numberwithin{equation}{section}
\numberwithin{algorithm}{section}

\newcommand{\norm}[1]{\left\lVert#1\right\rVert}
\newcommand{\mean}[1]{\langle#1\rangle}
\newcommand{\PP}{\mathcal{P}_{\mathrm L}}
\newcommand{\Id}{\mathcal{I}}
\newcommand{\JJ}{\mathcal{J}}
\newcommand{\pressure}{p_{\mathrm{NS}}}
\DeclareMathOperator{\diag}{diag}
\DeclareMathOperator{\coeff}{coeff}

\title{\bfseries Uniform Error Expansions to Arbitrary Order\\
  for Vectorial Lattice Boltzmann Approximations\\
  of the Incompressible Navier--Stokes Equations}
\author{Bangwei She\thanks{Academy for Multidisciplinary Studies, Capital Normal University, Beijing 100048, China.}
\and Yuyang Xu\thanks{School of Mathematical Sciences, Capital Normal University, Beijing 100048, China.}
\and Jin Zhao\thanks{Corresponding author. Academy for Multidisciplinary Studies, Capital Normal University, Beijing 100048, China (\href{mailto:zjin@cnu.edu.cn}{\nolinkurl{zjin@cnu.edu.cn}}).}}
\date{}
\begin{document}
\maketitle
\bookmark[page=1,level=0]{Main article}
\begin{abstract}
In this paper, we prove that vectorial lattice Boltzmann schemes with compatible initialization admit uniform asymptotic expansions of the velocity and pressure errors to any prescribed finite order. We analyze the D2N5 and D3N7 models under diffusive scaling for smooth periodic solutions of the incompressible Navier–Stokes equations. The compatible initial populations are constructed from the initial velocity, the initial force, and finitely many time derivatives of the force at \(t=0\). The construction requires only spatial differentiation and periodic Poisson solves, without integrating the corrector equations in time. For each fixed integer \(r\geq 0\), truncating the initial population expansion at degree \(2r+3\) in the mesh width \(h\) yields expansions of both errors in even powers of \(h\) through \(h^{2r}\), with grid-independent coefficients. Under explicit conditions on the relaxation rates, a nonlinear stability estimate bounds both remainders by \(C_r h^{2r+2}\) in the discrete \(L^2\) norm uniformly over all time levels in \([0,T]\). Richardson extrapolation on \(r+1\) grids with fixed, distinct positive integer refinement factors therefore yields \(O(h^{2r+2})\) errors in both fields at common time levels. For equilibrium initialization from the exact initial fields, we also prove sharp error bounds of \(O(h^2)\) for velocity and \(O(h)\) for pressure.

\smallskip
{\raggedright
\mbox{Richardson extrapolation}\par}

\end{abstract}

\section{Introduction}\label{sec:introduction}
We study vectorial lattice Boltzmann approximations of incompressible flow on
the unit torus \(\mathbb T^d=(\mathbb R/\mathbb Z)^d\), \(d=2,3\). The velocity
\(\bm v\) and pressure \(\pressure\) solve
\begin{equation}\label{eq:NS}
 \nabla\cdot\bm v=0,\qquad
 \partial_t\bm v+\nabla\cdot(\bm v\bm v^\top)+\nabla\pressure
       =\nu\Delta\bm v+\bm F,\qquad \bm v(0)=\bm v^0.
\end{equation}
We fix a kinematic viscosity \(\nu>0\), a smooth divergence-free initial
velocity \(\bm v^0\), and a smooth force \(\bm F\). We assume a smooth solution
on \([0,T]\) and normalize \(\mean{\pressure(t)}=0\), where brackets denote
the spatial mean.

The vectorial lattice Boltzmann method advances vector-valued populations
by collision and streaming. We consider the five-velocity model in two
dimensions (D2N5) and the seven-velocity model in three dimensions (D3N7).
With \(N\) nodes in each direction and mesh width \(h=1/N\), the density \(\rho_h\)
and scaled momentum \(\bm q_h\) give the velocity \(\bm u_h=\bm q_h/(h\rho_h)\)
and pressure \(p_h=(\rho_h-1)/h^2\). A common choice is to initialize the
populations at equilibrium~\cite{carfora,areg-vlbm}. Even when the initial
velocity and pressure are exact, the pressure error can have a leading term
\(hA(t,\bm x)\sin(kt/h)\) with smooth \(A\) and fixed \(k\)
(see Proposition~\ref{prop:equilibrium-acoustic-sharpness}).
Richardson extrapolation need not cancel this term.

Let \(\Id_h\) denote restriction to the periodic grid
\(\Lambda_h=(h\mathbb Z/\mathbb Z)^d\). For scalar or vector grid functions,
with \(|\cdot|\) the Euclidean norm, set
\begin{equation}\label{eq:gridnorm}
 \|z\|_h^2=h^d\sum_{x\in\Lambda_h}|z(x)|^2.
\end{equation}
Write \(U_0=(\bm v,\pressure)\) and \(U_h^n=(\bm u_h^n,p_h^n)\) at times
\(t_n=n\alpha h^2\), \(n\ge0\), with fixed \(\alpha>0\). Under the parameter
assumptions of Theorem~\ref{thm:finite}, for each integer \(m\ge0\) we
construct initial populations and grid-independent correctors
\(U_r=(\bm u_r,p_r)\) such that, for some constant \(C_m\) and all
sufficiently small \(h\),
\begin{equation}\label{eq:intro-expansion}
 \max_{t_n\le T}\left\|U_h^n-\Id_h
       \left(U_0(t_n)+\sum_{r=1}^m h^{2r}U_r(t_n)\right)\right\|_h
 \le C_mh^{2m+2}.
\end{equation}
To obtain \eqref{eq:intro-expansion}, we expand the populations in powers
of \(h\) and match their moments order by order to the corresponding
coefficients of the density and scaled momentum. Computing the initial
populations requires spatial derivatives of \(\bm v^0\), the force and its
time derivatives at \(t=0\), and finitely many periodic Poisson solves.
The resulting initial velocity and pressure may differ from the exact
initial fields by \(O(h^2)\). These corrections enforce compatibility with
the collision--streaming recurrence. The velocity correctors need not be
divergence free.

Since the coefficients in \eqref{eq:intro-expansion} are common to all grids,
we can take \(m=r\) for any fixed integer \(r\ge0\) and cancel the first \(r\)
error terms by Richardson extrapolation~\cite{richardson-gaunt}. This gives
\(O(h^{2r+2})\) errors in both velocity and pressure.

Our proof follows Strang's approach to nonlinear stability~\cite{strang-nonlinear}.
Junk and Yang~\cite{junk-yang-asymptotic} developed asymptotic expansions
for finite difference schemes. Related kinetic analyses use Hilbert
expansions~\cite{elton-convergence}, diffusive limits~\cite{junk-yong-limit},
weighted linearized stability estimates~\cite{weighted}, and Maxwell
iteration~\cite{maxwell}.

For lattice Boltzmann schemes with scalar populations, Junk, Klar, and
Luo~\cite[Section~6]{jkl} observed fourth-order convergence of velocity
and pressure after two-grid Richardson extrapolation in a Taylor-vortex
test modified to suppress initial layers. For periodic flows with prepared
data, Junk and Yang~\cite[Section~3.2, Theorems~4--5]{junk-yang} proved
second-order convergence of both fields. As their analysis shows, recovering
velocity and pressure amplifies population error bounds by factors of
order \(h^{-1}\) and \(h^{-2}\), respectively.
Lallemand et al.~\cite[Section~4]{lallemand-nearly} used a comparison
expansion two degrees higher than the initial population expansion.
Under suitable symmetry and initialization assumptions, they derived
even-power expansions of the scaled moments and a fourth-order
extrapolation on two grids.

For incompressible flow, Carfora and Natalini~\cite{carfora} studied a
five-velocity model in two dimensions and Zhao and Zhang~\cite{d3n7}
a seven-velocity model in three dimensions. Related vectorial
discretizations include those in~\cite{bouchut-fvs,srt,vector-fd}.
Aregba-Driollet et al.~\cite{areg-vlbm}
derived formal second-order consistency and, under convexity assumptions,
a discrete entropy inequality for equilibrium data and a common relaxation
rate in \((0,1]\). Dellar~\cite{dellar} assigned distinct relaxation times
to the symmetric and antisymmetric parts of the momentum flux and
constructed consistent initial data for that flux.

The two-relaxation-time (TRT) collision used here~\cite{ginzburg-trt}
relaxes the even and odd parts of the nonequilibrium populations under
direction reversal at rates \(s_+\) and \(s_-\), respectively.
For scalar conservation laws, Aregba-Driollet and
Bellotti~\cite{areg-bellotti-trt} proved convergence of monotone TRT
schemes. Dellar~\cite{dellar-mhd-trt} applied the even--odd splitting to
vector-valued magnetic distributions in magnetohydrodynamics and
derived a two-step recurrence for the magnetic field when \(s_++s_-=2\).
For this complementary TRT (CTRT) choice~\cite[Eq.~(97)]{xu-zhang-zhao-mrt},
Zhao~\cite{trt-power} proved power stability of the vectorial scheme
linearized at rest. We control the nonlinear error by collision dissipation
for an interval of \(s_+\) at fixed \(s_-\) and by the centered-difference
estimate in Lemma~\ref{lem:otrt-kernel} for CTRT.

Van Leemput et al.~\cite{smooth-init} used backward extrapolation to
obtain a smooth start. Huang et al.~\cite{initial} prepared macroscopic
data for second-order accuracy in velocity and pressure.
Bellotti~\cite{bellotti} studied initialization for linear schemes with
one conserved moment using modified equations and discrete observability.
For the D2N5 and D3N7 models, we construct initial populations from data
at \(t=0\) without integrating the corrector equations in time.
The nonlinear estimates then give the uniform remainder
in \eqref{eq:intro-expansion} for every fixed \(m\).

Sections~\ref{sec:scheme}--\ref{sec:expansions} construct compatible initial data
and establish nonlinear stability, uniform error expansions, and the Richardson
extrapolation estimate. Section~\ref{sec:numerics} tests these results.
The supplementary material follows the references and contains additional
derivations and numerical results.

Unless stated otherwise, constants may depend on the expansion order, the
coefficient bounds, \(T\), and the fixed scheme parameters. The energy
estimate in Section~\ref{sec:splus-dissipation} also depends on the kinetic
dissipation constant.

\section{The vectorial scheme and compatible initialization}\label{sec:scheme}
\subsection{The periodic scheme and physical variables}\label{sec:block-operators}
For \(d=2,3\), let \(\bm e_0=0\) and \(\bm e_{\pm i}=\pm\bm e_i\), where
\(\bm e_i\) is the \(i\)th coordinate vector, \(1\le i\le d\). Each
\(\bm f_i\in\mathbb R^{d+1}\) has one density and \(d\) scaled-momentum
components. We use the D2N5 and D3N7 models of~\cite{carfora,srt,d3n7}
with the TRT splitting of~\cite{ginzburg-trt}.

Let \(a\) be the equilibrium weight in each moving direction. We assume
\(0<\alpha<2a<1/d\) and \(0<s_\pm<2\). Section~\ref{sec:main-result}
specifies the additional restrictions used in the stability analysis.
For \(\bm w=(\rho,\bm q^\top)^\top\), \(\rho>0\), the equilibria and coordinate fluxes \(\bm A_i\) are
\begin{equation}\label{eq:equilibrium}
\begin{aligned}
 \bm M_{\pm i}(\bm w)&=a\bm w\pm\frac\alpha2\bm A_i(\bm w),\qquad
 \bm M_0(\bm w)=(1-2da)\bm w,\\
 \bm A_i(\bm w)&=(q_i,(q_i\bm q/\rho+(\rho-1)\bm e_i)^\top)^\top.
\end{aligned}
\end{equation}
Here \(q_i\) denotes the \(i\)th component of \(\bm q\). The numerical fields are
\begin{equation}\label{eq:recovery}
 \bm w_h=\sum_{i=-d}^{d}\bm f_i=(\rho_h,\bm q_h^\top)^\top,\qquad
 \bm u_h=\frac{\bm q_h}{h\rho_h},\qquad p_h=\frac{\rho_h-1}{h^2}.
\end{equation}
Stack all populations and equilibria in direction order \((0,1,-1,\ldots,d,-d)\)
to form \(\bm f\) and \(\bm M(\bm w)\). The moment map \(\mathcal M\) and
direction reversal \(\JJ\) act on the stacked populations as follows.
\begin{equation}\label{eq:stacked-populations}
 \bm f=(\bm f_0^\top,\bm f_1^\top,\bm f_{-1}^\top,\ldots)^\top,\quad
 \mathcal M=\bm1_{2d+1}^\top\otimes I_{d+1},\quad
 (\JJ\bm f)_i=\bm f_{-i}.
\end{equation}
Here \(\bm1_{2d+1}\) is the vector of ones, \(\otimes\) the Kronecker product,
and \(\Id\) the identity. In terms of the projections \(\mathcal P_\pm\) onto
the even and odd parts under reversal, the collision operator \(\mathcal C\) and its inverse satisfy
\begin{equation}\label{eq:collision}
 \mathcal P_\pm=(\Id\pm\JJ)/2,\quad
 \mathcal C^{\pm1}=s_+^{\pm1}\mathcal P_++s_-^{\pm1}\mathcal P_-,\quad
 \sigma_\pm=s_\pm^{-1}-\tfrac12.
\end{equation}
The prescribed force \(\bm F\) is independent of the populations and acts only
in the rest direction. Its scaled source is
\begin{equation}\label{eq:scaled-force}
 \bm S=h\bm S_{[1]},\qquad
 (\bm S_{[1]})_0=(0,\bm F^\top)^\top,\qquad
 (\bm S_{[1]})_{\pm i}=0.
\end{equation}
For grid populations \(\bm f^n=\bm f_h^n\) at time \(t_n\), collision with
the source at \(t_n\) followed by periodic streaming gives
\begin{equation}\label{eq:scaling}
\begin{aligned}
 &\delta t=\alpha h^2,\quad t_n=n\delta t,\qquad
 (\mathcal T_h\bm f)_i(\bm x)=\bm f_i(\bm x-h\bm e_i),\\
 &\bm f^{n+1}=\mathcal U_h^n(\bm f^n)
 =\mathcal T_h\{(\Id-\mathcal C)\bm f^n
       +\mathcal C\bm M(\mathcal M\bm f^n)+\alpha h^3\bm S_{[1]}(t_n)\}.
\end{aligned}
\end{equation}
Since \(\mathcal M\bm M(\bm w)=\bm w\) and \(\mathcal M\mathcal C=s_+\mathcal M\),
relaxation preserves density and scaled momentum at each node. Before
streaming, the source leaves the density unchanged and adds
\(\delta t\,\bm F\) to the physical momentum \(\bm q/h=\rho\bm u\).
The viscosity is
\begin{equation}\label{eq:viscosity}
 \nu=\frac{2a\sigma_-}{\alpha}.
\end{equation}
Single-relaxation-time (SRT) collision has \(s_+=s_-\) and CTRT
has \(s_++s_-=2\). We suppress \(\Id_h\) when sampling is clear.

\subsection{Uniform expansions from finite initialization}\label{sec:main-result}
For the prescribed viscosity, fix
\begin{equation}\label{eq:stability-parameters}
 0<\alpha<2a<1/d,\quad \nu>0,\quad
 \vartheta=\alpha/(2a)\in(0,1),\qquad
 s_-=(1/2+\vartheta\nu)^{-1}.
\end{equation}
For fixed \(a,\alpha,\nu\), we prove stability for the following set
\(\mathcal S_{\rm proved}(\nu)\) of even relaxation rates \(s_+\).
\begin{equation}\label{eq:energy-ratio}
\begin{aligned}
 &\ell_\vartheta=\frac{1-\sqrt{1-\vartheta^2}}{1+\sqrt{1-\vartheta^2}},
 \qquad
 I_{\rm E}(\nu)=\left(\frac1{1/2+\vartheta\nu/\ell_\vartheta},
                    \frac1{1/2+\vartheta\nu\ell_\vartheta}\right),\\
 &\mathcal S_{\rm proved}(\nu)=I_{\rm E}(\nu)\cup\{2-s_-\}.
\end{aligned}
\end{equation}
Section~\ref{sec:splus-dissipation} uses collision dissipation for
\(s_+\in I_{\rm E}(\nu)\). Section~\ref{sec:otrt-stability} treats
\(s_+=2-s_-\) by estimating the propagation of centered differences.

Proposition~\ref{prop:hierarchy} constructs smooth, mesh-independent correctors
\((\bm u_r,p_r)\), \(r\ge1\), with \(\mean{p_r}=0\) and zero solenoidal part
of \(\bm u_r(0)\). With \(\bm f_{[k]}\) the coefficient of \(h^k\) in the population
expansion, the comparison polynomial is
\begin{equation}\label{eq:comparison-family}
 \widehat{\bm f}_L(t)=\sum_{k=0}^L h^k\Id_h\bm f_{[k]}(t).
\end{equation}

For the initialization in \eqref{eq:initial-polynomial}, we truncate the
population expansion at degree \(K\). To estimate the error, we compare the
numerical solution with \(\widehat{\bm f}_L\) of degree \(L=K+2\).
We write \(O_h(h^r)\) for a term bounded by \(Ch^r\) in the grid norm
\eqref{eq:gridnorm}, uniformly in mesh width and time.

\begin{theorem}[Uniform velocity and pressure expansions]\label{thm:finite}
Let \((\bm v,\pressure)\) be a smooth periodic solution of \eqref{eq:NS}
on \([0,T]\), with smooth data as in Section~\ref{sec:introduction}.
Fix the parameters in \eqref{eq:stability-parameters} and
\(s_+\in\mathcal S_{\rm proved}(\nu)\), and use the hierarchy of
Proposition~\ref{prop:hierarchy}.
For each fixed nonnegative integer \(m\), take \(L=2m+5\) and initialize
\(\bm f_h^0=\widehat{\bm f}_L(0)+O_h(h^{2m+4})\).
The finite preparation \eqref{eq:initial-polynomial}, of degree
\(K=2m+3=L-2\), satisfies this condition.
There are constants \(C_m\) and \(h_m>0\), independent of the mesh
and time index, such that for \(0<h<h_m\) the numerical solution exists
up to \(T\), has positive density, and satisfies
\begin{align}
 \max_{t_n\le T}\|\bm f_h^n-\widehat{\bm f}_L(t_n)\|_h
       &\le C_mh^{2m+4},\label{eq:finite-population}\\
 \max_{t_n\le T}\left\|\bm u_h^n-\Id_h
       \left(\bm v+\sum_{r=1}^mh^{2r}\bm u_r\right)(t_n)\right\|_h
       &\le C_mh^{2m+2},\label{eq:finite-u}\\
 \max_{t_n\le T}\left\|p_h^n-\Id_h
       \left(\pressure+\sum_{r=1}^mh^{2r}p_r\right)(t_n)\right\|_h
       &\le C_mh^{2m+2}.\label{eq:finite-p}
\end{align}
The coefficients are common to all grids. Corrector levels through \(m+2\)
suffice to construct \(\widehat{\bm f}_L\). The constants \(C_m,h_m\)
may depend on \(m\), the fixed parameters, \(T\), the required coefficient
bounds, and the constant in the initial mismatch.
\end{theorem}

Over \(O(h^{-2})\) steps, a one-step residual \(O_h(h^{L+1})\) contributes
\(O_h(h^{L-1})=O_h(h^{K+1})\), the order of the initial mismatch.
For \(m=1\), we initialize through degree \(K=5\) and use \(L=7\) in the
proof. Summing the \(O_h(h^8)\) residual gives an \(O_h(h^6)\) contribution
to the population error. By \eqref{eq:physical-loss}, an error of this size
contributes \(O_h(h^5)\) to the velocity error and \(O_h(h^4)\) to the pressure
error. Truncating the comparison fields after their \(h^2\) terms leaves an
\(O_h(h^4)\) remainder in each field. The first-exit argument in
Section~\ref{sec:finite-theorem} ensures positive density throughout the time interval.

\subsection{Population coefficients and moment compatibility}\label{sec:hierarchy}
\label{sec:maxwell}\label{sec:population-coefficients}
For the smooth solution \((\bm v,\pressure)\) of \eqref{eq:NS}, consider the formal
density, velocity, and scaled-momentum expansions
\begin{equation}\label{eq:formal-macro}
 \rho\sim1+\sum_{r\ge0}h^{2r+2}p_r,\qquad
 \bm u\sim\sum_{r\ge0}h^{2r}\bm u_r,\qquad
 \bm q=h\rho\bm u,\qquad(\bm u_0,p_0)=(\bm v,\pressure).
\end{equation}
At each degree, the population sum must agree with \((\rho,\bm q^\top)^\top\).
Here \(r\) indexes physical-field coefficients and \([k]\) denotes the coefficient
of \(h^k\) in a population or moment.

Inverse streaming in \eqref{eq:scaling} shifts each population to
\((\bm x+h\bm e_i,t+\alpha h^2)\). The coefficient of \(h^\ell\)
in the expansion of the shift operator is
\begin{equation}\label{eq:Lell}
 \mathcal H_\ell=\diag_i\left(
 \sum_{b+2c=\ell}\frac{\alpha^c}{b!c!}
       (\bm e_i\cdot\nabla)^b\partial_t^c\right)\otimes I_{d+1}.
\end{equation}
The expanded update gives the Maxwell iteration~\cite{maxwell},
\begin{equation}\label{eq:maxwell-iteration}
 \bm f=\bm M(\bm w)+\alpha h^3\mathcal C^{-1}\bm S_{[1]}
             -\mathcal C^{-1}\sum_{\ell\ge1}h^\ell\mathcal H_\ell\bm f .
\end{equation}
With \(\bm M_{[k]},\bm w_{[k]}\) from \eqref{eq:equilibrium} and \eqref{eq:formal-macro},
comparison of powers in \eqref{eq:maxwell-iteration} gives, for \(k\ge0\),
\begin{equation}\label{eq:population-recursion}
 \bm f_{[k]}=\bm M_{[k]}+\alpha\mathcal C^{-1}\bm S_{[1]}\delta_{k3}
        -\mathcal C^{-1}\sum_{\ell=1}^k\mathcal H_\ell\bm f_{[k-\ell]} .
\end{equation}
Here \(\delta_{k3}\) is the Kronecker delta and empty sums are zero.
Taking moments of this recurrence gives
\begin{equation}\label{eq:Hk}
 \bm H_k=\mathcal M\sum_{\ell=1}^k\mathcal H_\ell\bm f_{[k-\ell]}
             -\alpha\mathcal M\bm S_{[1]}\delta_{k3},\qquad
 \mathcal M\bm f_{[k]}=\bm w_{[k]}-s_+^{-1}\bm H_k .
\end{equation}
Thus moment compatibility at degree \(k\) holds exactly when \(\bm H_k=0\).
Only lower-degree populations enter this residual.

\begin{lemma}[Coefficient parity]\label{lem:parity}
Let \(\mathsf J\) be the direction-reversal matrix, so that
\(\JJ=\mathsf J\otimes I_{d+1}\). Denote the arrays of density and
scaled-momentum components of \(\bm f_{[k]}\), indexed by direction, by
\(\bm f_{\rho,[k]}\) and \(\bm f_{q,[k]}\). For \eqref{eq:formal-macro},
\begin{equation}\label{eq:parity}
 \mathsf J\bm f_{\rho,[k]}=(-1)^k\bm f_{\rho,[k]},\qquad
 (\mathsf J\otimes I_d)\bm f_{q,[k]}=(-1)^{k+1}\bm f_{q,[k]}.
\end{equation}
After summation over directions, the coefficients of odd powers of \(h\)
in density and of even powers of \(h\) in scaled momentum vanish.
\end{lemma}
\begin{proof}
The equilibrium coefficients have the stated parities. By \eqref{eq:Lell},
\(\JJ\mathcal H_\ell\JJ=(-1)^\ell\mathcal H_\ell\), since \(b+2c=\ell\).
The operator \(\mathcal C^{-1}\) commutes with \(\JJ\), and the degree-three
source has only a rest-direction momentum component. The parities now
follow by induction in \eqref{eq:population-recursion}. For an array that
is odd under direction reversal, opposite contributions cancel in pairs
and the rest component vanishes.
\end{proof}

\subsection{Corrector equations and solvability}
\label{sec:triangular-hierarchy}\label{sec:corrector-solvability}
Write \(H_{k,\rho}\) and \(\bm H_{k,q}\) for the density and momentum
components of \(\bm H_k\). The first compatibility conditions are
\(H_{2,\rho}=\alpha\nabla\cdot\bm v=0\) and
\(\bm H_{3,q}=\alpha\{\partial_t\bm v+
\nabla\cdot(\bm v\bm v^\top)+\nabla\pressure-\nu\Delta\bm v-\bm F\}=0\).
At each higher order, the velocity and pressure correctors satisfy an
Oseen-type system with prescribed divergence~\cite{junk-yang}. To isolate
the terms that depend on the new corrector, we first treat \(\bm u\)
and \(p\) as independent of \(h\).

Let \(\sum_{k\ge0}h^k\mathcal Y_k\) be the formal inverse of
\(\Id+\mathcal C^{-1}\sum_{\ell\ge1}h^\ell\mathcal H_\ell\) in
\eqref{eq:maxwell-iteration}. Its coefficients satisfy
\(\mathcal Y_0=\Id\) and
\(\mathcal Y_k=-\mathcal C^{-1}\sum_{\ell=1}^k\mathcal H_\ell
\mathcal Y_{k-\ell}\) for \(k\ge1\), with \(\mathcal Y_k=0\) for \(k<0\).
For fixed smooth fields \((\bm u,p)\), set
\(\bm w=(1+h^2p,h(1+h^2p)\bm u^\top)^\top\). Applying the inverse to
\(\bm M(\bm w)+\alpha h^3\mathcal C^{-1}\bm S_{[1]}\) gives the
population series, whose moment residual is
\[
 \bm H(h;\bm u,p)=
 \mathcal M\sum_{\ell\ge1,m\ge0}h^{\ell+m}\mathcal H_\ell\mathcal Y_m
 [\bm M(\bm w)+\alpha h^3\mathcal C^{-1}\bm S_{[1]}]
 -\alpha h^3\mathcal M\bm S_{[1]} .
\]
Since \(\mathcal M\mathcal C^{-1}=s_+^{-1}\mathcal M\), the reconstructed
moment is \(\bm w-s_+^{-1}\bm H\). The reversal identity of
Lemma~\ref{lem:parity} gives \(\JJ\mathcal Y_k\JJ=(-1)^k\mathcal Y_k\)
by induction. The residual has no constant term, and its linear term
vanishes since \(\mathcal H_1\bm f_{[0]}=0\) for the spatially constant
\(\bm f_{[0]}\). Thus \(H_\rho\) has only even powers of degree at least
two and \(\bm H_q\) only odd powers of degree at least three. Let
\(\coeff_{h^k}\) extract the coefficient of \(h^k\) in a formal series and define
\[
 \mathcal L_{2j}(\bm u,p)
 =\alpha^{-1}
 \begin{pmatrix}\coeff_{h^{2j}}H_\rho\\
                 \coeff_{h^{2j+1}}\bm H_q\end{pmatrix},
 \qquad j\ge1 .
\]
Summing the first two shift contributions over the lattice directions gives
\[
 \mathcal M\mathcal H_1\bm M
 =\alpha\sum_{i=1}^d\partial_i\bm A_i,\qquad
 \mathcal M(\mathcal H_2-\mathcal H_1\mathcal C^{-1}\mathcal H_1)\bm M
 =[\alpha\partial_t+(a-2as_-^{-1})\Delta]\bm w .
\]
After division of \(H_\rho\) and \(\bm H_q\) by \(\alpha h^2\) and
\(\alpha h^3\), respectively, the moment condition takes the even-power form
\begin{equation}\label{eq:even-macro-equation}
 \mathcal L_2(\bm u,p)+\sum_{j\ge1}h^{2j}\mathcal L_{2j+2}(\bm u,p)=0,
\end{equation}
where
\[
 \mathcal L_2(\bm u,p)=
 \begin{pmatrix}\nabla\cdot\bm u\\
 \partial_t\bm u+\nabla\cdot(\bm u\bm u^\top)+\nabla p-\nu\Delta\bm u-\bm F
 \end{pmatrix}.
\]

We now substitute the expansions of \(\bm u\) and \(p\) in
\eqref{eq:formal-macro} into \eqref{eq:even-macro-equation}. By \eqref{eq:Hk},
the coefficient of \(h^{2r}\) on the left is
\(\alpha^{-1}(H_{2r+2,\rho},\bm H_{2r+3,q}^{\top})^{\top}\).
Here \(\Delta^{-1}\) is the periodic inverse on zero-mean fields
and \(\PP=\Id-\nabla\Delta^{-1}\nabla\cdot\) the Leray projection, which fixes constant vector fields.

\begin{proposition}[Compatible hierarchy]\label{prop:hierarchy}
Fix \(r\ge1\) and suppose that the lower levels have been determined.
Then \(H_{2r+2,\rho}=0\) and \(\bm H_{2r+3,q}=0\) are equivalent to
\begin{equation}\label{eq:corrector}
 \nabla\cdot\bm u_r=g_r,\qquad
 \partial_t\bm u_r+\nabla\cdot(\bm v\bm u_r^\top+\bm u_r\bm v^\top)
       +\nabla p_r=\nu\Delta\bm u_r+\bm B_r .
\end{equation}
To compute the sources, set \((\bm u_j,p_j)\) and all their derivatives
to zero for \(j\ge r\), keeping the lower levels and prescribed force fixed.
Then
\begin{equation}\label{eq:source-definition}
 (g_r,\bm B_r)=-\alpha^{-1}
 \left.(H_{2r+2,\rho},\bm H_{2r+3,q})\right|_{(\bm u_j,p_j)=0,\;j\ge r}.
\end{equation}
With
\(\mean{p_r}=0\) and \(\PP\bm u_r(0)=0\), every finite level has a unique
smooth solution independent of \(h\).
\end{proposition}
\begin{proof}
At degree \(2r\) in \eqref{eq:even-macro-equation}, the new fields enter
only through \(D\mathcal L_2(\bm v,\pressure)[\bm u_r,p_r]\).
Its first component is \(\nabla\cdot\bm u_r\). Its momentum component,
including the viscous term, is
\(\partial_t\bm u_r+\nabla\cdot(\bm v\bm u_r^\top+\bm u_r\bm v^\top)
+\nabla p_r-\nu\Delta\bm u_r\).
Terms with an explicit positive power of \(h\) and nonlinear products
of corrections involve only lower levels. Recursion
\eqref{eq:population-recursion} through degree \(2r+2\) therefore
determines both sources in \eqref{eq:source-definition}.

By periodicity, every spatial derivative in the density residual integrates
to zero. The remaining terms involve time derivatives of the mean density
at leading order or of the mean pressures at lower orders. These means are
constant in time, so \(\mean{g_r}=0\). Set
\begin{equation}\label{eq:gradient-choice}
 \bm d_r=\nabla\Delta^{-1}g_r,\qquad
 \bm u_r=\bm z_r+\bm d_r,\qquad \bm z_r(0)=0 .
\end{equation}
Then \(\nabla\cdot\bm z_r=0\) and \(\PP\bm d_r=0\). Applying
\(\PP\) to the momentum equation gives the linear parabolic problem
\begin{equation}\label{eq:oseen-projected}
 \partial_t\bm z_r-\nu\Delta\bm z_r+
 \PP\nabla\cdot(\bm v\bm z_r^\top+\bm z_r\bm v^\top)
 =\bm G_r:=\PP\{\bm B_r-\nabla\cdot(\bm v\bm d_r^\top+\bm d_r\bm v^\top)\}.
\end{equation}
For each integer \(s\ge0\), differentiate the Fourier--Galerkin equations in space
through order \(s\) and test against the corresponding derivatives of \(\bm z_r\).
Integrate the flux term by parts, sum over the derivatives, and apply Leibniz's
rule and Young's inequality to obtain
\[
 \partial_t\|\bm z_r\|_{H^s}^2+\nu\|\nabla\bm z_r\|_{H^s}^2
 \le C_{s,\nu}(1+\|\bm v\|_{W^{s+1,\infty}}^2)\|\bm z_r\|_{H^s}^2
      +C_{s,\nu}\|\bm G_r\|_{H^s}^2 .
\]
The constants are independent of the Galerkin dimension. Gronwall's
inequality and time differentiation bound the required derivatives.
Passing to the limit gives existence. Applying the same estimate to the
difference of two solutions with the same initial data gives uniqueness.
Taking the divergence of the momentum equation determines the pressure from
\begin{equation}\label{eq:corrector-pressure}
 \Delta p_r=\nabla\cdot\bm B_r-
 \nabla\cdot\nabla\cdot(\bm v\bm u_r^\top+\bm u_r\bm v^\top)
          +\nu\Delta g_r-\partial_tg_r,\qquad \mean{p_r}=0 .
\end{equation}
The right-hand side has zero mean. The normalization determines \(p_r\)
uniquely and supplies the pressure mean used at the next level.
Equations \eqref{eq:Hk} and \eqref{eq:parity} therefore give compatible
population coefficients through any prescribed finite degree.
\end{proof}
The divergence of the linearized convective flux contains the term \(\bm v g_r\), since
\(\nabla\cdot(\bm v\bm u_r^\top+\bm u_r\bm v^\top)
=(\bm v\cdot\nabla)\bm u_r+(\bm u_r\cdot\nabla)\bm v+\bm v g_r\).
The divergence constraint restricts the initial velocity corrector.
For the first corrector, the prescribed divergence is
\begin{equation}\label{eq:first-divergence-source}
 g_1=\nu\Delta\pressure-\partial_t\pressure
       -\bm v\cdot\nabla\pressure
       +\left(\tfrac1{12}-\sigma_+\sigma_-\right)
                        \sum_{i=1}^d\partial_i^3v_i .
\end{equation}
If \(g_1(0)\ne0\), the constraint \(\nabla\cdot\bm u_1(0)=g_1(0)\) precludes
\(\bm u_1(0)=0\). The resulting \(O(h^2)\) corrections preserve the limiting initial
data. Supplementary Section~\ref{supp-sec:first-corrector} derives
\eqref{eq:first-divergence-source} and treats the stationary pressure-driven example
through degree five.

\subsection{Computation of the initial populations}\label{sec:initialization}\label{sec:initial-jets}
To initialize the scheme, we need only the population coefficients at
\(t=0\). We compute them recursively from the initial velocity \(\bm v^0\),
the force and its time derivatives at \(t=0\), and the scheme parameters.
No time integration of the corrector equations is needed. Write
\(z^{(s)}=\partial_t^s z(0)\) and
\((\bm V^{(s)},P^{(s)})=(\partial_t^s\bm v(0),\partial_t^s\pressure(0))\).
Starting with \(\bm V^{(0)}=\bm v^0\), differentiate \eqref{eq:NS} and set
\(\bm Q^{(s)}=[(\bm v\cdot\nabla)\bm v]^{(s)}\). Then
\begin{align}
 \Delta P^{(s)}&=\nabla\cdot(\bm F^{(s)}-\bm Q^{(s)}),
       \qquad\mean{P^{(s)}}=0,\label{eq:Pjet}\\
 \bm V^{(s+1)}&=\nu\Delta\bm V^{(s)}-\bm Q^{(s)}
                        -\nabla P^{(s)}+\bm F^{(s)}.\label{eq:Vjet}
\end{align}
Set \((\bm U_0^{(s)},P_0^{(s)})=(\bm V^{(s)},P^{(s)})\).
For \(r\ge1\), let \((\bm U_r^{(s)},P_r^{(s)})\) be the initial derivatives
of \((\bm u_r,p_r)\) and set
\(\mathsf A_r^{(s)}=(\bm v\bm u_r^\top+\bm u_r\bm v^\top)^{(s)}\).
Compute the source derivatives \(g_r^{(s)},\bm B_r^{(s)}\) from lower levels
by \eqref{eq:source-definition} and start with
\begin{equation}\label{eq:initial-Ur}
 \bm U_r^{(0)}=\nabla\Delta^{-1}g_r^{(0)}.
\end{equation}
At each order \(s\), compute \(P_r^{(s)}\) and then \(\bm U_r^{(s+1)}\) from
\begin{align}
 \Delta P_r^{(s)}&=\nabla\cdot\bm B_r^{(s)}
 -\nabla\cdot\nabla\cdot\mathsf A_r^{(s)}
       +\nu\Delta g_r^{(s)}-g_r^{(s+1)},\qquad\mean{P_r^{(s)}}=0,
       \label{eq:corrector-Pjet}\\
 \bm U_r^{(s+1)}&=\nu\Delta\bm U_r^{(s)}-\nabla\cdot\mathsf A_r^{(s)}
                      -\nabla P_r^{(s)}+\bm B_r^{(s)}.\label{eq:corrector-Ujet}
\end{align}
Thus \(\nabla\cdot\bm U_r^{(s)}=g_r^{(s)}\) at every order. The solenoidal part
of \(\bm U_r^{(s)}\) vanishes at \(s=0\) and follows from \eqref{eq:corrector-Ujet} thereafter.

Write \(\bm\Phi_k^{(s)}=\partial_t^s\bm f_{[k]}(0)\) and
\(\bm\Xi_k^{(s)}=\partial_t^s\bm M_{[k]}(0)\). The latter follows from
\eqref{eq:equilibrium} and \eqref{eq:formal-macro} by the product rule.
With \(\mathcal X_b=[\diag_i(\bm e_i\cdot\nabla)^b]\otimes I_{d+1}\)
acting in direction order \(0,1,-1,\ldots,d,-d\), \eqref{eq:population-recursion} gives
\begin{equation}\label{eq:population-jets}
 \bm{\Phi}_{k}^{(s)}=\bm{\Xi}_{k}^{(s)}
       +\alpha \mathcal{C}^{-1}\bm{S}_{[1]}^{(s)}\,\delta_{k3}
       -\mathcal{C}^{-1}\sum_{\ell=1}^{k}\sum_{b+2c=\ell}
               \frac{\alpha^{c}}{b!c!}\mathcal{X}_{b}\bm{\Phi}_{k-\ell}^{(s+c)}.
\end{equation}
Only the rest block of \(\bm S_{[1]}^{(s)}\) can be nonzero and equals
\((0,(\bm F^{(s)})^\top)^\top\). Substitution of the lower-degree derivatives
in \eqref{eq:Hk} gives the sources in \eqref{eq:source-definition}.

\begin{lemma}[Finite dependence of the initial coefficients]
\label{lem:initial-jet-budget}
Let \(K=2R+1\) for a positive integer \(R\). The coefficients
\(\bm\Phi_k^{(0)}\), \(0\le k\le K\), can be computed using
\(\bm U_R^{(0)}\) and the lower-level derivatives
\[
 \bm U_\ell^{(s)},\ P_\ell^{(s)},\qquad
 0\le\ell<R,\quad 0\le s\le2(R-\ell)-1.
\]
Force derivatives through order \(K-2\) and finitely many spatial
derivatives suffice. The construction terminates after finitely many
algebraic operations, differentiations, and periodic Poisson solves.
\end{lemma}
\begin{proof}
In \eqref{eq:population-jets}, \(b+2c=\ell\ge1\), so
\((k-\ell)+2(s+c)=k+2s-b\le k+2s\) while the population degree strictly decreases.
Velocity and pressure at level \(j\) first enter at degrees \(2j+1\) and \(2j+2\),
respectively. A derivative of order \(s\) at level \(j\) that enters the
population recurrence directly must satisfy \(2j+1+2s\le K=2R+1\).
Thus only \(\bm U_R^{(0)}\) enters at level \(R\). For \(j<R\), we have
\(2j+s\le R+j\le2R-1\).

In \eqref{eq:source-definition} all fields at levels \(r\) and above are set
to zero. Each time derivative in the shift costs two powers of \(h\). Thus the
density and momentum residuals at degrees \(2r+2\) and \(2r+3\) require,
for \(g_r^{(s)}\) and \(\bm B_r^{(s)}\), derivatives at level \(j<r\) of order
at most \(s+r-j\) and \(s+r-j+1\), respectively. Every such lower-level order
\(s'\) entering \(P_r^{(s)}\), including through \(g_r^{(s+1)}\), satisfies
\(2j+s'\le2r+s\). Within each level, \eqref{eq:corrector-Pjet}--\eqref{eq:corrector-Ujet}
determine derivatives successively in \(s\). For \(\bm U_R^{(0)}\),
\eqref{eq:initial-Ur} requires only \(2j+s'\le R+j\le2R-1\).
The force first enters \eqref{eq:population-jets} at degree three. The same count
and \eqref{eq:Pjet}--\eqref{eq:Vjet} bound its derivative order by \(2R-1=K-2\).
Each step uses finitely many spatial derivatives.
\end{proof}

Sample the same continuous coefficients on every grid. In every direction,
including the rest population, set
\begin{equation}\label{eq:initial-polynomial}
 \bm f_i^0=\sum_{k=0}^K h^k\Id_h\bm\Phi_{k,i}^{(0)}
 \qquad(i=0,\pm1,\ldots,\pm d).
\end{equation}
Summing \eqref{eq:initial-polynomial} over all directions and using
\eqref{eq:Hk} gives the initial moment
\(\sum_{k=0}^{K}h^k\Id_h\bm w_{[k]}(0)\) exactly.
For Fourier data, take products and invert the Laplacian before sampling.
Section~\ref{sec:expansions} treats coefficient errors. Supplementary
Section~\ref{supp-sec:implementation} gives the initial moments, the required
derivative orders, accuracy requirements for the initial coefficients, and numerical checks.

\section{Nonlinear stability}\label{sec:analysis}
We compare a numerical solution with an approximate solution and bound their
difference by the initial error and the sum of the one-step residuals. For \(s_+\in
I_{\rm E}(\nu)\), the proof uses collision dissipation, following the comparison
argument of~\cite{strang-nonlinear,junk-yang}. For CTRT, it
uses an estimate for the propagation of centered differences.

\subsection{Uniform nonlinear comparison}
Let \(\bm f^n\) be a numerical solution and \(\widehat{\bm f}^{\,n}\) a comparison
sequence. Define the population error, moment error, and one-step residual by
\(\bm e^n=\bm f^n-\widehat{\bm f}^{\,n}\),
\(\bm z^n=\mathcal M\bm e^n\), and
\(\bm r^n=\widehat{\bm f}^{\,n+1}-\mathcal U_h^n(\widehat{\bm f}^{\,n})\), respectively.

\begin{theorem}[Uniform nonlinear comparison]\label{thm:stability}
Let \(d\in\{2,3\}\) and fix parameters satisfying \eqref{eq:stability-parameters}
and \(s_+\in\mathcal S_{\rm proved}(\nu)\). Fix \(c_0,B>0\) and let \(J\ge1\)
satisfy \(J\alpha h^2\le T\). Suppose that the moments of both sequences
satisfy \(\rho\ge c_0\) and \(|\bm q|\le Bh\) at every grid point for
\(0\le n<J\). Then
\begin{equation}\label{eq:comparison-stability}
 \max_{n\le J}\|\bm e^n\|_h
 \le C_T\left(\|\bm e^0\|_h+\sum_{j=0}^{J-1}\|\bm r^j\|_h\right).
\end{equation}
The constant \(C_T\)
may depend on \(c_0,B\) and the fixed parameters, but is independent of \(h,J\) and
of the spatial oscillations of the perturbations. For fixed \(a,\alpha,\nu\), it can
be chosen uniformly as \(s_+\) varies in a compact subinterval of \(I_{\rm
E}(\nu)\). The estimate at level \(J\) requires the moment bounds only at
earlier levels.
\end{theorem}

\subsection{Comparison by collision dissipation}
\label{sec:splus-dissipation}\label{sec:nonlinear-growth}\label{sec:splus-energy}
For \(s_+\in I_{\rm E}(\nu)\), we use the weight determined by the
equilibrium at rest. At \(\bm w_*=(1,\bm0^\top)^\top\), the equilibrium Jacobian
\(\mathsf M_*=D\bm M(\bm w_*)\) has blocks
\[
 \mathsf K_{\pm i}=aI\pm\tfrac\alpha2\mathsf B_i,\quad
 \mathsf K_0=(1-2da)I,\qquad
 \mathsf B_i=\begin{pmatrix}0&\bm e_i^\top\\\bm e_i&0\end{pmatrix}.
\]
The moving and rest blocks have eigenvalues \(a,a\pm\alpha/2\) and
\(1-2da\), respectively. Thus \(\mathsf H=\diag_i(\mathsf K_i^{-1})\) is
positive definite, and its grid norm, given by
\(\|\bm e\|_{\mathsf H}^2=h^d\sum_{x\in\Lambda_h}\bm e(x)^\top\mathsf H\bm e(x)\),
is equivalent to \(\|\cdot\|_h\). This block-diagonal weight extends the
diagonal weighting used by Junk and Yong~\cite{weighted}. Since each block
is independent of position, periodic streaming preserves the \(\mathsf H\)-norm.

Since \(\mathcal M\mathsf M_*=I\) and \(\mathsf H\mathsf M_*=\mathcal M^\top\),
\(\mathcal P=\mathsf M_*\mathcal M\) and \(\mathcal Q=\Id-\mathcal P\) are
the \(\mathsf H\)-orthogonal projections onto \(\operatorname{ran}\mathsf M_*\)
and \(\ker\mathcal M\), respectively.

The nonlinear part of the equilibrium has zero moment. More precisely,
\begin{equation}\label{eq:Ndecomp}
 \bm M(\bm w)=\bm M(\bm w_*)+\mathsf M_*(\bm w-\bm w_*)+\bm n(\bm w),
 \quad
 \bm n_{\pm i}=\pm\tfrac\alpha2(0,q_i\bm q^\top/\rho)^\top,\quad \bm n_0=0 .
\end{equation}
For every \(\rho>0\), the contributions of opposite directions cancel, so \(\mathcal
M\bm n(\bm w)=0\). Set \(\bm w=\mathcal M\bm f\), \(\widehat{\bm w}=\mathcal
M\widehat{\bm f}\), and \(\delta\bm n=\bm n(\bm w)-\bm n(\widehat{\bm w})\).
On the set \(\rho\ge c_0\), \(|\bm q|\le Bh\), the derivatives of \(q_i\bm q/\rho\)
with respect to \(\bm q\) and \(\rho\) are \(O(h)\) and \(O(h^2)\), respectively.
The mean value theorem and norm equivalence give
\begin{equation}\label{eq:Nlipschitz}
 \|\delta\bm n\|_{\mathsf H}\le Ch\|\bm w-\widehat{\bm w}\|_h .
\end{equation}

To estimate kinetic dissipation, we split \(\mathcal Q\bm e\) into its even
and odd parts under direction reversal. These two parts need not be
orthogonal in the \(\mathsf H\)-inner product, so we must estimate their
cross term. For \(\beta_\pm=1-s_\pm\), put
\(\mathcal D_{\rm kin}=\Id-\mathcal C
=\beta_+\mathcal P_++\beta_-\mathcal P_-\) and
\(\bm g_\pm=\mathcal P_\pm\mathcal Q\bm e\).
The nonlinear difference \(\delta\bm n\) is odd under direction reversal, so
\(\mathcal C\delta\bm n=s_-\delta\bm n\). The common forcing term cancels,
so the postcollision difference is
\begin{equation}\label{eq:TRT-difference}
 \mathcal P\bm e+\mathcal D_{\rm kin}\mathcal Q\bm e+s_-\delta\bm n .
\end{equation}
Both \(\mathcal D_{\rm kin}\mathcal Q\bm e\) and \(\delta\bm n\) have zero moment.
For each pair of opposite directions, set \(\mathsf L_i=(\mathsf K_i^{-1}+\mathsf
K_{-i}^{-1})/2\). The difference of their weights satisfies
\[
 \tfrac12(\mathsf K_i^{-1}-\mathsf K_{-i}^{-1})
       =-\vartheta\mathsf L_i\mathsf B_i.
\]
Because \(\mathsf L_i\) and
\(\mathsf B_i\) commute and \(\operatorname{spec}\mathsf B_i
\subset\{0,\pm1\}\), applying Cauchy--Schwarz to each pair of opposite directions gives
\begin{equation}\label{eq:parity-angle}
 |\langle\bm g_+,\bm g_-\rangle_{\mathsf H}|
 \le\vartheta\|\bm g_+\|_{\mathsf H}\|\bm g_-\|_{\mathsf H}.
\end{equation}
The odd component vanishes in the rest direction. Including that direction
can therefore only increase the right-hand side of \eqref{eq:parity-angle}.
Let \(d_\pm=1-\beta_\pm^2\) and
\(\kappa=1-\beta_+\beta_-\). For the linearized collision, the energy loss is
\(\|\mathcal Q\bm e\|_{\mathsf H}^2-
\|\mathcal D_{\rm kin}\mathcal Q\bm e\|_{\mathsf H}^2\).
By~\eqref{eq:parity-angle}, this difference is bounded below by
\[
 d_+\|\bm g_+\|_{\mathsf H}^2+d_-\|\bm g_-\|_{\mathsf H}^2
             -2\vartheta\kappa\|\bm g_+\|_{\mathsf H}\|\bm g_-\|_{\mathsf H}.
\]
The corresponding \(2\times2\) matrix is positive definite precisely when
\begin{equation}\label{eq:TRT-energy-condition}
 d_+d_->\vartheta^2\kappa^2
 \quad\Longleftrightarrow\quad
 4\sigma_+\sigma_->\vartheta^2(\sigma_++\sigma_-)^2
 \quad\Longleftrightarrow\quad s_+\in I_{\rm E}(\nu).
\end{equation}
Indeed \(\sigma_-=\vartheta\nu\); solving the quadratic inequality for
\(\sigma_+/\sigma_-\) gives \((\ell_\vartheta,\ell_\vartheta^{-1})\).
By \eqref{eq:parity-angle}, \(\|\bm g_++\bm g_-\|_{\mathsf
H}^2\le(1+\vartheta)(\|\bm g_+\|_{\mathsf H}^2+\|\bm g_-\|_{\mathsf H}^2)\). Thus,
for each such rate, setting
\(\eta_{\rm kin}=\lambda_{\min}
\bigl(\begin{smallmatrix}d_+&-\vartheta\kappa\\-\vartheta\kappa&d_-\end{smallmatrix}\bigr)/(1+\vartheta)>0\)
gives
\begin{equation}\label{eq:kinetic-contraction}
 \|\mathcal D_{\rm kin}\mathcal Q\bm e\|_{\mathsf H}^2
       \le(1-\eta_{\rm kin})\|\mathcal Q\bm e\|_{\mathsf H}^2 .
\end{equation}

The last two terms in \eqref{eq:TRT-difference} have zero moment and
are therefore orthogonal to \(\mathcal P\bm e\). Young's inequality,
\eqref{eq:kinetic-contraction}, and \eqref{eq:Nlipschitz} give
\[
\begin{aligned}
 &\|\mathcal P\bm e+\mathcal D_{\rm kin}\mathcal Q\bm e
                      +s_-\delta\bm n\|_{\mathsf H}^2\\
 &\qquad\le\|\mathcal P\bm e\|_{\mathsf H}^2
       +(1-\eta_{\rm kin}/2)\|\mathcal Q\bm e\|_{\mathsf H}^2
       +(1+2/\eta_{\rm kin})s_-^2\|\delta\bm n\|_{\mathsf H}^2\\
 &\qquad\le(1+Ch^2)\|\bm e\|_{\mathsf H}^2.
\end{aligned}
\]
Streaming is an isometry, so inserting the residual yields
\[
 \|\bm e^{n+1}\|_{\mathsf H}
 \le(1+Ch^2)\|\bm e^n\|_{\mathsf H}+\|\bm r^n\|_{\mathsf H}.
\]
Iteration over \(J\alpha h^2\le T\) and norm equivalence prove
\eqref{eq:comparison-stability}. The bound at level \(J\) requires the moment conditions only at levels \(0,\ldots,J-1\), so it applies at the first level where those conditions could fail. The interval \(I_{\rm E}(\nu)\) contains SRT, for which \(\sigma_+/\sigma_-=1\), and \(\eta_{\rm kin}\) stays positive on compact subintervals.

\subsection{Comparison for CTRT}\label{sec:otrt-stability}
For \(s_+=2-s_-\), we derive a two-step recurrence for the moments of the
forced nonlinear scheme. We follow the elimination argument used by
Zhao~\cite[Lemma~5.1]{trt-power} for the homogeneous linearized problem.
Summing the \(O(h)\) Lipschitz bound over \(O(h^{-2})\) steps using only the
uniform power bound would introduce a factor of order \(h^{-1}\).
The nonlinear flux enters the recurrence through a centered difference.
We prove that the norm of this difference followed by \(k\) steps of linear
propagation is bounded by \(C(k+1)^{-1/2}\). Summing the resulting convolution
gives a uniform bound on the diffusive time scale.

Put \(b=1-s_-\in(-1,1)\), so \(\mathcal C=\Id+b\JJ\).
Let \(\mathcal E_i z(\bm x)=z(\bm x+h\bm e_i)\) and define
\[
 \mathcal E_i^{\rm c}=(\mathcal E_i-\mathcal E_i^{-1})/2,\qquad
 \mathcal W_h=(1-2da)\Id+a\sum_{1\le i\le d}(\mathcal E_i+\mathcal E_i^{-1}).
\]
Here \(\mathcal E_i^{\rm c}\) is the centered difference without the factor \(1/h\).
Write \(\bm S^n=h\Id_h\bm S_{[1]}(t_n)\). For CTRT,
the population update is
\begin{equation}\label{eq:OTRT-update}
 \bm f^{n+1}=\mathcal T_h\{(\Id+b\JJ)\bm M(\bm w_h^n)
                -b\JJ\bm f^n+\alpha h^2\bm S^n\}
\end{equation}
Taking moments and using \(\mathcal T_h\JJ\mathcal T_h=\JJ\) to eliminate the
previous populations gives, for \(n\ge1\),
\begin{equation}\label{eq:two-step}
\begin{aligned}
 \bm w_h^{n+1}={}&(1+b)\mathcal W_h\bm w_h^n-b\bm w_h^{n-1}
       -\alpha(1-b)\sum_{1\le i\le d}\mathcal E_i^{\rm c}\bm A_i(\bm w_h^n)\\
 &+\alpha h^2\{\mathcal M\bm S^n-b\mathcal M\bm S^{n-1}\}.
\end{aligned}
\end{equation}
No spatial shifts appear in the source term because the source acts only on the rest population.
Set \(\bm N_i(\bm w)=(0,q_i\bm q^\top/\rho)^\top\).
Subtracting the corresponding recurrence for the comparison sequence
cancels the forcing terms and gives
\begin{equation}\label{eq:two-step-error}
\begin{aligned}
 \bm z^{n+1}&=\mathcal B_h\bm z^n-b\bm z^{n-1}
       -\alpha(1-b)\sum_{1\le i\le d}\mathcal E_i^{\rm c}\delta\bm N_i^n+\bm\eta^n,\\
 \mathcal B_h&=(1+b)\mathcal W_hI-\alpha(1-b)\sum_{1\le i\le d}\mathcal E_i^{\rm c}\mathsf B_i,
 \qquad \bm\eta^n=b\mathcal M\mathcal T_h\JJ\bm r^{n-1}-\mathcal M\bm r^n,
\end{aligned}
\end{equation}
where \(\widehat{\bm w}_h^n=\mathcal M\widehat{\bm f}^{\,n}\) and \(\delta\bm N_i^n=\bm N_i(\bm w_h^n)-\bm N_i(\widehat{\bm w}_h^n)\).
Here \(\|\delta\bm N_i^n\|_h\le Ch\|\bm z^n\|_h\),
\(\|\bm\eta^n\|_h\le C(\|\bm r^{n-1}\|_h+\|\bm r^n\|_h)\), and the first
step gives \(\|\bm z^1\|_h\le C(\|\bm e^0\|_h+\|\bm r^0\|_h)\).

Define \(\mathcal K^{(-1)}=0,\ \mathcal K^{(0)}=I\), and
\(\mathcal K^{(k+1)}=\mathcal B_h\mathcal K^{(k)}-b\mathcal K^{(k-1)}\).
The operator \(\mathcal K^{(k)}\) propagates a forcing term in the linear two-step
recurrence for \(k\) subsequent steps.

\begin{lemma}[Periodic difference-kernel bound]
\label{lem:otrt-kernel}
Let \(d\in\{2,3\}\), and fix \(a,\alpha,\nu\) satisfying
\eqref{eq:stability-parameters}. Take \(s_+=2-s_-\).
There exists a constant \(C>0\), depending only on
\(d,a,\alpha,\nu\), such that, for every periodic grid
\(\Lambda_h\) with \(h=1/N\), \(N=1,2,\ldots\),
every \(k=0,1,\ldots\), and every \(i=1,\ldots,d\),
\begin{equation}\label{eq:kernel}
 \|\mathcal K^{(k)}\|_{h\to h}\le C,
 \qquad
 \|\mathcal K^{(k)}\mathcal E_i^{\rm c}\|_{h\to h}
 \le C(k+1)^{-1/2},
\end{equation}
where \(\|\cdot\|_{h\to h}\) denotes the operator norm induced by \(\|\cdot\|_h\).
\end{lemma}

\begin{proof}
For a Fourier phase \(\bm\theta\in[-\pi,\pi]^d\), set
\(X=\sum_i(1-\cos\theta_i)\),
\(\bm\varsigma=(\sin\theta_i)_i\), and \(\omega=1-2aX\).
The Fourier symbol of \(\mathcal B_h\) is a normal matrix. Its eigenvalues, listed
with multiplicity, are \(d-1\) copies of \(\mu_0=(1+b)\omega\) and the two values
\(\mu_\pm=(1+b)\omega\mp{\rm i}\alpha(1-b)|\bm\varsigma|\). All three values coincide when \(\bm\varsigma=0\).
For \(x_i=1-\cos\theta_i\), we have \(0\le X\le2d\) and
\(|\bm\varsigma|^2=2X-\sum_i x_i^2\le2X-X^2/d\).
Thus each eigenvalue satisfies
\begin{equation}\label{eq:ellipse}
 E(\mu):=\frac{(\Re\mu)^2}{(1+b)^2}+\frac{(\Im\mu)^2}{(1-b)^2}
 \le(1-2aX)^2+\alpha^2(2X-X^2/d)
 \le1-4a(1-2da)X .
\end{equation}
Subtracting the middle expression in \eqref{eq:ellipse} from \(1-4a(1-2da)X\) gives
\((4a^2-\alpha^2/d)X(2d-X)\ge0\), which proves the second inequality.
Let \(z_\pm\) be the roots of \(z^2-\mu z+b=0\).
For \(b\in(-1,1)\), the quadratic Schur--Cohn criterion gives
\(|z_\pm|\le1\) if and only if \(E(\mu)\le1\), with the
same equivalence for strict inequalities.
Thus \eqref{eq:ellipse} yields \(|z_\pm|<1\) for \(X>0\);
at \(X=0\), the roots are \(1\) and \(b\).

To quantify the decay, consider a root \(z=re^{{\rm i}\varphi}\) with \(r\ge1/2\). For fixed \(\varphi\), let
\(F_\varphi(r)=E(re^{{\rm i}\varphi}+b r^{-1}e^{-{\rm i}\varphi})\).
Then \(F_\varphi(1)=1\), and \(|F_\varphi'(r)|\) is bounded uniformly in \(\varphi\)
for \(1/2\le r\le1\), with \(b\) fixed. Since \(\mu=z+b/z\), \eqref{eq:ellipse} and
the mean value theorem give
\(4a(1-2da)X\le1-F_\varphi(r)\le C(1-r)\).
For \(r<1/2\), the bound \(X\le2d\) also gives \(1-r\ge cX\). Thus
\begin{equation}\label{eq:root-decay}
 |z_\pm|\le1-c_*X
\end{equation}
for some \(c_*>0\) depending only on the fixed parameters.
Choose \(X_0>0\) with \(c_*X_0<1\), small enough that the two roots are separated by a
fixed positive distance for \(0\le X\le X_0\); this is possible because
they are \(1,b\) at \(X=0\) and \(1-b>0\).
The modal multiplier of \(\mathcal K^{(k)}\) is
\[
 \kappa^{(k)}(\mu)=\sum_{r=0}^kz_+^{k-r}z_-^r
     =\frac{z_+^{k+1}-z_-^{k+1}}{z_+-z_-}
       \quad(z_+\ne z_-).
\]
For \(X\le X_0\), the quotient formula and \eqref{eq:root-decay} give
\(|\kappa^{(k)}(\mu)|\le Ce^{-ckX}\). For \(X\ge X_0\), the sum formula gives
\(|\kappa^{(k)}(\mu)|\le(k+1)q^k\), where \(q=1-c_*X_0<1\).
Choosing \(c>0\) small enough that \(2dc<-\tfrac12\log q\) gives
\((k+1)q^k\le Ce^{-ckX}\) throughout this second region.
Only the quotient formula requires separated roots. The sum formula
remains valid at a double root, so the exponential bound holds for all
phases. Normality of the symbol and Parseval's identity give the first
estimate in \eqref{eq:kernel}.
For the second, use \(|\sin\theta_i|\le\sqrt{2X}\) and
\(\sup_{0\le X\le2d}\sqrt X e^{-c kX}\le C(k+1)^{-1/2}\).
\end{proof}

Write \(Z^n=\|\bm z^n\|_h\). For \(1\le j<n\), the nonlinear flux difference
at step \(j\) in \eqref{eq:two-step-error} is propagated by
\(\mathcal K^{(n-1-j)}\) after taking a centered difference. By
\eqref{eq:kernel}, its contribution to \(Z^n\) is bounded by
\(Ch(n-j)^{-1/2}Z^j\). Variation of constants, the first-step and residual
bounds, and extension of the sum to \(j=0\) give
\begin{equation}\label{eq:volterra}
 Z^n\le A+C_{\rm nl}h\sum_{0\le j<n}(n-j)^{-1/2}Z^j,\qquad
 A=C\left(\|\bm e^0\|_h+\sum_{0\le j<J}\|\bm r^j\|_h\right),\quad n\le J.
\end{equation}
The constant \(C_{\rm nl}\) is independent of \(h\). Choose the constant in
\(A\) large enough to cover \(n=0\). Substituting \eqref{eq:volterra} once
into its own convolution term gives a factor of \(h^2\) multiplying the
convolution of the kernel with itself. Since
\(\sum_{r=1}^{m-1}[r(m-r)]^{-1/2}\le4\) and
\(\sum_{r=1}^nr^{-1/2}\le2\sqrt n\), this gives
\(Z^n\le A(1+2C_{\rm nl}h\sqrt J)+4C_{\rm nl}^2h^2\sum_{0\le j<n}Z^j\).
The discrete Gronwall inequality and \(Jh^2\le T/\alpha\) yield
\(\max_{n\le J}Z^n\le C_TA\). Finally, \eqref{eq:OTRT-update} gives
\(\|\bm e^{n+1}\|_h\le|b|\,\|\bm e^n\|_h+C\|\bm z^n\|_h+\|\bm r^n\|_h\).
Iterating this bound and summing the geometric series in \(|b|<1\) proves \eqref{eq:comparison-stability}.
This completes the proof of Theorem~\ref{thm:stability}.

\begin{remark}[A CTRT rate outside the sufficient energy interval]
\label{rem:otrt-outside-energy}
Take \(d=2\), \(a=\alpha=1/5\), and \(\nu=1/10\). Then
\(\vartheta=1/2\), \(s_-=20/11\), and CTRT gives
\(s_+=2/11\). Here \(\sigma_-=1/20\) and \(\sigma_+=5\), so
\[
 4\sigma_+\sigma_-=1
 <\vartheta^2(\sigma_++\sigma_-)^2=\frac{10201}{1600}.
\]
The sufficient energy condition \eqref{eq:TRT-energy-condition} therefore fails for
this pair. The nonlinear comparison estimate still follows from
Lemma~\ref{lem:otrt-kernel} and the two-step recurrence.
\end{remark}

\section{Uniform error expansions and initialization accuracy}\label{sec:expansions}
For the comparison polynomial \eqref{eq:comparison-family} of degree \(L\), the
one-step residual is \(O_h(h^{L+1})\). The stability estimate bounds the error
accumulated over \(O(h^{-2})\) time steps. We use this bound to show that the
moments satisfy the hypotheses of Theorem~\ref{thm:stability} throughout \([0,T]\).

\subsection{Residual estimate and proof of the main theorem}
\label{sec:finite-theorem}\label{sec:error-transfer}
For the compatible degree-\(L\) family, define its one-step residual by
\[
 \bm r_L^n=\widehat{\bm f}_L(t_{n+1})
                -\mathcal U_h^n(\widehat{\bm f}_L(t_n)).
\]

\begin{lemma}[Residual of a finite comparison family]
\label{lem:finite-comparison-residual}
For an integer \(L\ge3\), take the compatible coefficients of
Section~\ref{sec:hierarchy} through degree \(L\). For \(0\le k\le L\), suppose that
\(\partial_x^\beta\partial_t^c\bm f_{[k]}\) is bounded on \([0,T]\times\mathbb T^d\) for all spatial multi-indices \(\beta\) and nonnegative integers \(c\) such that \(|\beta|+c\le L+1-k\).
Then, for sufficiently small \(h\), the comparison density is positive and
\[
 \max_{t_{n+1}\le T}\|\bm r_L^n\|_h\le C_Lh^{L+1}.
\]
The constant depends on the stated derivative bounds and fixed parameters,
but not on \(h\) or \(n\).
\end{lemma}
\begin{proof}
By moment compatibility, \(\mathcal M\widehat{\bm f}_L=\sum_{k=0}^L h^k\Id_h\bm w_{[k]}\)
has density \(1+O(h^2)\) uniformly in space and time. Thus the equilibrium
map has bounded derivatives on the comparison states for small \(h\).
Expand the equilibrium of the continuous moment polynomial in \(h\) through
degree \(L\) and sample to obtain \(\Id_h\bm M_{[k]}\). After inverse streaming,
expand \(h^k\bm f_{i,[k]}(\bm x+h\bm e_i,t_n+\alpha h^2)\) for each direction
\(i\), retaining terms with \(k+b+2c\le L\). The stated mixed-derivative bounds
give a uniform \(O(h^{L+1})\) remainder. The operators \(\mathcal H_\ell\) in
\eqref{eq:Lell} give the shift coefficients, so \eqref{eq:population-recursion}
cancels every term through degree \(L\), including the degree-three force.
The pointwise bound implies the grid-norm bound, which streaming preserves.
\end{proof}

\begin{proof}[Proof of Theorem~\ref{thm:finite}]
Choose \(0<c_0<1\) and
\(B>\|\bm v\|_{L^\infty([0,T]\times\mathbb T^d)}+1\).
At time \(t_n\), write
\((\widehat\rho_h,\widehat{\bm q}_h^\top)^\top=\mathcal M\widehat{\bm f}_L(t_n)\).
We have \(\widehat\rho_h=1+O(h^2)\) and
\(\widehat{\bm q}_h=h\Id_h\bm v(t_n)+O(h^3)\) uniformly in space and time.
For small \(h\), these moments lie at least \(ch\) inside the admissible set
\(\{\rho\ge c_0,\ |\bm q|\le Bh\}\).
The initial population error is \(O_h(h^{2m+4})\) by hypothesis. For the
finite preparation this follows by truncating \eqref{eq:comparison-family}
after degree \(K=L-2=2m+3\). At \(n=0\), the grid inverse inequality
bounds the pointwise moment error by \(Ch^{2m+4-d/2}=o(h)\) for \(d=2,3\),
so the initial moments are admissible.

Suppose \(J\) is the first index with \(t_J\le T\) at which the numerical
moments leave the admissible set. Theorem~\ref{thm:stability} applies
through level \(J\) because its hypotheses concern only the preceding
levels. The \(O_h(h^{L+1})\) residual bound of
Lemma~\ref{lem:finite-comparison-residual} and \(J\alpha h^2\le T\) give
\[
 \max_{n\le J}\|\bm f_h^n-\widehat{\bm f}_L(t_n)\|_h
 \le C_T\bigl(h^{2m+4}+Jh^{L+1}\bigr)
 \le C_mh^{2m+4}.
\]
At level \(J\), the grid inverse inequality again bounds the pointwise
moment error by \(Ch^{2m+4-d/2}=o(h)\). For small \(h\) this is less than
\(ch/2\), contradicting the choice of \(J\). Hence the density stays
positive, the update is defined through \(T\), and the same estimate gives
\eqref{eq:finite-population} throughout the interval.

Define \(\widehat{\bm u}_h=\widehat{\bm q}_h/(h\widehat\rho_h)\) and \(\widehat
p_h=(\widehat\rho_h-1)/h^2\). With \(\bm e=\bm f_h^n-\widehat{\bm f}_L(t_n)\) at a
fixed time level, the recovery formulas give
\[
 \bm u_h-\widehat{\bm u}_h
 =\frac{\bm q_h-\widehat{\bm q}_h}{h\rho_h}
   +\widehat{\bm u}_h\frac{\widehat\rho_h-\rho_h}{\rho_h},
 \qquad p_h-\widehat p_h=(\rho_h-\widehat\rho_h)/h^2.
\]
The density lower bound and bounded comparison velocity imply
\begin{equation}\label{eq:physical-loss}
 \|\bm u_h-\widehat{\bm u}_h\|_h\le Ch^{-1}\|\bm e\|_h,
 \qquad
 \|p_h-\widehat p_h\|_h\le Ch^{-2}\|\bm e\|_h.
\end{equation}
The errors relative to the comparison velocity and pressure are therefore
\(O_h(h^{2m+3})\) and \(O_h(h^{2m+2})\), respectively. By moment compatibility
and parity, truncating either comparison field after the term of degree
\(2m\) leaves a remainder of order \(O_h(h^{2m+2})\).
This proves \eqref{eq:finite-u}--\eqref{eq:finite-p}.
\end{proof}

More generally, suppose \(\|\bm f_h^0-\widehat{\bm f}_L(0)\|_h=O(h^s)\). The same argument gives
\begin{equation}\label{eq:comparison-budget}
\begin{aligned}
 \beta&=\min\{s,L-1\},&
 \|\bm f_h^n-\widehat{\bm f}_L(t_n)\|_h&=O(h^\beta),\\
 \|\bm u_h-\widehat{\bm u}_h\|_h&=O(h^{\beta-1}),&
 \|p_h-\widehat p_h\|_h&=O(h^{\beta-2}),
\end{aligned}
\end{equation}
uniformly for \(t_n\le T\) when \(\beta>1+d/2\) and \(h\) is sufficiently small. The mesh threshold depends on the coefficient bounds, the fixed parameters and the constant in the initial error bound. Supplementary Section~\ref{supp-sec:numerical-density} gives a coarse-grid example in which the minimum density is initially positive and becomes negative after one step.

\subsection{Error bounds for equilibrium initialization}
\label{sec:consequences}\label{app:equilibrium}
\label{sec:equilibrium-convergence}
We next determine the accuracy obtained from equilibrium initial
populations. This initialization reproduces the sampled initial velocity and pressure exactly, but need not satisfy the higher-order compatibility conditions
of Theorem~\ref{thm:finite}. Specifically, we set
\begin{equation}\label{eq:equilibrium-initial-data}
\begin{aligned}
 \rho_h^0&=1+h^2\Id_h\pressure(0), & \bm q_h^0&=h\rho_h^0\Id_h\bm v^0,\\
 \bm w_h^0&=(\rho_h^0,(\bm q_h^0)^\top)^\top, & \bm f_h^0&=\bm M(\bm w_h^0).
\end{aligned}
\end{equation}
The initial discrepancy from \(\widehat{\bm f}_5(0)\) may contain a term
of order \(h^2\) with zero moment. We add the corresponding geometrically
decaying kinetic layer to the comparison polynomial. This reduces the
initial discrepancy to \(O_h(h^3)\) without changing the comparison moments.

\begin{theorem}[Equilibrium-initialization error]\label{thm:equilibrium-initialization}
Under the smoothness and fixed-parameter assumptions of
Theorem~\ref{thm:finite}, equilibrium initialization gives a numerical
solution with positive density up to \(T\), for sufficiently small \(h\), and
\begin{equation}\label{eq:equilibrium-velocity-bound}
 \max_{t_n\le T}\|\bm u_h^n-\Id_h\bm v(t_n)\|_h\le C_Th^2,\qquad
 \max_{t_n\le T}\|p_h^n-\Id_h\pressure(t_n)\|_h\le C_Th .
\end{equation}
More precisely, let \(\mathcal D_{\rm kin}=\Id-\mathcal C\) and \(\bm b=(\mathcal
C^{-1}\mathcal H_1\bm f_{[1]})(0)\). Then
\begin{equation}\label{eq:equilibrium-composite-bound}
 \max_{t_n\le T}\|\bm f^n-\widehat{\bm f}_5(t_n)
                 -h^2\mathcal D_{\rm kin}^n\Id_h\bm b\|_h\le C_Th^3 .
\end{equation}
\end{theorem}
\begin{proof}
The first population coefficients satisfy
\(\bm f_{[0]}=\bm M_{[0]},\ \bm f_{[1]}=\bm M_{[1]}\), and
\(\bm f_{[2]}=\bm M_{[2]}-\mathcal C^{-1}\mathcal H_1\bm f_{[1]}\).
The equilibrium maps evaluated at the prescribed initial moments and at the
compatible initial moments agree through degree two. Hence \(\bm f_h^0-\widehat{\bm
f}_5(0)=h^2\Id_h\bm b+O_h(h^3)\).
Directly from \eqref{eq:equilibrium},
\[
 [\bm b_{\pm i}]_\rho=\tfrac{\alpha s_+^{-1}}2\partial_i v_i^0,\qquad
 [\bm b_{\pm i}]_q=\pm as_-^{-1}\partial_i\bm v^0,\qquad \bm b_0=0.
\]
Summing the density components gives \(\alpha s_+^{-1}\nabla\cdot\bm v^0=0\). The
momentum components cancel in opposite pairs, so \(\mathcal M\bm b=0\).

To account for this leading initial difference, choose
\(\max\{|1-s_+|,|1-s_-|\}<\kappa<1\) and set
\(\bm\ell^n=h^2\mathcal D_{\rm kin}^n\Id_h\bm b\).
Then
\begin{equation}\label{eq:equilibrium-layer-moments}
 \mathcal M\bm\ell^n=0,\qquad \|\bm\ell^n\|_h\le Ch^2\kappa^n ,
\end{equation}
because \(\mathcal M\mathcal D_{\rm kin}=(1-s_+)\mathcal M\) and \(\mathcal D_{\rm kin}^n=(1-s_+)^n\mathcal P_++(1-s_-)^n\mathcal P_-\).

The composite family \(\widetilde{\bm f}^{\,n}=
\widehat{\bm f}_5(t_n)+\bm\ell^n\) has unchanged moments. Its residual is exactly
\begin{equation}\label{eq:equilibrium-composite-residual}
 \widetilde{\bm r}^{\,n}=\bm r_5^n+(\Id-\mathcal T_h)\bm\ell^{n+1}.
\end{equation}
Smoothness of \(\bm b\) gives
\(\|\widetilde{\bm r}^{\,n}\|_h\le Ch^6+Ch^3\kappa^{n+1}\).
Summing the residual norms up to \(T\) gives \(O(h^3)\), the same order
as the initial discrepancy from the composite sequence.
Theorem~\ref{thm:stability} therefore gives
\eqref{eq:equilibrium-composite-bound} up to and including the first
possible exit. The pointwise moment error is \(O(h^{3-d/2})=o(h)\) by
the inverse inequality, so the argument of Theorem~\ref{thm:finite}
preserves \(\rho\ge c_0\) and \(|\bm q|\le Bh\) through \(T\).

Taking moments removes the kinetic layer. Equation~\eqref{eq:physical-loss}
and the \(O_h(h^2)\) comparison-field errors give
\eqref{eq:equilibrium-velocity-bound}.
\end{proof}

Supplementary Section~\ref{supp-sec:smooth-initial-budget} treats the initial moment
error separately from the smooth zero-moment part of the initial population error.

\subsection{Sharpness of the equilibrium error bounds}
\label{sec:equilibrium-acoustic-example}
For the stationary solution below, the leading kinetic layer vanishes.
Even so, the velocity and pressure errors of the nonlinear scheme attain
the orders in \eqref{eq:equilibrium-velocity-bound}. Take
\(s_+=s_-=1\), so that \(\nu=a/\alpha\), and prescribe the solution of \eqref{eq:NS}
given by
\begin{equation}\label{eq:equilibrium-acoustic-data}
 \bm v=0,\qquad \pressure(\bm x)=\cos(kx_1),\qquad
 \bm F=\nabla\pressure,\qquad k=2\pi .
\end{equation}
For example \(a=\alpha=1/(2d+1)\) is admissible in both dimensions.

\begin{proposition}[Sharp velocity and pressure orders]
\label{prop:equilibrium-acoustic-sharpness}
With equilibrium data for \eqref{eq:equilibrium-acoustic-data} and
\(\gamma=(\nu-\alpha/2)k^2>0\), the nonlinear numerical solution satisfies
\begin{align}
 p_h^n-\Id_h\pressure
 &=-\nu kh e^{-\gamma t_n}\sin(kt_n/h)\Id_h\cos(kx_1)+O_h(h^2),
       \label{eq:equilibrium-acoustic-pressure}\\
 \bm u_h^n
 &=-\nu kh^2[1-e^{-\gamma t_n}\cos(kt_n/h)]
                    \Id_h\sin(kx_1)\bm e_1+O_h(h^3),
       \label{eq:equilibrium-acoustic-velocity}
\end{align}
uniformly for \(t_n\le T\). Choose \(n(h)\) so that \(t_{n(h)}\) is nearest to \(\pi h/(2k)\). As \(h\to0\),
\begin{equation}\label{eq:equilibrium-acoustic-lower-bound}
 \frac{\|p_h^{n(h)}-\Id_h\pressure\|_h}{h}\longrightarrow\frac{\nu k}{\sqrt2},
 \qquad
 \frac{\|\bm u_h^{n(h)}\|_h}{h^2}\longrightarrow\frac{\nu k}{\sqrt2}.
\end{equation}
\end{proposition}
\begin{proof}
The numerical update preserves the subspace of moment fields depending only on \(x_1\) and having zero transverse momentum, and the initial data belong to this subspace.
For \(r_h=\rho_h-1\) and \(q_h=(\bm q_h)_1\), unit relaxation gives exactly
\begin{equation}\label{eq:equilibrium-acoustic-recurrence}
\begin{aligned}
 r_h^{n+1}&=\mathcal W_hr_h^n-\alpha\mathcal E_1^{\rm c}q_h^n,\\
 q_h^{n+1}&=\mathcal W_hq_h^n
 -\alpha\mathcal E_1^{\rm c}\left(r_h^n+\frac{(q_h^n)^2}{1+r_h^n}\right)
                -\alpha h^3k\Id_h\sin(kx_1).
\end{aligned}
\end{equation}
Here \(\mathcal W_h=\Id+a(\mathcal E_1+\mathcal E_1^{-1}-2\Id)\)
on this subspace, and initially
\(r_h^0=h^2\Id_h\cos(kx_1),\ q_h^0=0\).

Dropping the quadratic term gives the moment equations for the scheme linearized at
rest, with the same initial populations. Write the density perturbation and the
longitudinal momentum as \(r_{\rm lin}^n=R^n\Id_h\cos(kx_1)\) and \(q_{\rm
lin}^n=J^n\Id_h\sin(kx_1)\), respectively. Set \(\zeta^n=R^n+{\rm i}J^n\) and
\(\lambda_h=1-4a\sin^2(kh/2)+{\rm i}\alpha\sin(kh)\). The amplitudes satisfy
\(\zeta^{n+1}=\lambda_h\zeta^n-{\rm i}\alpha h^3k\), with \(\zeta^0=h^2\). Solving
this scalar recurrence gives
\begin{equation}\label{eq:equilibrium-acoustic-mode-solution}
 \zeta^n=\zeta_*+\lambda_h^n(h^2-\zeta_*),\qquad
 \zeta_*=\frac{-{\rm i}\alpha h^3k}{1-\lambda_h}
            =h^2-{\rm i}\nu kh^3+O(h^4).
\end{equation}
Taylor expansion as \(h\to0\) gives
\(\log|\lambda_h|=-(a-\alpha^2/2)k^2h^2+O(h^4)\) and
\(\arg\lambda_h=\alpha kh+O(h^3)\). Thus, for \(n\alpha h^2=t_n\le T\),
\(\lambda_h^n=e^{-\gamma t_n}e^{{\rm i}kt_n/h}(1+O(h))\).
Real and imaginary parts give \eqref{eq:equilibrium-acoustic-pressure}
and \eqref{eq:equilibrium-acoustic-velocity} for the linearized scheme.
Its density is \(1+O(h^2)\) and scaled momentum \(O(h^3)\) pointwise.

Use the linearized populations as a comparison sequence with moment vector \(\bm
w_{\rm lin}^n=(1+r_{\rm lin}^n,(q_{\rm lin}^n\bm e_1)^\top)^\top\). By
\eqref{eq:Ndecomp}, their residual in the nonlinear update is \(-\mathcal T_h\bm
n(\bm w_{\rm lin}^n)=O_h(h^6)\). The two sequences start from the same populations.
The comparison estimate gives a population difference of \(O_h(h^4)\), hence a
pointwise moment difference of \(O(h^{4-d/2})=o(h)\). The first-exit argument
therefore gives admissibility through \(T\). The nonlinear and linearized pressure
and velocity differ by \(O_h(h^2)\) and \(O_h(h^3)\), respectively.
At the selected time level \(kt_n/h=\pi/2+O(h)\) and
\(e^{-\gamma t_n}\to1\); the sine and cosine grid norms equal
\(1/\sqrt2\) for \(N>2\). This proves \eqref{eq:equilibrium-acoustic-lower-bound}.
\end{proof}
For general equilibrium data, \eqref{eq:equilibrium-layer-moments} gives a kinetic
layer with physical decay time \(O(h^2)\). For each fixed \(m\), its grid norm is
\(O(h^m)\) once \(t_n\ge C_mh^2|\log h|\), with \(C_m\) sufficiently large. For the
stationary solution above, \(\bm b=0\). The compatible initial fields differ
from the exact initial fields by \(O(h^2)\), as computed in Supplementary
Section~\ref{supp-sec:first-corrector}. The \(O(h^3)\) mismatch in the initial
populations excites an acoustic oscillation. Its phase advances by \(2\pi\)
over a time interval of length \(2\pi h/k\), while the envelope decays on
the time scale \(1/\gamma\). On every fixed subinterval of \((0,T]\) of
positive length, the maximum pressure error is of
order \(h\). This oscillation prevents a smooth even-power expansion with
grid-independent coefficients.

\subsection{Finite preparation for Richardson extrapolation}
\label{sec:richardson}\label{sec:extrapolation-grid}
\label{sec:extrapolation-accuracy}\label{sec:high-order-budget}
For a fixed integer \(r\ge0\), let \(\bm q=(q_0,\ldots,q_r)\) consist of
distinct positive integer refinement factors with \(q_0=1\).
Initialize all grids from the same continuous coefficients.
Let \(\Id_h^{h/q_j}\) denote restriction from \(\Lambda_{h/q_j}\) to
\(\Lambda_h\). For either recovered field \(U\), define the Richardson
extrapolate by
\begin{equation}\label{eq:general-richardson}
 (\mathscr R_{\bm q}(h)U)(t_n)
 =\sum_{j=0}^r w_j\Id_h^{h/q_j}U_{h/q_j}^{nq_j^2},\qquad
 w_j=\prod_{\substack{k=0\\k\ne j}}^r \frac{q_j^2}{q_j^2-q_k^2}.
\end{equation}

\begin{corollary}[Finite preparation for any fixed extrapolation order]
\label{cor:richardson-accuracy}
Under the smoothness and parameter assumptions of Theorem~\ref{thm:finite}, fix
\(r\) and the refinement factors as above, and initialize through degree \(K=2r+3\).
At the common discrete times,
\[
 \max_{t_n\le T}\bigl(
 \|(\mathscr R_{\bm q}(h)\bm u)(t_n)-\Id_h\bm v(t_n)\|_h+
 \|(\mathscr R_{\bm q}(h)p)(t_n)-\Id_h\pressure(t_n)\|_h\bigr)
 \le C_{r,\bm q}h^{2r+2}.
\]
The constants and small-mesh threshold may depend on the fixed
\(r,\bm q\), as well as the parameters and coefficient bounds.
\end{corollary}
\begin{proof}
Theorem~\ref{thm:finite} with \(m=r\) and \(L=2r+5\) gives the same
correctors on all grids. The \(w_j\) are the Lagrange weights for evaluation
at zero on the nodes \(q_j^{-2}\). Thus \(\sum_jw_j=1\) and
\(\sum_jw_jq_j^{-2s}=0\) for \(1\le s\le r\), so the first \(r\) error
terms cancel. By \eqref{eq:gridnorm},
\(\|\Id_h^{h/q_j}z\|_h\le q_j^{d/2}\|z\|_{h/q_j}\).
The weighted sum of the restricted remainders is therefore bounded by
\(C_rh^{2r+2}\sum_j|w_j|q_j^{d/2-2r-2}\).
\end{proof}
For pressure modulo constants, project the restricted, extrapolated pressure
error by \(\mathcal P_{0,h}z=z-\mean{z}_h\), where
\(\mean{z}_h=h^d\sum_{x\in\Lambda_h}z(x)\). This orthogonal projection preserves
the bound. The experiments in Section~\ref{sec:high-order-numerics} use \eqref{eq:general-richardson} with \(q_j=j+1\). For the dyadic grids in Supplementary Section~\ref{supp-sec:numerics}, \(R_r(h)=\mathscr R_{(2^j)_{j=0}^r}(h)\) satisfies
\begin{equation}\label{eq:richardson-recursive}
 R_0(h)U=U_h,\qquad
 R_r(h)U=\frac{4^r\Id_h^{h/2}R_{r-1}(h/2)U-R_{r-1}(h)U}{4^r-1}.
\end{equation}
The finest resolution is \(2^rN\) for dyadic grids and \((r+1)N\) for
\(q_j=j+1\). For any such refinement factors, \(\sum_j|w_j|\) bounds the amplification of
perturbations in the restricted fields.

Let \(\bm d^0\) denote a perturbation of the initial populations and
\(\bm\varepsilon^j\) an additive perturbation of the update at step \(j\).
Since pressure recovery costs two powers of \(h\), the following condition
suffices to retain order \(2r+2\) in both fields under the same admissibility
assumptions.
\begin{equation}\label{eq:preparation-budget}
 K=2r+3,\quad L=K+2,\qquad
 \|\bm d^0\|_h+\sum_{t_{j+1}\le T}\|\bm\varepsilon^j\|_h=O(h^{2r+4}).
\end{equation}
Degree \(L\) is used in the proof. Initialization requires only degree \(K\),
and individual flows may need fewer terms. There are \(O(h^{-2})\) steps, so
\(\|\bm\varepsilon^j\|_h=O(h^{2r+6})\) uniformly in \(j\) suffices for the sum.
Supplementary Section~\ref{supp-sec:implementation} gives coefficient tolerances.
Whether fixed precision suffices under refinement depends on accumulated rounding error.

\section{Numerical verification of the error estimates}\label{sec:numerics}
We examine the leading error coefficients, the effect of successive Richardson
cancellations, and the acoustic oscillations after equilibrium initialization.

\subsection{Grid-independent leading error coefficients}
\label{sec:vector-diagnostic}
We compute a single pair of correctors \((\bm u_1,p_1)\) from
Proposition~\ref{prop:hierarchy} independently of the lattice Boltzmann
solutions. If these correctors describe the leading errors on all grids
as in Theorem~\ref{thm:finite}, subtracting the \(h^2\) terms should leave
\(O(h^4)\) remainders in both fields. On the periodic unit square, we
prescribe the velocity by
\begin{equation}\label{eq:direct-manufactured-velocity}
\begin{aligned}
 \psi(x,y)&=0.05\{\sin(2\pi x)+\tfrac14\sin(4\pi x)\}\sin(2\pi y),\\
 \bm V&=(\partial_y\psi,-\partial_x\psi)^\top,
 \qquad \bm v=e^{-t}\bm V,
\end{aligned}
\end{equation}
and the pressure by
\begin{equation}\label{eq:nonzero-pressure-data}
 \pressure(x,y,t)=e^{-2t}P(x,y),\qquad
 P(x,y)=0.02\{\cos(2\pi x)+\tfrac12\sin(2\pi(x+y))\}.
\end{equation}
The force follows from \eqref{eq:NS}. We use D2N5 with \(a=\alpha=1/5\),
\(\nu=1/10\), CTRT, \(K=5\), and \(T=1/20\).
For \(j=0,1\), set
\begin{equation}\label{eq:common-coefficient-errors}
\begin{aligned}
 E_{u,j}&=\max_{t_n\le T}\|\bm u_h^n-\Id_h(\bm v+jh^2\bm u_1)(t_n)\|_h,\\
 E_{p,j}&=\max_{t_n\le T}\|\mathcal P_{0,h}[p_h^n-\Id_h(\pressure+jh^2p_1)(t_n)]\|_h.
\end{aligned}
\end{equation}
In IEEE double precision (binary64), the observed orders for velocity and
pressure on the two finest grids (\(N=64,128\)) are \(2.002\) and \(2.003\).
After subtraction of the \(h^2\) terms, they rise to \(4.010\) and \(3.994\),
respectively (Table~\ref{tab:revision-nonzero-pressure}). All four grids satisfy
\(\rho_h\ge1/2\) and \(|\bm q_h|/h\le1\) at every time level.
Supplementary Section~\ref{supp-sec:nonzero-pressure-diagnostic} gives the corrector sources
and checks the correctors at a higher Fourier cutoff and with tighter time-integration parameters.
The zero-pressure test gives the same orders
(Supplementary Table~\ref{supp-tab:vector-expansion}).
\begin{table}[htbp]\centering\small
\caption{Maximum discrete \(L^2\) errors over all time levels, including
\(t=0\), for the nonzero-pressure problem \eqref{eq:nonzero-pressure-data}
(D2N5, CTRT, \(K=5\)). Columns with \(j=0\) give the errors relative to
the exact fields. Columns with \(j=1\) give the remainders after subtracting
the first continuous corrections.}
\label{tab:revision-nonzero-pressure}
\begin{tabular}{@{}rrrrr@{}}\toprule
$N$ & $E_{u,0}$ & $E_{u,1}$ & $E_{p,0}$ & $E_{p,1}$\\\midrule
16 & $3.741\times10^{-3}$ & $2.107\times10^{-4}$ & $6.184\times10^{-3}$ & $1.290\times10^{-3}$\\
32 & $9.141\times10^{-4}$ & $1.220\times10^{-5}$ & $1.338\times10^{-3}$ & $7.087\times10^{-5}$\\
64 & $2.273\times10^{-4}$ & $7.534\times10^{-7}$ & $3.252\times10^{-4}$ & $4.343\times10^{-6}$\\
128 & $5.677\times10^{-5}$ & $4.676\times10^{-8}$ & $8.113\times10^{-5}$ & $2.725\times10^{-7}$\\
\midrule
\multicolumn{1}{@{}l}{Order, \(64\to128\)} & 2.002 & 4.010 & 2.003 & 3.994\\
\bottomrule\end{tabular}
\end{table}

\subsection{Finite preparation and Richardson cancellation}
\label{sec:high-order-numerics}\label{sec:numerical-manufactured}
\label{sec:numerical-beltrami}\label{sec:numerical-density}
We next eliminate error terms by combining solutions on different grids.
Here we measure errors at the final time \(T\). The extrapolation requires
no corrector fields at \(T\). For each base resolution \(N\), we use
\eqref{eq:general-richardson} with \(q_j=j+1\)
to combine solutions on grids with \(N,2N,\ldots,(r+1)N\) points in each
coordinate direction. Since \(T=\alpha/4\), the grid of resolution \(q_jN\)
takes \((q_jN)^2/4\) time steps. We define the errors at \(T\) by
\begin{equation}\label{eq:high-order-errors}
\begin{aligned}
 E_u(N)&=\|(\mathscr R_{\bm q}(h)\bm u)(T)-\Id_h\bm v(T)\|_h,\\
 E_p(N)&=\|\mathcal P_{0,h}\{(\mathscr R_{\bm q}(h)p)(T)-
                                      \Id_h\pressure(T)\}\|_h,
 \qquad h=1/N.
\end{aligned}
\end{equation}
We estimate the order of convergence from two successive base resolutions using
\begin{equation}\label{eq:high-order-rate}
 q_E=\frac{\log\{E(N_1)/E(N_2)\}}{\log(N_2/N_1)},\qquad N_1<N_2,
\end{equation}
where \(E=E_u\) or \(E_p\).
For the velocity \eqref{eq:direct-manufactured-velocity} with \(\pressure=0\)
and its corresponding force, we retain \(a,\alpha,\nu,T\) from the preceding
test. For \(K=13\) and \(r=5\), the observed orders for velocity and pressure
range from \(12.21\) to \(12.89\) across the two collision models (SRT and CTRT)
on the finest pair of base grids (\(N=20,24\)). For \(K=15\) and \(r=6\),
the orders on successive grid pairs range from \(13.20\) to \(17.53\),
with no clear trend toward fourteen (Supplementary
Tables~\ref{supp-tab:high-order-12} and~\ref{supp-tab:high-order-14}).

\begin{figure}[htbp]
\centering
\includegraphics{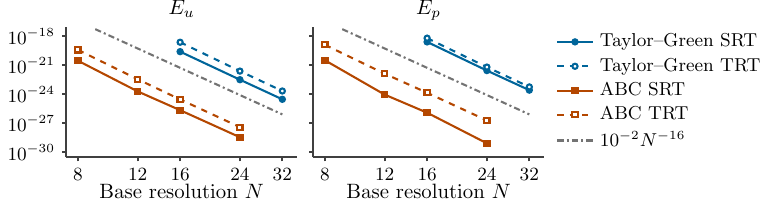}
\caption{Discrete \(L^2\) errors at \(T\) in velocity (left) and pressure
(right) after seven Richardson cancellations on \(N,2N,\ldots,8N\)
(\(K=19,\ \nu=0.1\)). We subtract the grid mean of the pressure error
before taking its norm. Gray dash-dotted lines show \(10^{-2}N^{-16}\).
The curves labeled TRT use CTRT. For the observed orders see
Supplementary Table~\ref{supp-tab:high-order-16}.}
\label{fig:seven-cancellations}
\end{figure}

For \(r=7\), Corollary~\ref{cor:richardson-accuracy} gives an \(O(h^{16})\)
error bound with \(K=17\). In the two unforced tests below, we use \(K=19\)
throughout. The flows are the Taylor--Green vortex \eqref{supp-eq:TG}
(D2N5, \(a=\alpha=1/5,\ T=1/20\)) and the
Arnold--Beltrami--Childress (ABC) flow \eqref{supp-eq:ABC} (D3N7,
\(a=\alpha=1/7,\ T=1/28\)). We compute the coefficients at 384 bits and
use 256 bits for sampling, evolution, field recovery, and extrapolation.
For the Taylor--Green vortex with SRT at \(\nu=0.1\), the observed order
of convergence for velocity increases by about two with each cancellation
(Table~\ref{tab:taylor-green-orders}). Figure~\ref{fig:seven-cancellations}
shows the errors in both fields at \(T\) after seven cancellations.
\begin{table}[htbp]
\centering
\caption{Observed orders of convergence for the Taylor--Green vortex with SRT,
\(\nu=0.1\), and \(K=19\). We estimate the orders from the velocity errors
at \(T\) on the two finest base grids (\(N=24,32\)).}
\label{tab:taylor-green-orders}
\setlength{\tabcolsep}{4pt}
\begin{tabular}{@{}l*{8}{r}@{}}
\toprule
Cancellations \(r\) & 0 & 1 & 2 & 3 & 4 & 5 & 6 & 7\\
\midrule
Target order \(2r+2\) & 2 & 4 & 6 & 8 & 10 & 12 & 14 & 16\\
Observed order & 2.01 & 4.01 & 6.02 & 8.12 & 10.13 & 12.17 & 14.21 & 16.23\\
\bottomrule
\end{tabular}
\end{table}

For the Taylor--Green vortex with SRT at \(\nu=0.1\), the pressure errors
on \(N=24,32\) give orders of \(14.30\) for \(r=6\) and \(16.21\) for \(r=7\).
At the same viscosity, both flows with CTRT give orders close to sixteen
on their finest pairs of base grids after seven cancellations.
For the ABC flow with SRT, the observed pressure orders on successive
pairs are \(20.18\), \(14.94\), and \(17.99\)
(Supplementary Table~\ref{supp-tab:high-order-16}).
At \(\nu=0.001\) and \(r=7\), the observed velocity orders with CTRT exceed
twenty on the two finest base grids for each of the three flows,
including the zero-pressure manufactured flow
(Supplementary Table~\ref{supp-tab:seven-cancellations}). These measurements
do not establish an asymptotic order above sixteen.

With the initial coefficients fixed, we repeated the Taylor--Green
computations at \(\nu=0.1\) using 384-bit arithmetic. In the norms of
\eqref{eq:high-order-errors}, the change in each extrapolated field was
less than \(8\times10^{-50}\) times the corresponding 256-bit error at
\(T\). For the ABC flow, we repeated the calculation only
on the individual grids \(N=8,12,16\)
(Supplementary Section~\ref{supp-sec:seven-cancellations}).

\subsection{Acoustic oscillations after equilibrium initialization}
\label{sec:acoustic-diagnostic}
For \(k=2\pi\), the sine factor in \eqref{eq:equilibrium-acoustic-pressure}
first reaches one at \(t=h/4\). At this time we divide the discrete \(L^2\)
norms of the pressure and velocity errors by \(h\) and \(h^2\), respectively.
For \(\nu=1\), both scaled norms approach the predicted limit \(2\pi/\sqrt2\)
as the grid is refined
(Supplementary Figure~\ref{supp-fig:revision-acoustic}). Over \(t_n\le 1/20\),
the maximum remainder norms in \eqref{eq:equilibrium-acoustic-pressure}--\eqref{eq:equilibrium-acoustic-velocity}
are consistent with \(O(h^2)\) for pressure and \(O(h^3)\) for velocity
(Supplementary Section~\ref{supp-sec:diagnostic-details}).

\FloatBarrier
\section{Conclusions}\label{sec:conclusions}
For the vectorial lattice Boltzmann method, we have shown that compatible
initialization yields uniform error expansions of arbitrary finite order
for velocity and pressure. We analyze the D2N5 and D3N7 models under diffusive scaling
with fixed admissible parameters. For smooth periodic
solutions of the incompressible Navier--Stokes equations, both expansions
contain only even powers of the mesh width \(h\), with grid-independent
coefficients.

We compute the initial populations from the initial velocity and the
values at \(t=0\) of the force and finitely many of its time derivatives.
Spatial differentiation and periodic Poisson solves suffice. The
construction leaves collision and streaming unchanged and requires no
time integration of the corrector equations. Although pressure recovery
amplifies density errors by \(h^{-2}\), our nonlinear stability analysis
shows that initialization through degree \(2r+3\) yields \(O(h^{2r+2})\)
remainders in the discrete \(L^2\) norm uniformly in time for each fixed
integer \(r\ge0\). The same Richardson weights on \(r+1\) grids therefore
give order \(2r+2\) for both fields.

In our stationary example, compatibility requires an \(O(h^2)\)
correction to the initial velocity even at rest.
Equilibrium initialization reproduces both initial fields exactly but
excites an acoustic oscillation that limits the uniform-in-time accuracy
of the pressure to first order.

In the high-precision Taylor--Green vortex test, we observed final-time
convergence orders close to sixteen for both fields after seven
Richardson cancellations. The estimate holds as \(h\to0\) with \(r\)
and the refinement factors fixed. With the finest grid held fixed,
additional cancellations sometimes increased the error. Open questions include how the error bounds depend on viscosity as \(\nu\to0\) and
which boundary schemes preserve the even-power expansions.

\section*{Declarations}
\addcontentsline{toc}{section}{Declarations}
We used generative AI to organize the paper, search the literature,
draft derivations and proofs, and develop and check code and figures.
The authors assume responsibility for all content.

\bibliographystyle{abbrvnat}
\bibliography{references}

\clearpage
\setcounter{section}{0}
\setcounter{figure}{0}
\setcounter{table}{0}
\renewcommand{\thesection}{SM\arabic{section}}
\renewcommand{\thefigure}{SM\arabic{figure}}
\renewcommand{\thetable}{SM\arabic{table}}
\renewcommand{\theHsection}{SM.\arabic{section}}
\renewcommand{\theHfigure}{SM.\arabic{figure}}
\renewcommand{\theHtable}{SM.\arabic{table}}

\markright{Supplementary material}
\thispagestyle{plain}
\pdfbookmark[0]{Supplementary material}{supplement}
\section*{Supplementary material}
Section~\ref{supp-sec:first-corrector} derives the divergence constraint on
the first velocity corrector for general two-relaxation-time (TRT) collision
rates. It also gives the first velocity and pressure correctors explicitly
for a stationary example.
Section~\ref{supp-sec:implementation} describes how to construct the initial
populations and control the errors in their coefficients.
Section~\ref{supp-sec:numerics} examines the leading correctors and the first three
Richardson extrapolation steps for the two-dimensional five-velocity (D2N5) and
three-dimensional seven-velocity (D3N7) models.
Section~\ref{supp-sec:high-order-details} gives the higher-order refinement results and
compares arithmetic precisions.
Section~\ref{supp-sec:diagnostic-details} examines the acoustic error of equilibrium initialization.
Section~\ref{supp-sec:auxiliary-initialization} treats moment and kinetic errors in the initial data separately.
Section~\ref{supp-sec:asymptotic-family} constructs a single initial family that realizes
all the finite-order expansions.
Numbers beginning with SM refer to this supplement. Bibliographic citations
refer to the list at the end of the main article.

\section{An explicit first corrector and finite preparation}
\label{supp-sec:first-corrector}
In the stationary example we set both relaxation rates to one and consider
a fluid at rest with pressure \(P(x_1)\). We compute the initial populations
through degree five and obtain the degree-three initialization by truncation.

\subsection{The first divergence source for general TRT rates}
Write \(p=\pressure\), \(\bm v=\bm u_0\), and
\(\bm m_1=\bm u_1+p\bm v\). For \(i=1,\ldots,d\) and \(\varepsilon\in\{-1,1\}\),
\(f_{\varepsilon i,\rho,[k]}\) denotes the coefficient of \(h^k\) in the density component of the population moving in direction \(\varepsilon\bm e_i\).
Write \(\tau_\pm=s_\pm^{-1}\) and \(\sigma_\pm=\tau_\pm-\tfrac12\), with \(\sigma_\pm\) as in
Section~\ref{sec:block-operators} of the main text. The recurrence
\eqref{eq:population-recursion} gives
\begin{align}
 f_{\varepsilon i,\rho,[1]}&=\varepsilon\tfrac\alpha2v_i,
       \label{supp-eq:first-density-coefficients}\\
 f_{\varepsilon i,\rho,[2]}&=a p-\tfrac{\alpha\tau_+}{2}\partial_i v_i,
       \notag\\
 f_{\varepsilon i,\rho,[3]}&=\varepsilon\left[
       \tfrac\alpha2(m_1)_i-a\tau_-\partial_i p
       +\tfrac{\alpha\tau_-\sigma_+}{2}\partial_i^2v_i
       -\tfrac{\alpha^2\tau_-}{2}\partial_t v_i\right].\notag
\end{align}
The corresponding rest coefficients are
\(f_{0,\rho,[1]}=f_{0,\rho,[3]}=0\) and
\(f_{0,\rho,[2]}=(1-2da)p\). The prescribed force has no density component.
Summing the degree-four population equations over all directions and using
\(\nabla\cdot\bm v=0\) gives the density residual
\begin{align}
 H_{4,\rho}
 &=\left[\mathcal M\{
       \mathcal H_1\bm f_{[3]}+
       \mathcal H_2\bm f_{[2]}+
       \mathcal H_3\bm f_{[1]}\}\right]_\rho\notag\\
 &=\alpha\left[\nabla\cdot\bm u_1+\partial_t p
       +\nabla\cdot(p\bm v)-\nu\Delta p
       +\left(\sigma_+\sigma_--\tfrac1{12}\right)
                       \sum_{i=1}^d\partial_i^3v_i\right].
       \label{supp-eq:first-density-residual}
\end{align}
Here \(\bm f_{[0]}\) is constant, so its derivatives vanish.
The coefficient of the third spatial derivatives before simplification is
\(\tau_-\sigma_+-\tau_+/2+1/6
 =\sigma_+\sigma_--1/12\).
Setting \(H_{4,\rho}=0\) proves
\eqref{eq:first-divergence-source}. In particular, the first
corrector need not be divergence free, even when the reference velocity
vanishes.

\subsection{A stationary pressure profile}
To see how a nonzero velocity corrector arises when \(\bm v=0\), consider a
stationary pressure that depends only on \(x_1\). Set
\begin{equation}\label{supp-eq:worked-pressure-data}
 \bm v=0,\qquad p=P(x_1),\qquad
 \bm F=P'(x_1)\bm e_1,\qquad \mean P=0,
 \qquad s_+=s_-=1,\quad \nu=a/\alpha,
\end{equation}
where \(P\) is smooth and periodic and the fixed parameters satisfy
\eqref{eq:stability-parameters}. The acoustic example in the main
article is \(P(x_1)=\cos(2\pi x_1)\). Primes below denote derivatives
with respect to \(x_1\).

Equation~\eqref{eq:first-divergence-source} reduces to
\(g_1=\nu P''\). The choice \(\PP\bm u_1(0)=0\) gives
\begin{equation}\label{supp-eq:worked-first-velocity}
 \bm u_1(0)=\nu P'\bm e_1 .
\end{equation}

To determine the pressure corrector, we use the exact recurrence for
the density perturbation \(r=\rho-1\) and the longitudinal component
\(q=(\bm q)_1\) of the scaled momentum. Let
\(\mathcal E\zeta(x_1)=\zeta(x_1+h)\). Unit relaxation gives
\begin{equation}\label{supp-eq:worked-moment-update}
\begin{aligned}
 r^{n+1}-r^n
   &=a(\mathcal E+\mathcal E^{-1}-2)r^n
              -\tfrac\alpha2(\mathcal E-\mathcal E^{-1})q^n,\\
 q^{n+1}-q^n
   &=a(\mathcal E+\mathcal E^{-1}-2)q^n
     -\tfrac\alpha2(\mathcal E-\mathcal E^{-1})
          \left(r^n+\frac{(q^n)^2}{1+r^n}\right)+\alpha h^3P'.
\end{aligned}
\end{equation}
For this flow, let \(m_1\) and \(m_2\) denote the coefficients of \(h^3\) and
\(h^5\) in \(q\). Then
\[
\begin{aligned}
 r&=h^2P+h^4p_1+\cdots,& q&=h^3m_1+h^5m_2+\cdots,\\
 \bm u_1&=m_1\bm e_1,& \bm u_2&=(m_2-Pm_1)\bm e_1 .
\end{aligned}
\]
The density equation at degree four and momentum equation at degree
five give, respectively,
\[
 aP''-\alpha m_1'=0,\qquad
 \partial_t m_1+p_1'=\nu m_1''-P'''/6.
\]
The quadratic flux starts at degree six and first enters the moment
update at degree seven, so it does not contribute to these equations.

In \eqref{eq:corrector}, \(\bm B_1=-P'''\bm e_1/6\) is a stationary gradient,
so its Leray projection vanishes. Since \(\bm v=0\), the solenoidal part of \(\bm
u_1\) solves the homogeneous heat equation with zero initial data and vanishes for
all \(t\).
Thus \(m_1(t)=\nu P'\), and the zero-mean pressure corrector is
\begin{equation}\label{supp-eq:worked-first-pressure}
 p_1=(\nu^2-\tfrac16)P''.
\end{equation}
Since \(p_1\) is also stationary, the density compatibility condition at order \(h^6\) becomes
\[
 a p_1''+\tfrac a{12}P''''
       -\alpha(m_2'+m_1'''/6)=0.
\]
Integration in \(x_1\) gives
\(m_2=\nu p_1'-\nu P'''/12+C(t)\).
To determine \(C(t)\), take the spatial mean of the degree-seven momentum equation
of the compatible hierarchy.
Since \(m_1\) is stationary and every flux term is a spatial derivative, \(\partial_t\mean{m_2}=0\).
The convention \(\PP\bm u_2(0)=0\) gives \(\mean{m_2(0)}=\nu\mean{PP'}=0\).
It follows that \(C(t)=0\), and hence
\begin{equation}\label{supp-eq:worked-second-momentum}
 m_2=\nu p_1'-\tfrac\nu{12}P''',\qquad
 \bm u_2(0)=\left[\nu p_1'-\tfrac\nu{12}P'''-\nu PP'\right]\bm e_1 .
\end{equation}
Thus the data required for degree-five preparation follow from finitely
many derivatives of \(P\), without any preliminary time evolution.
For \(P=\cos(kx_1)\), \(k=2\pi\), these formulas become
\[
 \bm u_1=-\nu k\sin(kx_1)\bm e_1,\qquad
 p_1=(\tfrac16-\nu^2)k^2\cos(kx_1),\qquad
 m_2=\nu(\nu^2-\tfrac14)k^3\sin(kx_1).
\]

\subsection{Population coefficients through degree five}
Substitution of the moment coefficients into \eqref{eq:population-recursion}
determines the initial population coefficients in each direction, including the rest
direction.
Set \(\omega_0=1-2da\) and \(\delta_{j1}=1\) if \(j=1\), zero
otherwise. The degree-zero populations are
\(\bm f_{\varepsilon j,[0]}=(a,\bm0^\top)^\top\) and
\(\bm f_{0,[0]}=(\omega_0,\bm0^\top)^\top\), and
\(\bm f_{i,[1]}=0\). With density in the first component and
scaled momentum in the remaining components, the coefficients for the moving directions are
\begin{align}
 \bm f_{\varepsilon j,[2]}
   &=\begin{pmatrix}aP\\ \varepsilon\alpha P\bm e_j/2\end{pmatrix},
       \label{supp-eq:worked-moving-coefficients}\\
 \bm f_{\varepsilon j,[3]}
   &=\begin{pmatrix}
       -\varepsilon a\delta_{j1}P'/2\\
       (a\nu-\alpha\delta_{j1}/2)P'\bm e_1
      \end{pmatrix},\notag\\
 \bm f_{\varepsilon j,[4]}
   &=\begin{pmatrix}
       a p_1\\
       \varepsilon\alpha p_1\bm e_j/2
       +\varepsilon\delta_{j1}(\alpha/4-a\nu)P''\bm e_1
      \end{pmatrix},\notag\\
 \bm f_{\varepsilon j,[5]}
   &=\begin{pmatrix}
       -\varepsilon\alpha\delta_{j1}m_2/2\\
       a m_2\bm e_1
      \end{pmatrix}.\notag
\end{align}
The coefficients for the rest population include the forcing term in that direction. They are
\begin{equation}\label{supp-eq:worked-rest-coefficients}
\begin{aligned}
 \bm f_{0,[2]}&=\begin{pmatrix}\omega_0P\\\bm0\end{pmatrix},&
 \bm f_{0,[3]}&=\begin{pmatrix}0\\(\omega_0\nu+\alpha)P'\bm e_1\end{pmatrix},\\
 \bm f_{0,[4]}&=\begin{pmatrix}\omega_0p_1\\\bm0\end{pmatrix},&
 \bm f_{0,[5]}&=\begin{pmatrix}0\\\omega_0m_2\bm e_1\end{pmatrix}.
\end{aligned}
\end{equation}
The coefficients \(\bm f_{[0]},\ldots,\bm f_{[3]}\) are stationary,
so the time-derivative terms in \eqref{eq:population-recursion}
vanish through degree five. Write the moment polynomial through degree five as
\[
 \bm w^{[5]}=
 \begin{pmatrix}1+h^2P+h^4p_1\\(h^3m_1+h^5m_2)\bm e_1\end{pmatrix}.
\]
Here \([h^k]\) denotes extraction of the coefficient of \(h^k\) in the formal expansion. For \(0\le k\le5\), the unit-relaxation recurrence therefore gives
\[
\begin{aligned}
 \bm f_{\varepsilon j,[k]}(x)
   &=[h^k]\bm M_{\varepsilon j}(\bm w^{[5]}(x-\varepsilon h\bm e_j)),\\
 \bm f_{0,[k]}(x)
   &=[h^k]\bm M_0(\bm w^{[5]}(x))
           +\alpha\delta_{k3}(0,(\bm F(x))^\top)^\top.
\end{aligned}
\]
Expanding these expressions and using
\eqref{supp-eq:worked-first-pressure}--\eqref{supp-eq:worked-second-momentum}
gives \eqref{supp-eq:worked-moving-coefficients}--\eqref{supp-eq:worked-rest-coefficients}.
Summing over all directions gives the following initial moments.
\begin{equation}\label{supp-eq:worked-preparation-moments}
\begin{array}{c|cc}
 \text{preparation degree}&\rho_h^0&\bm q_h^0\\\hline
 3&1+h^2P&h^3m_1\bm e_1\\
 5&1+h^2P+h^4p_1&(h^3m_1+h^5m_2)\bm e_1 .
\end{array}
\end{equation}
In particular, the degree-five recovered initial fields satisfy
\[
 p_h^0=P+h^2p_1,\qquad
 \bm u_h^0=h^2\bm u_1+h^4\bm u_2(0)+O(h^6).
\]
Thus the compatible initial velocity and pressure generally differ from the
prescribed fields by terms of order \(h^2\).

For this flow, equilibrium initialization sets \(\bm q_h^0=0\) and thus
omits the \(h^3\) term in the compatible scaled momentum. For the cosine
profile, this omission produces the \(O(h)\) pressure oscillation in
Proposition~\ref{prop:equilibrium-acoustic-sharpness}.

For sufficiently small \(h\), degree-three preparation gives \(O_h(h^2)\) errors in
both fields uniformly for \(t_n\le T\), by Theorem~\ref{thm:finite} with
\(m=0\).
In particular, the leading acoustic pressure oscillation of order \(h\) is absent.
Degree-five preparation gives an expansion for each field with a common \(h^2\)
coefficient across grids and an \(O_h(h^4)\) remainder.
One Richardson extrapolation step therefore gives fourth-order accuracy at common discrete times.
\section{Explicit initial coefficients and numerical checks}
\label{supp-sec:implementation}
Section~\ref{sec:initialization} derives the recurrences for the initial time
derivatives and population coefficients.
Here we expand the equilibrium coefficients, list the required derivative orders,
and give sufficient accuracy and admissibility conditions for the computed initial
data.

Applying the product rule at \(t=0\) to the convective term and the
linearized convective flux in Section~\ref{sec:initial-jets} gives
\begin{align}
 \bm Q^{(s)}&=\sum_{\ell=0}^s\binom{s}{\ell}
       (\bm V^{(\ell)}\cdot\nabla)\bm V^{(s-\ell)},\label{supp-eq:Qjet}\\
 \mathsf A_r^{(s)}&=\sum_{\ell=0}^s\binom{s}{\ell}
 [\bm V^{(\ell)}(\bm U_r^{(s-\ell)})^\top+
  \bm U_r^{(s-\ell)}(\bm V^{(\ell)})^\top].\label{supp-eq:Ljet}
\end{align}
For example, at \(K=5\) the computation uses \(\bm U_2^{(0)}\), velocity and
pressure derivatives through order three at level zero and order one at level
one, and force derivatives through order three.

\subsection{Equilibrium coefficients and exact initial moments}
\label{supp-sec:equilibrium-coefficients}
Write \(\omega_0=1-2da\), \(\omega_{\pm i}=a\),
\(\bm w_*=(1,\bm0^\top)^\top\). For \(r\ge0\), let \(\bm m_r\) denote the coefficient of \(h^{2r+1}\) in scaled momentum and let \(\mathsf T_r\) denote the coefficient of \(h^{2r+2}\) in the momentum flux \(\bm q\bm q^\top/\rho+(\rho-1)I\). Thus
\begin{equation}\label{supp-eq:moment-convolution}
 \bm m_r=\bm u_r+\sum_{\ell=0}^{r-1}p_\ell\bm u_{r-1-\ell},\qquad
 \bm q\sim\sum_{r\ge0}h^{2r+1}\bm m_r .
\end{equation}
\begin{equation}\label{supp-eq:stress-convolution}
 \mathsf T_r=\sum_{b+c=r}\bm u_b\bm u_c^\top+
 \sum_{\ell+b+c=r-1}p_\ell\bm u_b\bm u_c^\top+p_rI,\qquad
 \bm t_{r,i}=(\mathsf T_r)_{i\cdot}^{\top}.
\end{equation}
All summation indices in \eqref{supp-eq:moment-convolution} and
\eqref{supp-eq:stress-convolution} are nonnegative, and empty sums are zero. The vector
\(\bm t_{r,i}\) is the \(i\)th row of \(\mathsf T_r\) written as a column.
Collecting like powers of \(h\) in the equilibrium map gives
\begin{align}
 \bm{M}_{\pm i,[0]}&=a\bm w_*,
                 &\bm{M}_{0,[0]}&=\omega_{0}\bm w_*,\notag\\
 \bm{M}_{\pm i,[2r+1]}&=
       \begin{pmatrix}\pm\alpha(\bm{m}_{r})_{i}/2\\a \bm{m}_{r}\end{pmatrix},
                 &\bm{M}_{0,[2r+1]}&=\begin{pmatrix}0\\\omega_{0}\bm{m}_{r}\end{pmatrix},
                                                   \label{supp-eq:equilibrium-coeffs}\\
 \bm{M}_{\pm i,[2r+2]}&=
       \begin{pmatrix}a p_{r}\\\pm\alpha \bm{t}_{r,i}/2\end{pmatrix},
                 &\bm{M}_{0,[2r+2]}&=\begin{pmatrix}\omega_{0}p_{r}\\0\end{pmatrix}.
                 \notag
\end{align}
Here \(i=1,\ldots,d\).
We use the derivatives \(\bm\Phi_k^{(s)}=\partial_t^s\bm f_{[k]}(0)\) and
\(\bm\Xi_k^{(s)}=\partial_t^s\bm M_{[k]}(0)\) without division by \(s!\). Their
product rules therefore contain binomial or multinomial coefficients.

The recurrence for \(\bm\Phi_k^{(s)}\) can require higher time derivatives
of lower-degree coefficients. We therefore proceed in increasing order of
\(k\), starting with
\(\bm\Phi_0^{(0)}=\bm M_{[0]}\) and \(\bm\Phi_0^{(s)}=\bm0\) for \(s>0\).
At each degree \(k=1,\ldots,K\), compute \(\bm\Xi_k^{(s)}\) and then
\(\bm\Phi_k^{(s)}\) for every \(s\ge0\) with \(k+2s\le K\) before moving
to the next degree. Each summand in \eqref{eq:population-jets} uses a
previously computed time derivative, since \(k-\ell<k\) and
\((k-\ell)+2(s+c)=k+2s-b\le K\).
For example, at \(k=1\) we obtain \(\bm\Phi_1^{(1)}=\bm\Xi_1^{(1)}\)
from \(\bm m_0^{(1)}=\bm V^{(1)}\) in \eqref{supp-eq:equilibrium-coeffs}.
At \(k=3\), the term with \((b,c)=(0,1)\) contributes
\(-\alpha\mathcal C^{-1}\bm\Phi_1^{(1)}\) to \(\bm\Phi_3^{(0)}\).

For the sources in \eqref{eq:source-definition}, use the density component of
\(\partial_t^s\bm H_{2r+2}(0)\) for \(g_r^{(s)}\) and the momentum component
of \(\partial_t^s\bm H_{2r+3}(0)\) for \(\bm B_r^{(s)}\), multiplying each
by \(-1/\alpha\). For either target degree \(n\), temporarily set
\(\bm u_j,p_j\) and their derivatives to zero for \(j\ge r\).
In increasing order of \(k\), compute \(\bm\Phi_k^{(q)}\) for
\(0\le k<n\) and \(0\le q\le\lfloor(n+2s-k)/2\rfloor\).
Substitute these derivatives into the \(s\)th time derivative of \eqref{eq:Hk}.

By \eqref{eq:Hk} and Lemma~\ref{lem:parity}, the initial polynomial
\eqref{eq:initial-polynomial} has the exact moments
\begin{equation}\label{supp-eq:initial-moments}
\begin{aligned}
 \rho_h^0&=1+\sum_{\substack{r\ge0\\2r+2\le K}}
                  h^{2r+2}\Id_h P_r^{(0)},\\
 \bm q_h^0&=\sum_{\substack{r\ge0\\2r+1\le K}}
                  h^{2r+1}\Id_h\bm m_r(0).
\end{aligned}
\end{equation}
Here \(P_r^{(0)}=p_r(0)\), with \(P_0^{(0)}=\pressure(0)\). Substituting these
moments into \(\bm u_h^0=\bm q_h^0/(h\rho_h^0)\) recovers the velocity coefficients
retained by the initial polynomial.

Table~\ref{supp-tab:preparation-comparison-budget} gives the sufficient
initial degree \(K=2r+3\) and the comparison degree \(L=K+2\) from
\eqref{eq:preparation-budget} for \(r=0,\ldots,7\).
The tenth-order tests in Table~\ref{supp-tab:high-order-10} use \(K=13\),
two degrees above the sufficient value \(K=11\). For seven cancellations,
an initial degree of \(K=17\) suffices for sixteenth-order accuracy in
velocity and pressure. The proof uses a comparison of degree \(L=19\).
The experiments in Section~\ref{supp-sec:seven-cancellations} initialize
the populations through degree \(K=19\).
\begin{table}[htbp]\centering\small
\caption{Sufficient orders of initial preparation and population errors for
\(r\) Richardson extrapolation steps. ``Accumulated'' gives a sufficient order
for the sum of the initial population error norm and the norms of all step
perturbations. ``Per step'' gives a sufficient uniform order for each step
perturbation. The population error is measured relative to the degree-\(L\)
comparison polynomial.}
\label{supp-tab:preparation-comparison-budget}\label{supp-tab:high-order-budget}
\begin{tabular}{@{}cccccc@{}}\toprule
Field order & Steps \(r\) & Sufficient \(K\) & Comparison \(L\) & Accumulated & Per step\\\midrule
2 & 0 & 3 & 5 & \(O(h^4)\) & \(O(h^6)\)\\
4 & 1 & 5 & 7 & \(O(h^6)\) & \(O(h^8)\)\\
6 & 2 & 7 & 9 & \(O(h^8)\) & \(O(h^{10})\)\\
8 & 3 & 9 & 11 & \(O(h^{10})\) & \(O(h^{12})\)\\
10 & 4 & 11 & 13 & \(O(h^{12})\) & \(O(h^{14})\)\\
12 & 5 & 13 & 15 & \(O(h^{14})\) & \(O(h^{16})\)\\
14 & 6 & 15 & 17 & \(O(h^{16})\) & \(O(h^{18})\)\\
16 & 7 & 17 & 19 & \(O(h^{18})\) & \(O(h^{20})\)\\\bottomrule
\end{tabular}
\end{table}

For \(K=2R+1\) with \(R\ge1\), Lemma~\ref{lem:initial-jet-budget}
shows that time derivatives of \(\bm u_\ell\) and \(p_\ell\) at \(t=0\)
through order \(K-2-2\ell\) suffice for \(0\le\ell<R\).
At level \(R\), only the initial velocity coefficient \(\bm u_R(0)\)
enters the construction. Table~\ref{supp-tab:jets} lists these bounds for
\(K=9,11,\ldots,19\). For the prescribed force, derivatives through
order \(K-2\) suffice, giving orders \(15\) and \(17\) for \(K=17\)
and \(K=19\), respectively. These time-derivative bounds depend only
on \(K\) and \(\ell\). For sampled data, the grid must also resolve
the spatial derivatives in the recurrences.

\begin{table}[htbp]\centering\small
\caption{Sufficient initial time-derivative orders. The numbered columns
give the expansion level \(\ell\). An entry \(s\) includes orders
\(0,\ldots,s\), so \(0\) denotes the initial value alone. A dash marks
an unused coefficient for that field and level.}
\label{supp-tab:jets}
\begin{tabular}{@{}rl*{10}{r}@{}}\toprule
\(K\) & Field & 0 & 1 & 2 & 3 & 4 & 5 & 6 & 7 & 8 & 9\\\midrule
9  & Velocity & 7 & 5 & 3 & 1 & 0 & -- & -- & -- & -- & --\\
9  & Pressure & 7 & 5 & 3 & 1 & -- & -- & -- & -- & -- & --\\
11 & Velocity & 9 & 7 & 5 & 3 & 1 & 0 & -- & -- & -- & --\\
11 & Pressure & 9 & 7 & 5 & 3 & 1 & -- & -- & -- & -- & --\\
13 & Velocity & 11 & 9 & 7 & 5 & 3 & 1 & 0 & -- & -- & --\\
13 & Pressure & 11 & 9 & 7 & 5 & 3 & 1 & -- & -- & -- & --\\
15 & Velocity & 13 & 11 & 9 & 7 & 5 & 3 & 1 & 0 & -- & --\\
15 & Pressure & 13 & 11 & 9 & 7 & 5 & 3 & 1 & -- & -- & --\\
17 & Velocity & 15 & 13 & 11 & 9 & 7 & 5 & 3 & 1 & 0 & --\\
17 & Pressure & 15 & 13 & 11 & 9 & 7 & 5 & 3 & 1 & -- & --\\
19 & Velocity & 17 & 15 & 13 & 11 & 9 & 7 & 5 & 3 & 1 & 0\\
19 & Pressure & 17 & 15 & 13 & 11 & 9 & 7 & 5 & 3 & 1 & --\\\bottomrule
\end{tabular}
\end{table}

\subsection{Spatial approximation and accuracy requirements}
For periodic trigonometric data, evaluate the recurrences in Fourier space and then
sample the resulting coefficient fields on each grid. With the convention
\(\zeta(\bm{x})=\sum_{\bm{k}\in\mathbb Z^d}\widehat\zeta_{\bm{k}}
e^{2\pi\mathrm i\bm{k}\cdot\bm{x}}\) for a scalar field \(\zeta\),
\begin{equation}\label{supp-eq:Fourier-operators}
 \widehat{\partial_{x_j}\zeta}_{\bm{k}}=2\pi\mathrm i k_j\widehat\zeta_{\bm{k}},
 \qquad
 \widehat{\Delta^{-1}\zeta}_{\bm{k}}=
 \begin{cases}
 -\widehat\zeta_{\bm{k}}/(4\pi^2|\bm{k}|^2),&\bm{k}\ne\bm0,\\
 0,&\bm{k}=\bm0.
 \end{cases}
\end{equation}
Each Poisson right-hand side must have zero mean. Suppose the initial
velocity and the required force derivatives have finite Fourier support.
Differentiation and Poisson inversion preserve this property. Products
correspond to convolutions, which may enlarge the support but keep it
finite at each stage.
The same continuous coefficient family
is sampled on every grid for a fixed problem and parameter choice.
For the dyadic refinements in Section~\ref{supp-sec:numerics} and the
\(K=11,13,15\) refinements in Section~\ref{supp-sec:high-order-details},
we compute the initial Fourier coefficients at 280-bit precision.
We use IEEE binary128 arithmetic (113 significand bits) for sampling, evolution, and
physical recovery in these refinements.
We compute the extrapolated fields and terminal error norms in binary128 on the
dyadic grids and with the GNU MPFR multiple-precision library at 256-bit precision
on the \(K=11,13,15\) grids.
For \(K=19\), we compute the coefficients at 384-bit precision and use 256-bit MPFR
arithmetic from sampling through terminal error evaluation.
Section~\ref{supp-sec:seven-cancellations} identifies the grids also evolved at 384-bit precision and reports the
512-bit recalculation of errors from the stored fields.

For other smooth data, approximation of the same continuous family
introduces truncation, differentiation, Poisson-solve, and sampling
errors. Sampling a continuous zero-mean pressure may also produce a
nonzero grid mean. Any adjustment of the sampled populations to impose
zero mean on the initial pressure contributes to the initial population error.

Let \(e\) be the difference between the extrapolated pressure and the
sampled exact pressure on the base grid, as in \eqref{eq:high-order-errors}.
The binary128 refinement runs use
\(g(x)=e(x)-e(0)\), where \(0\) is the grid origin. The \(K=19\) runs
use \(g=e\). In both cases we first
compute \(\bar g=h^d\sum_{x\in\Lambda_h}g(x)\) and then accumulate
\(E_p^2=h^d\sum_{x\in\Lambda_h}(g(x)-\bar g)^2\). In exact arithmetic both choices give
\(g-\bar g=\mathcal P_{0,h}e\), where \(\mathcal P_{0,h}z=z-h^d\sum_{x\in\Lambda_h}z(x)\) projects onto grid functions of zero mean.

For each direction \(i\), we store the deviation of \(\bm f_i\) from
the equilibrium at unit density and zero velocity,
\(\bm f_i^*=\bm M_i(\bm w_*)=\omega_i\bm w_*\). Summing the density
components of these shifted populations gives \(\rho_h-1\) directly.
\begin{equation}\label{supp-eq:increments}
 \delta\bm{f}_i=\bm{f}_i-\bm{f}_i^*,\qquad
 \delta\rho_h=\sum_i(\delta\bm{f}_i)_\rho,\qquad
 \rho_h=1+\delta\rho_h,\qquad p_h=\delta\rho_h/h^2.
\end{equation}
Since \(\bm f^*\) is a constant equilibrium, the update for the shifted
populations is algebraically equivalent to \eqref{eq:scaling}. This
form avoids subtracting two numbers close to one when recovering pressure.

We compare the unperturbed discrete solution with a perturbed solution
obtained with the same force. The latter has an additive error
\(\bm\varepsilon^{0}\) in the initial populations and an additive error
\(\bm\varepsilon^{n,\mathrm{step}}\) in the update from \(t_n\) to \(t_{n+1}\).
For \(J=\max\{j:t_j\le T\}\), the accumulated error entering the comparison estimate
\eqref{eq:comparison-stability} is
\begin{equation}\label{supp-eq:perturbation-budget}
 \mathfrak E=\norm{\bm\varepsilon^{0}}_{h}+
                    \sum_{n=0}^{J-1}\norm{\bm\varepsilon^{n,\mathrm{step}}}_{h}.
\end{equation}
If the density and momentum bounds of Theorem~\ref{thm:stability}
hold for both sequences at levels \(0,\ldots,J-1\), the population
difference is bounded by \(C_T\mathfrak E\) through level \(J\).
At any of these times, including \(t_J\) if its moments also satisfy
the bounds, the recovery argument leading to \eqref{eq:comparison-budget}
bounds the velocity and pressure errors due to these perturbations
by \(C_T h^{-1}\mathfrak E\) and
\(C_T h^{-2}\mathfrak E\), respectively.
For \(r\) Richardson stages, \(\mathfrak E=O(h^{2r+4})\) suffices
to preserve the \(O(h^{2r+2})\) accuracy of both physical fields.
In particular, eighth-order accuracy is preserved if
\(\mathfrak E=O(h^{10})\). These sufficient conditions include
coefficient approximation, sampling arithmetic, and accumulated step errors.

The condition on initial coefficients can be stated separately.
Let \(\delta\bm\Phi_{k,h}\) be the error in the sampled degree-\(k\)
coefficient, with all populations stacked. For \(K=2r+3\), it suffices that
\begin{equation}\label{supp-eq:coefficient-accuracy}
 \sum_{k=0}^{K}h^k\|\delta\bm\Phi_{k,h}\|_h=O(h^{2r+4}).
\end{equation}
For \(K=9\), the individual bounds \(\|\delta\bm\Phi_{k,h}\|_h=O(h^{10-k})\) imply
\eqref{supp-eq:coefficient-accuracy} and thus suffice for the initial-error contribution
to eighth-order extrapolation.

\subsection{Verification of initial identities and admissibility}
Write \(g_r^{(s)}=\partial_t^sg_r(0)\) and \(\bm U_r^{(s)}=\partial_t^s\bm u_r(0)\).
The exact coefficient fields satisfy
\begin{equation}\label{supp-eq:initial-checks}
 \mean{g_{r}^{(s)}}=0,\quad
 \nabla\!\cdot \bm{U}_{r}^{(s)}-g_{r}^{(s)}=0,\quad
 \mathcal{M} \bm{\Phi}_{k}^{(0)}-\bm{w}_{[k]}(0)=\bm0,
\end{equation}
The initial coefficients also satisfy the pressure Poisson equations, the parity
relations \eqref{eq:parity}, and, for real-valued Fourier fields, conjugate
symmetry. In floating-point arithmetic, the residuals of these identities depend on
the precision and the magnitudes of the coefficients.
Choose \(0<c_\rho<1\) and \(B>0\), independent of \(h\). Require all populations to be finite,
\(\min_{\bm x}\rho_h^0\ge c_\rho\), and \(\max_{\bm x}|\bm q_h^0|\le Bh\).
The quantities \(h^k\|\Id_h\bm\Phi_k^{(0)}\|_\infty\)
measure the size of each retained term. They do not alone determine
admissibility after streaming, because terms from different directions
may cancel in the local moment.

The first-exit argument also gives a sufficient condition in terms of the comparison moments.
Let \(\beta\) be the population-error exponent in \eqref{eq:comparison-budget},
and suppose the pointwise difference between the numerical and comparison moments is
bounded by \(E(h)=Ch^{\beta-d/2}\).
It suffices that the following inequalities hold at every time level, with spatial extrema over \(\Lambda_h\).
\[
 \min\widehat\rho_h-E(h)>c_\rho,\qquad
 \|\widehat{\bm q}_h\|_\infty+E(h)<Bh.
\]
These margins depend on the comparison bounds, parameters, and \(T\).

To check the next density, set
\(\bm g^n=\bm f^n-\bm M(\bm w_h^n)\), so that
\(\mathcal M\bm g^n=\bm0\). Since the source in
\eqref{eq:scaled-force} has zero density component, the update gives
the exact identity
\begin{equation}\label{supp-eq:streamed-density-decomposition}
\begin{aligned}
 \rho_h^{n+1}&=\rho_{\mathrm{eq},h}^{n+1}+\eta_h^n,\\
 \rho_{\mathrm{eq},h}^{n+1}
   &:=\bigl[\mathcal M\mathcal T_h\bm M(\bm w_h^n)\bigr]_\rho,\\
 \eta_h^n&:=\bigl[\mathcal M\mathcal T_h
                    (\Id-\mathcal C)\bm g^n\bigr]_\rho.
\end{aligned}
\end{equation}
At each node, the blocks of \((\Id-\mathcal C)\bm g^n\) sum to zero over
the lattice directions. After streaming, the populations arriving at a
node generally come from different nodes, so their nonequilibrium
contributions need no longer cancel. A sufficient condition for the next
density to retain the chosen margin is
\begin{equation}\label{supp-eq:streamed-density-margin}
 \min_{\bm x}\rho_{\mathrm{eq},h}^{n+1}(\bm x)
                 -\|\eta_h^n\|_\infty\ge c_\rho.
\end{equation}
If this lower bound is less than \(c_\rho\), evaluate the sum
\(\rho_{\mathrm{eq},h}^{n+1}(\bm x)+\eta_h^n(\bm x)\) in
\eqref{supp-eq:streamed-density-decomposition} at each grid point to determine whether
\(\rho_h^{n+1}\ge c_\rho\).
For computations with prescribed density and momentum bounds, check both before
division by density and stop the computation if either fails.
Changing parameters also changes the continuous coefficient family
that must be used on every grid in the extrapolation.

\paragraph{Admissibility checks in the experiments}
The extrapolation experiments in Section~\ref{supp-sec:numerics} checked that density was
finite and positive and that the populations were finite. Grid-independent bounds
\(c_\rho,B\) were monitored only in the computations identified below.
When these bounds were imposed, we checked them at initialization and after each
streaming step, before recovering the physical fields or advancing the next
collision.
We recorded \(\min_{n,\bm x}\rho_h^n(\bm x)\) and \(\max_{n,\bm x}|\bm q_h^n(\bm
x)|/h\). In the binary128 computations, we tested the inequalities in binary128
before converting these extrema for output.
The small-grid comparisons cover both tested precisions and dimensions.
Algorithm~\ref{supp-alg:initialization} describes the construction for prescribed bounds \(c_\rho,B\).

\begin{algorithm}[htbp]
\caption{Construction and admissibility checks for degree-\(K\) initial data}
\label{supp-alg:initialization}
\small
\begin{algorithmic}[1]
\Require Smooth periodic divergence-free \(\bm v^0\), \(K=2R+1\) with \(R\ge1\), \(\bm F\) and its initial derivatives through order \(K-2\), scheme parameters, grid spacings \(h\), and bounds \(c_\rho,B\).
\State Fix zero-mean pressure gauges and \(\mathcal P_{\rm L}\bm u_r(0)=\bm0\) for \(r\ge1\).
\State From \(\bm V^{(0)}=\bm v^0\), compute \(\bm V^{(s)},P^{(s)}\) through order \(K-2\) by \eqref{supp-eq:Qjet} and \eqref{eq:Pjet}--\eqref{eq:Vjet}.
\For{\(r=1,\ldots,R-1\)}
 \State Set \(D_r=K-2-2r\). Use \eqref{eq:source-definition} as in Section~\ref{supp-sec:equilibrium-coefficients} to compute \(g_r^{(s)}\) through order \(D_r+1\) and \(\bm B_r^{(s)}\) through order \(D_r\). Determine \(\bm U_r^{(0)}\) by \eqref{eq:initial-Ur}.
 \For{\(s=0,\ldots,D_r\)}
  \State Form \(\mathsf A_r^{(s)}\) by \eqref{supp-eq:Ljet} and solve \eqref{eq:corrector-Pjet} for \(P_r^{(s)}\). If \(s<D_r\), compute \(\bm U_r^{(s+1)}\) by \eqref{eq:corrector-Ujet}.
 \EndFor
\EndFor
\State Compute \(g_R^{(0)}\) by \eqref{eq:source-definition} and \(\bm U_R^{(0)}\) by \eqref{eq:initial-Ur}.
\State Set \(\bm\Phi_0^{(0)}=\bm M_{[0]}\) and \(\bm\Phi_0^{(s)}=\bm0\) for \(s>0\).
\For{\(k=1,\ldots,K\)}
 \For{\(s=0,\ldots,\lfloor(K-k)/2\rfloor\)}
  \State Compute \(\bm\Xi_k^{(s)}\) from \eqref{supp-eq:moment-convolution}--\eqref{supp-eq:equilibrium-coeffs}, then \(\bm\Phi_k^{(s)}\) from \eqref{eq:population-jets}.
 \EndFor
\EndFor
\State Check the continuous identities \eqref{supp-eq:initial-checks}, pressure equations, parity, and Fourier conjugate symmetry when applicable.
\For{each grid spacing \(h\)}
 \State Sample the same coefficient fields and set all initial populations by \eqref{eq:initial-polynomial}.
 \State Verify the moments \eqref{supp-eq:initial-moments}, finiteness of the populations, \(\min\rho_h^0\ge c_\rho\), and \(\max|\bm q_h^0|\le Bh\). Record the sizes of the retained preparation terms.
 \State Use \eqref{supp-eq:streamed-density-margin} at \(n=0\) to test whether \(\rho_h^1\ge c_\rho\). If the bound is inconclusive, evaluate \eqref{supp-eq:streamed-density-decomposition} at every node and check the actual density.
 \State Continue with \eqref{eq:scaling} while the streamed density and momentum satisfy the bounds. Test both bounds before each recovery \eqref{eq:recovery} and the next collision.
\EndFor
\end{algorithmic}
\end{algorithm}
\FloatBarrier

\section{Further numerical results for the D2N5 and D3N7 models}\label{supp-sec:numerics}
We compare equilibrium and compatible initialization on dyadically
refined grids. For compatible initialization we take \(K=5,7,9,11\).
We use both single-relaxation-time collision (SRT, \(s_+=s_-\)) and
complementary TRT (CTRT, \(s_++s_-=2\)). In the numerical figures and
tables, the label TRT refers to CTRT.
The reference initial fields are the exact Navier--Stokes velocity and pressure of each flow at \(t=0\).
Section~\ref{supp-sec:high-order-details} treats consecutive integer refinement factors.

The extrapolation comparisons use periodic boundary conditions on the unit square
or cube, with \(d=2\) or \(3\), respectively. We take
\(\nu\in\{0.1,0.001\}\) and set
\begin{equation}\label{supp-eq:parameters}
 a=\alpha=\frac1{2d+1},\qquad s_- =\frac{2}{1+\nu},\qquad
 s_+=\begin{cases}s_-,&\mathrm{SRT},\\2-s_-,&\mathrm{CTRT}.
 \end{cases}
\end{equation}
Section~\ref{sec:analysis} gives the nonlinear comparison estimate for both choices. The lattice is
\(\Lambda_h=h\{0,\ldots,N-1\}^d\), where \(h=1/N\), and
\(\delta t=\alpha h^2\). The convergence comparisons use
\(T=\alpha/4\), reached in exactly \(N^2/4\) steps on each grid.
The two-dimensional tests use D2N5 with \(N=16,32,64,128,256\),
and the three-dimensional test uses D3N7 with \(N=8,16,32,64,128\).
For these dyadic extrapolation tests we compute the Fourier coefficients
of the continuous initial data at 280-bit precision. We use IEEE binary128
arithmetic with a 113-bit significand for sampling, time stepping,
recovery of the physical fields, and extrapolation. We check that the
density remains positive and the populations remain finite.
The tests of the leading correctors in Sections~\ref{supp-sec:vector-diagnostic-details}
and~\ref{supp-sec:nonzero-pressure-diagnostic} use their own grids and
arithmetic and also impose fixed bounds on density and momentum.
 
For equilibrium initialization, we set
\begin{align*}
 \rho_h^0&=1+h^2\Id_h\pressure^0,
 &\bm q_h^0&=h\rho_h^0\Id_h\bm v^0,\\
 \bm w_h^0&=(\rho_h^0,(\bm q_h^0)^\top)^\top,
 &\bm f_i^0&=\bm M_i(\bm w_h^0).
\end{align*}
For compatible initialization, \(K\) is the truncation degree of the common
expansion in \eqref{eq:initial-polynomial}, independently of the number \(r\)
of extrapolation steps.
For each flow, viscosity, and collision scheme, we compute a single continuous
family through degree eleven. Each value of \(K\) truncates this family in every
direction, including the rest direction, with no subsequent moment correction.
The initial velocity correctors have zero Leray projection as in Section~\ref{sec:initialization}.
The explicit solutions below give the leading time derivatives. We compute the
corrector derivatives by the recurrences in Section~\ref{sec:initial-jets}.
Spatial differentiation, products, and Poisson inversion are performed in Fourier
space before sampling, so all grids use the same coefficient fields.

For each fixed number \(r\) of extrapolation steps, let \(E_u(h)\) and \(E_p(h)\)
denote the absolute discrete \(L^2\) errors at the final time on the base grid of
spacing \(h\). Thus
\begin{equation}\label{supp-eq:numerical-errors}
\begin{aligned}
 E_u(h)&=\norm{R_r(h)\bm u-\Id_h\bm v(T)}_h,\\
 E_p(h)&=\norm{\mathcal P_{0,h}\{R_r(h)p-\Id_h\pressure(T)\}}_h,
 \qquad r=0,1,2,3.
\end{aligned}
\end{equation}
The norm is \(\norm{z}_h^2=h^d\sum_{\bm x\in\Lambda_h}|z(\bm x)|^2\), including all
velocity components. The projection \(\mathcal P_{0,h}\) subtracts the discrete mean
of the pressure error, and \(\Id_h\) samples the exact solution on the base grid.
Starting with \(R_0(h)U=U_h\), we apply the Richardson recursion
\eqref{eq:richardson-recursive} to the recovered fields at coincident nodes.

The horizontal coordinate in each convergence figure is the base-grid
spacing \(h\), with \(N_0=1/h\) and finest contributing resolution
\(N_f=2^rN_0\). Each curve contains \(5-r\) refinement points for
\(r=0,1,2,3\). For a fixed initialization, collision scheme, and stage,
the observed orders on two successive base grids of spacings \(2h\) and \(h\) are
\begin{equation}\label{supp-eq:numerical-orders}
 q_u=\log_2\frac{E_u(2h)}{E_u(h)},\qquad
 q_p=\log_2\frac{E_p(2h)}{E_p(h)}.
\end{equation}
For \(r=3\) each observed order comes from a single pair of grids.
Even a value above eight on this pair does not establish a higher
asymptotic rate. At fixed \(h\), changing \(r\) changes both the finest
resolution and the computational cost.

We plot \(E_p/h^2\) and \(E_u/h^2\), so a slope \(s\) corresponds to
order \(s+2\) for the unscaled error. The gray dashed lines indicate
reference slopes selected according to the observed orders on the two
finest base grids for SRT or CTRT. Each panel has its own vertical scale.

Table~\ref{supp-tab:revision-preparation-accuracy} gives results for the manufactured
flow, the Taylor--Green vortex, and the three-dimensional
Arnold--Beltrami--Childress (ABC) flow.
For each \(r\), we take the sufficient degree \(K=2r+3\) and give the errors at the
finest available base resolution and the orders measured against the next coarser
base resolution.
With SRT, the observed pressure order for the Taylor--Green vortex is
\(4.860\) at \(r=2\). For the ABC flow with SRT, the observed velocity
orders are \(5.055\) at \(r=2\) and \(6.413\) at \(r=3\). On these grid
pairs the observed orders fall below the targets of six for \(r=2\)
and eight for \(r=3\).
\begin{table}[htbp]\centering\footnotesize
\caption{Terminal errors and observed orders at \(\nu=0.1\) for \((K,r)=(5,1),(7,2),(9,3)\). Each error uses the finest available base resolution for that \(r\), with finest kinetic resolution \(N_f=256\) for the two-dimensional flows and \(N_f=128\) for ABC. The orders \(q_u,q_p\) compare the two finest base resolutions. There are \(J\) base resolutions and \(r+1\) kinetic grids per extrapolated field.}
\label{supp-tab:revision-preparation-accuracy}
\setlength{\tabcolsep}{3.5pt}
\begin{tabular}{@{}llccrrrr@{}}\toprule
Flow & Collision & $(K,r)$ & $J$ & $E_u$ & $q_u$ & $E_p$ & $q_p$\\\midrule
Manufactured & SRT & $(5,1)$ & 4 & $2.668\times10^{-9}$ & 4.011 & $3.046\times10^{-9}$ & 4.109\\
 &  & $(7,2)$ & 3 & $1.347\times10^{-11}$ & 5.994 & $1.046\times10^{-11}$ & 7.377\\
 &  & $(9,3)$ & 2 & $3.328\times10^{-13}$ & 8.097 & $5.369\times10^{-13}$ & 8.367\\
 & TRT & $(5,1)$ & 4 & $1.155\times10^{-8}$ & 3.999 & $3.448\times10^{-8}$ & 3.978\\
 &  & $(7,2)$ & 3 & $3.691\times10^{-11}$ & 6.068 & $2.583\times10^{-10}$ & 6.246\\
 &  & $(9,3)$ & 2 & $1.268\times10^{-12}$ & 8.359 & $9.394\times10^{-12}$ & 8.035\\
\midrule
Taylor--Green & SRT & $(5,1)$ & 4 & $1.659\times10^{-9}$ & 4.013 & $6.170\times10^{-10}$ & 3.536\\
 &  & $(7,2)$ & 3 & $1.921\times10^{-12}$ & 5.929 & $1.438\times10^{-11}$ & 4.860\\
 &  & $(9,3)$ & 2 & $2.840\times10^{-14}$ & 8.139 & $1.202\times10^{-13}$ & 8.807\\
 & TRT & $(5,1)$ & 4 & $1.354\times10^{-9}$ & 4.035 & $6.364\times10^{-10}$ & 4.045\\
 &  & $(7,2)$ & 3 & $8.820\times10^{-12}$ & 6.018 & $1.196\times10^{-11}$ & 6.327\\
 &  & $(9,3)$ & 2 & $2.193\times10^{-13}$ & 8.332 & $4.065\times10^{-13}$ & 9.857\\
\midrule
ABC & SRT & $(5,1)$ & 4 & $1.071\times10^{-9}$ & 4.048 & $2.441\times10^{-11}$ & 5.452\\
 &  & $(7,2)$ & 3 & $1.062\times10^{-12}$ & 5.055 & $4.438\times10^{-13}$ & 5.861\\
 &  & $(9,3)$ & 2 & $5.647\times10^{-14}$ & 6.413 & $8.190\times10^{-15}$ & 7.844\\
 & TRT & $(5,1)$ & 4 & $5.206\times10^{-10}$ & 3.943 & $1.755\times10^{-11}$ & 3.817\\
 &  & $(7,2)$ & 3 & $8.492\times10^{-14}$ & 7.380 & $3.710\times10^{-14}$ & 7.881\\
 &  & $(9,3)$ & 2 & $4.404\times10^{-15}$ & 9.556 & $4.074\times10^{-15}$ & 9.813\\
\bottomrule\end{tabular}
\end{table}

Table~\ref{supp-tab:sinum-flow-orders} gives the additional \(K=9,11\)
comparisons for the manufactured and ABC flows, using the same
measurements and grid sets.

\begin{table}[htbp]\centering\footnotesize
\caption{Observed orders at \(\nu=0.1\) for the manufactured flow (D2N5) and the ABC flow (D3N7). Each entry gives the observed orders for pressure (left of the slash) and velocity (right of the slash). For each \(r\) the two finest base resolutions correspond to finest kinetic resolutions \(128,256\) for D2N5 and \(64,128\) for D3N7. For \(r=3\) only two base resolutions are available.}
\label{supp-tab:sinum-flow-orders}
\begin{tabular}{llrrrrr}\toprule
Model & Collision & $K$ & $r=0$ & $r=1$ & $r=2$ & $r=3$\\\midrule
D2N5 & SRT & 9 & 2.000/2.000 & 4.004/4.000 & 6.041/6.028 & 8.367/8.097\\
D2N5 & SRT & 11 & 2.000/2.000 & 4.004/4.000 & 6.024/6.028 & 8.364/8.139\\
D2N5 & TRT & 9 & 2.002/2.000 & 4.008/4.003 & 6.052/6.026 & 8.035/8.359\\
D2N5 & TRT & 11 & 2.002/2.000 & 4.008/4.003 & 6.047/6.026 & 8.221/8.306\\
\midrule
D3N7 & SRT & 9 & 2.000/2.000 & 4.003/3.998 & 6.122/6.061 & 7.844/6.413\\
D3N7 & SRT & 11 & 2.000/2.000 & 4.002/3.998 & 6.084/6.075 & 8.406/8.026\\
D3N7 & TRT & 9 & 2.000/2.000 & 4.001/4.000 & 6.127/6.049 & 9.813/9.556\\
D3N7 & TRT & 11 & 2.000/2.000 & 4.001/4.000 & 5.981/6.070 & 10.857/8.270\\
\bottomrule\end{tabular}
\end{table}

\subsection{Forced manufactured flow}
\label{supp-sec:numerical-manufactured}
This time-dependent forced flow has zero exact pressure, so the 
mean-free pressure error measures the spatially varying spurious pressure generated by the scheme.
On \(\Omega=[0,1)^2\), let \(k=2\pi\). We use the stream function
from \eqref{eq:direct-manufactured-velocity} with prefactor \(A_{\rm m}=0.05\)
and set
\begin{align}
 \bm V(x,y)&=A_{\rm m}k
 \begin{pmatrix}
 [\sin(kx)+\tfrac14\sin(2kx)]\cos(ky)\\
 -[\cos(kx)+\tfrac12\cos(2kx)]\sin(ky)
 \end{pmatrix},\notag\\
 \bm v(x,y,t)&=e^{-t}\bm V(x,y),\qquad \pressure(x,y,t)=0.
 \label{supp-eq:manufactured}
\end{align}
The field \(\bm V\) is divergence free. The prescribed force is
\begin{equation}\label{supp-eq:manufactured-force}
 \bm F=e^{-t}\bm F_L+e^{-2t}\bm F_Q,\quad
 \bm F_L=-\bm V-\nu\Delta\bm V,\quad
 \bm F_Q=(\bm V\cdot\nabla)\bm V.
\end{equation}
The initial force derivatives for compatible preparation are
\begin{equation}\label{supp-eq:force-jets}
 \left.\partial_t^s\bm F\right|_{t=0}
       =(-1)^s\bm F_L+(-2)^s\bm F_Q.
\end{equation}

\subsubsection{Grid-independent velocity and pressure correctors}
\label{supp-sec:vector-diagnostic-details}
We first test the leading velocity and pressure correctors for the manufactured flow
\eqref{supp-eq:manufactured} with zero exact pressure.
We take \(\nu=1/10\), \(a=\alpha=1/5\), \(s_-=20/11\), \(s_+=2/11\), and \(K=5\).
We compute both correctors from the continuous Fourier coefficients before advancing any kinetic grid.
Section~\ref{supp-sec:nonzero-pressure-diagnostic} gives the corresponding test with
nonzero pressure used in Section~\ref{sec:vector-diagnostic}.

For this leading solution, \(\bm v=e^{-t}\bm V\) and \(\pressure=0\),
the source definition \eqref{eq:source-definition} gives
\(g_1(t)=e^{-t}g_1(0)\) and
\(\bm B_1(t)=e^{-t}\bm B_L+e^{-2t}\bm B_Q\), where
\[
 \bm B_L=2\bm B_1(0)+\partial_t\bm B_1(0),\qquad
 \bm B_Q=-\bm B_1(0)-\partial_t\bm B_1(0).
\]
For zero pressure, the time-dependent equilibrium terms entering these
sources are linear or quadratic in \(\bm v\). Both these terms and the
force involve only \(e^{-t}\) and \(e^{-2t}\). The Maxwell recurrence
preserves this time dependence through differentiation and linear combination.
Using all five directions and 280-bit Fourier convolution, we compared the computed
divergence source with \eqref{eq:first-divergence-source}. Their difference has
Fourier \(\ell^2\) norm below \(1.2\times10^{-81}\).
The computed first time derivative of \(g_1\) and the second and third time
derivatives of \(\bm B_1\) agree to numerical precision with the derivatives of the
two exponential formulas above.

Set \(\bm d=\nabla\Delta^{-1}g_1(0)\) and
\(\bm u_1=\bm z+e^{-t}\bm d\). The solenoidal correction solves
\begin{equation}\label{supp-eq:vector-diagnostic-oseen}
\begin{aligned}
 \partial_t\bm z-\nu\Delta\bm z
 ={}&e^{-t}\PP\{\bm B_L-
       \nabla\cdot(\bm V\bm z^\top+\bm z\bm V^\top)\}\\
 &+e^{-2t}\PP\{\bm B_Q-
       \nabla\cdot(\bm V\bm d^\top+\bm d\bm V^\top)\}.
\end{aligned}
\end{equation}
We impose \(\bm z(0)=0\); the pressure corrector follows from
\eqref{eq:corrector-pressure}.
We retain modes \(|k_1|,|k_2|\le12\). For products with \(\bm V\), we extend the
Fourier coefficients by zero, convolve, and project onto the retained modes. This
gives the Galerkin product without collocation aliasing.
We integrate the resulting linear, time-dependent system with DOP853, an explicit
eighth-order Runge--Kutta method, using relative tolerance \(2\times10^{-11}\),
absolute tolerance \(2\times10^{-13}\), and maximum time step \(1/512\).
We evaluate the same pair of correctors at every time level of each
lattice Boltzmann solution.

To assess sensitivity to the integration tolerances, the maximum time
step, and the Fourier cutoff, we compare the corrector solutions at 129
equally spaced times in \([0,1/20]\). At each time we take the \(\ell^2\)
norm over Fourier modes, including both velocity components, and report
the maximum over the 129 times.
Reducing the relative and absolute tolerances to \(3\times10^{-13}\) and
\(3\times10^{-15}\) and the maximum time step to \(1/2048\) gives maximum changes of
approximately \(1.51\times10^{-14}\) in velocity and \(1.38\times10^{-15}\) in
pressure.
Increasing the cutoff from 12 to 16 changes the coefficients on the common modes by
less than \(1.06\times10^{-15}\) and \(1.27\times10^{-15}\), respectively. On the
additional modes \(12<\max(|k_1|,|k_2|)\le16\), the maximum norms are approximately
\(6.25\times10^{-14}\) and \(1.09\times10^{-13}\).
The correctors enter the physical comparison multiplied by \(h^2\).

The initial populations use the same continuous coefficient family, truncated at
degree five. We compare the independently computed \(\bm u_1(0)\) with the
degree-three momentum coefficient and \(p_1(0)\) with the degree-four density
coefficient. The differences are below \(1.6\times10^{-16}\) in the Fourier
\(\ell^2\) norm.
The computations use the full nonlinear five-direction update in
the increment variables \eqref{supp-eq:increments}, with binary64 arithmetic.
The fixed margins \(c_\rho=1/2\) and \(B=1\) are checked at initialization
and after every streamed step on each grid.

On each of the five grids \(N=16,32,64,128,256\) we take \(N^2/4\) steps of size
\(\delta t=1/(5N^2)\) to reach \(T=1/20\).
Over these grids, the minimum density is \(0.9999122081\) and the maximum of \(|\bm
q_h|/h\) is \(0.4712294341\).
Table~\ref{supp-tab:vector-expansion} gives the maxima of the four errors in
\eqref{eq:common-coefficient-errors} over all time levels, including
initialization.
For both fields the observed order changes from two to four after subtraction of the \(h^2\) correctors.

\begin{table}[htbp]\centering\small
\caption{Maximum errors over all time levels for the zero-pressure D2N5 flow with degree-five initialization and CTRT. The quantities \(E_{u,0},E_{p,0}\) are the uncorrected errors. The errors \(E_{u,1},E_{p,1}\) are measured after subtracting \(h^2\bm u_1\) and \(h^2p_1\), respectively.}
\label{supp-tab:vector-expansion}
\begin{tabular}{@{}rrrrr@{}}\toprule
$N$ & $E_{u,0}$ & $E_{u,1}$ & $E_{p,0}$ & $E_{p,1}$\\\midrule
16 & $3.744\times10^{-3}$ & $2.107\times10^{-4}$ & $6.195\times10^{-3}$ & $1.290\times10^{-3}$\\
32 & $9.150\times10^{-4}$ & $1.219\times10^{-5}$ & $1.340\times10^{-3}$ & $7.085\times10^{-5}$\\
64 & $2.276\times10^{-4}$ & $7.531\times10^{-7}$ & $3.257\times10^{-4}$ & $4.342\times10^{-6}$\\
128 & $5.682\times10^{-5}$ & $4.675\times10^{-8}$ & $8.125\times10^{-5}$ & $2.725\times10^{-7}$\\
256 & $1.420\times10^{-5}$ & $2.924\times10^{-9}$ & $2.031\times10^{-5}$ & $1.712\times10^{-8}$\\
\midrule Finest-pair order & 2.000 & 3.999 & 2.000 & 3.992\\
\bottomrule\end{tabular}
\end{table}

We repeated the \(N=128\) calculation in binary128 arithmetic, using the
same binary64 data for the continuous correctors and the spatial samples
of velocity and force in both runs. In the second run we used binary128
to sample the decimal initial coefficients, advance the nonlinear equations,
evaluate the time factors in the force, recover the physical fields, and
compute the error norms.
The maximum corrected velocity and pressure errors changed by \(6.27\times10^{-16}\)
and \(5.46\times10^{-16}\), respectively.

In a separate test on an \(8\times8\) grid, we compared the populations
computed in binary128 with those computed at 220-bit precision. The
largest difference in any population at initialization or during four
nonlinear steps was below \(8.6\times10^{-38}\).
On all five grids, the uncorrected velocity and pressure error norms at
\(T\) agreed with the separately computed binary128 results to within
\(1.32\times10^{-14}\) and \(6.07\times10^{-15}\), respectively.

\subsubsection{Nonzero time-dependent pressure}
\label{supp-sec:nonzero-pressure-diagnostic}
For the velocity in \eqref{supp-eq:manufactured} and the pressure \(\pressure=e^{-2t}P\)
in \eqref{eq:nonzero-pressure-data}, the prescribed body force is
\[
 \bm F(t)=e^{-t}\bm F_L+e^{-2t}(\bm F_Q+\nabla P),
\]
with \(\bm F_L,\bm F_Q\) from \eqref{supp-eq:manufactured-force}.
We use the same \(a,\alpha,\nu,s_+,s_-\), final time, and initialization degree
\(K=5\) as for the zero-pressure flow.
We compute the initial coefficients for these data and sample them on the four grids \(N=16,32,64,128\).
The leading pressure derivatives are \(\partial_t^s\pressure(0)=(-2)^sP\), and the
corresponding force derivatives contain \((-2)^s\nabla P\).

The nonzero pressure changes the time dependence of the sources.
For these parameters, \eqref{eq:first-divergence-source} gives
\begin{equation}\label{supp-eq:nonzero-pressure-g1}
 g_1(t)=-\tfrac16e^{-t}\sum_{i=1}^2\partial_i^3V_i
       +e^{-2t}(\nu\Delta P+2P)
       -e^{-3t}\bm V\cdot\nabla P.
\end{equation}
The momentum source has the form \(\bm B_1(t)=\sum_{j=1}^{4}e^{-jt}\bm b_j\). We
compute the four spatial coefficients \(\bm b_j\) using the five-direction Maxwell
recurrence and 280-bit Fourier convolution. In the leading equilibrium
coefficients, the term linear in \(\bm V\) alone carries \(e^{-t}\).
Both \(P\) and \(\bm V\bm V^\top\) carry \(e^{-2t}\), while \(P\bm V\)
and \(P\bm V\bm V^\top\) carry \(e^{-3t}\) and \(e^{-4t}\), respectively.
For \(s=0,1,2,3\), we compared \(\partial_t^s g_1(0)\) and each component of
\(\partial_t^s\bm B_1(0)\) with the initial-derivative recurrence. The Fourier
\(\ell^2\) norm of each of these twelve differences was below \(7.6\times10^{-81}\).
The residuals of \eqref{supp-eq:nonzero-pressure-g1}, the leading Navier--Stokes
equations, and the mean constraints also lay below this bound. For the initial
moment identities and the first two divergence conditions, the residuals were below
\(6.9\times10^{-82}\).

Set \(\bm d(t)=\nabla\Delta^{-1}g_1(t)\) and
\(\bm u_1=\bm z+\bm d\). We solve the general projected Oseen
equation \eqref{eq:oseen-projected}, with \(\bm z(0)=0\),
and recover \(p_1\) from \eqref{eq:corrector-pressure},
including the term \(-\partial_tg_1\).
At \(t=0\) we compare the independently computed velocity corrector with the
degree-three momentum coefficient minus \(P\bm V\), and the pressure corrector with
the degree-four density coefficient.
After conversion to binary64, each difference is below \(1.9\times10^{-16}\) in the Fourier \(\ell^2\) norm.

We repeated the sensitivity tests of Section~\ref{supp-sec:vector-diagnostic-details}
for this pressure profile at the same 129 comparison times. With tighter
DOP853 tolerances and a smaller maximum time step, the maximum changes
in Fourier \(\ell^2\) norm are approximately \(1.51\times10^{-14}\) for
the velocity corrector and \(1.38\times10^{-15}\) for the pressure corrector.
Increasing the cutoff from 12 to 16 changes the coefficients on the common
modes by less than \(1.06\times10^{-15}\) and \(1.27\times10^{-15}\),
respectively. To the precision shown, both the changes under tighter time
integration and the bounds on the changes in the common modes agree with
those for zero pressure.

On the additional modes, the maximum norms of the velocity and pressure
correctors are below \(6.26\times10^{-14}\) and \(1.09\times10^{-13}\),
respectively. The divergence-constraint residual is below \(3.6\times10^{-15}\).

At every time level of the binary64 evolution, including initialization, we compute
the four errors in \eqref{eq:common-coefficient-errors}. For pressure we
subtract the exact reference before removing the grid mean.
Each of the four grids reaches the final time in \(N^2/4\) steps.
We check density and momentum before physical recovery at initialization and after each streaming step.
Over all grid points and time levels, the minimum density was \(0.9998683053>1/2\),
and the maximum of \(|\bm q_h|/h\) was \(0.4712016491<1\).

\subsubsection{Extrapolation comparisons}
\begin{figure}[!htbp]\centering
\includegraphics{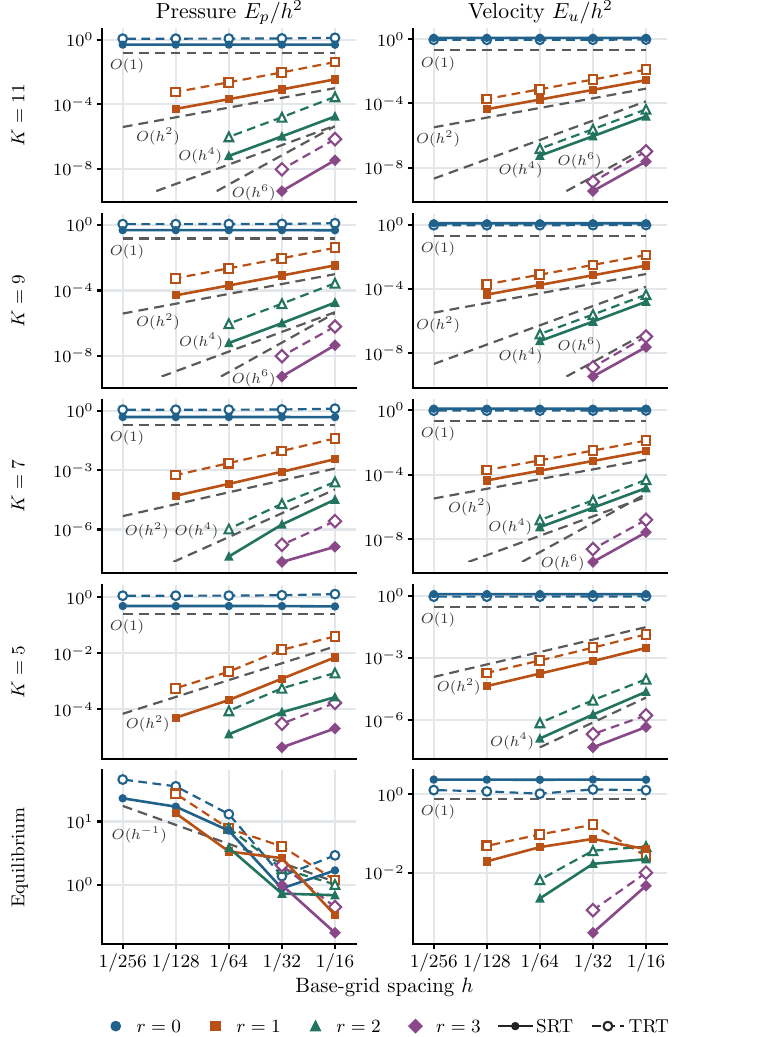}
\caption{Forced manufactured flow, \(\nu=0.1\), \(T=1/20\),
\(N=16,32,64,128,256\).
Columns show \(E_p/h^2\) (left) and \(E_u/h^2\) (right). From top to
bottom, the rows show \(K=11,9,7,5\) and equilibrium initialization.
Each panel has its own vertical scale. Color and marker
shape denote \(r=0,1,2,3\) extrapolation steps (\(r=0\) before
extrapolation), with \(5,4,3,2\) base resolutions, respectively.
Solid lines with filled markers denote SRT and dashed lines with open
markers denote CTRT. The gray dashed lines indicate reference slopes
selected from \(-1,0,2,4,6\). A slope \(s\) corresponds to order \(s+2\)
for the unscaled error, giving orders \(1,2,4,6,8\), respectively.
These conventions apply throughout this section.}
\label{supp-fig:manufactured}
\end{figure}

\begin{figure}[p]\centering
\includegraphics{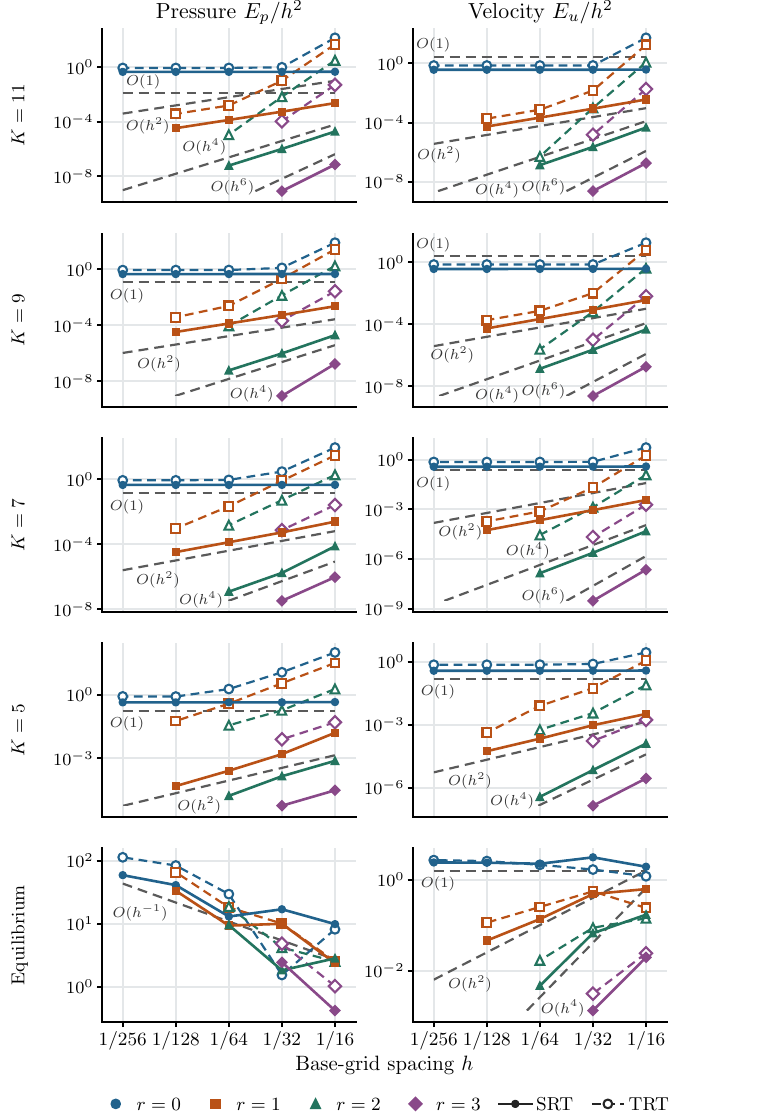}
\caption{Forced manufactured flow, \(\nu=0.001\), \(T=1/20\),
\(N=16,32,64,128,256\). Plotting conventions are as in
Figure~\ref{supp-fig:manufactured}.}
\label{supp-fig:manufactured-low-nu}
\end{figure}

Figures~\ref{supp-fig:manufactured} and \ref{supp-fig:manufactured-low-nu}
show orders close to two, four, six, and eight for both fields with
\(K=11\), for both collision schemes at \(\nu=0.1\) and for SRT at
\(\nu=0.001\). At \(\nu=0.1\), three extrapolation steps with \(K=5\)
give a pressure order close to four. With equilibrium initialization,
the pressure errors are larger than with \(K=11\), and one extrapolation
step does not give the near-fourth-order pressure convergence seen for \(K=11\).

\FloatBarrier

\subsection{Taylor--Green vortex}
\label{supp-sec:numerical-taylor-green}
For an unforced test with nonzero pressure, we use the decaying
Taylor--Green vortex on \(\Omega=[0,1)^2\):
\begin{align}
 \bm v(x,y,t)&=e^{-8\nu\pi^2t}
  \begin{pmatrix}\sin(2\pi x)\cos(2\pi y)\\
  -\cos(2\pi x)\sin(2\pi y)\end{pmatrix},\notag\\
 \pressure(x,y,t)&=\tfrac14 e^{-16\nu\pi^2t}
   \{\cos(4\pi x)+\cos(4\pi y)\},\qquad \bm F=\bm0.
 \label{supp-eq:TG}
\end{align}
Even for this explicit solution the initial velocity corrector is nonzero.
With \(X=2\pi x\) and \(Y=2\pi y\), its prescribed divergence and the
corresponding velocity field are
\begin{align}
 g_1^{(0)}&=\frac{2\pi}{4}\{\cos X\cos(3Y)-\cos(3X)\cos Y\},\notag\\
 \bm U_1^{(0)}&=\frac1{40}
 \begin{pmatrix}\sin X\cos(3Y)-3\sin(3X)\cos Y\\
 3\cos X\sin(3Y)-\cos(3X)\sin Y\end{pmatrix}.
 \label{supp-eq:TG-initial-correction}
\end{align}
It satisfies \(\nabla\!\cdot\bm U_1^{(0)}=g_1^{(0)}\), as required
by the initial compatibility condition.

\begin{figure}[p]\centering
\includegraphics{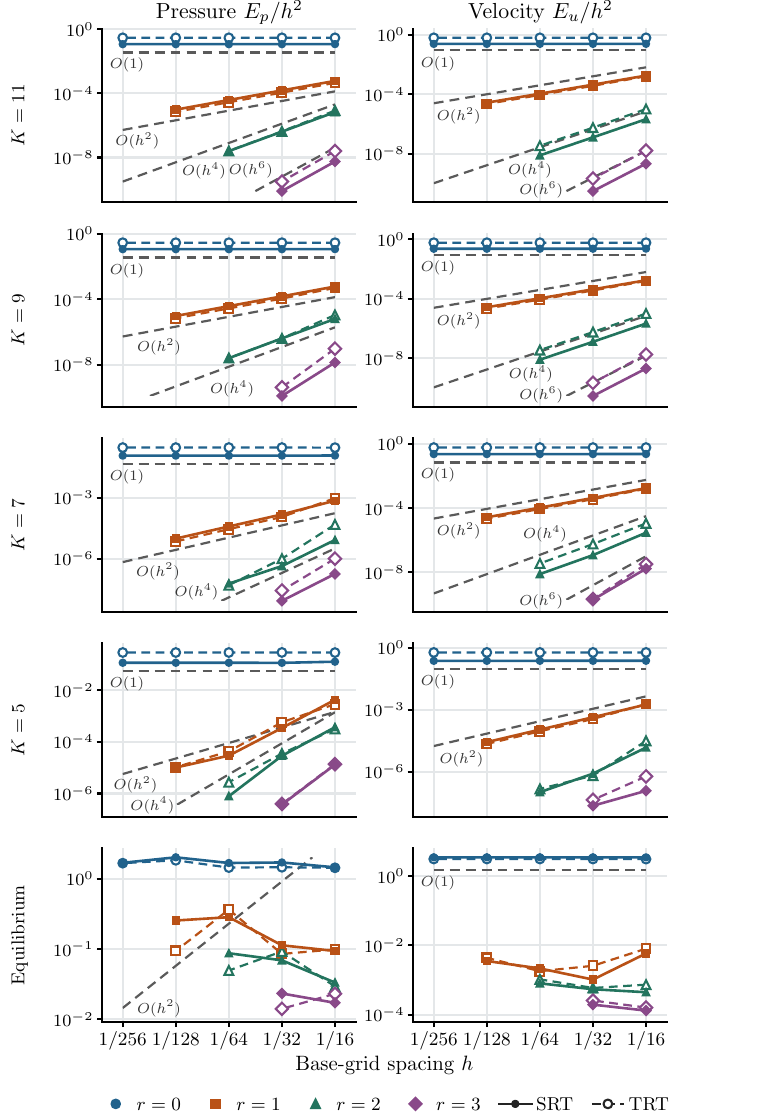}
\caption{Taylor--Green vortex, \(\nu=0.1\), \(T=1/20\),
\(N=16,32,64,128,256\). Plotting conventions are as in
Figure~\ref{supp-fig:manufactured}.}
\label{supp-fig:TG}
\end{figure}

In Figure~\ref{supp-fig:TG}, the \(K=11\) preparations at \(\nu=0.1\)
give orders close to two, four, six, and eight for both fields with
SRT and CTRT. Equilibrium initialization gives errors of approximately
second order before extrapolation. Its observed velocity orders after
extrapolation are lower than those obtained with \(K=11\), even though
the initial macroscopic fields are exact.

\begin{figure}[p]\centering
\includegraphics{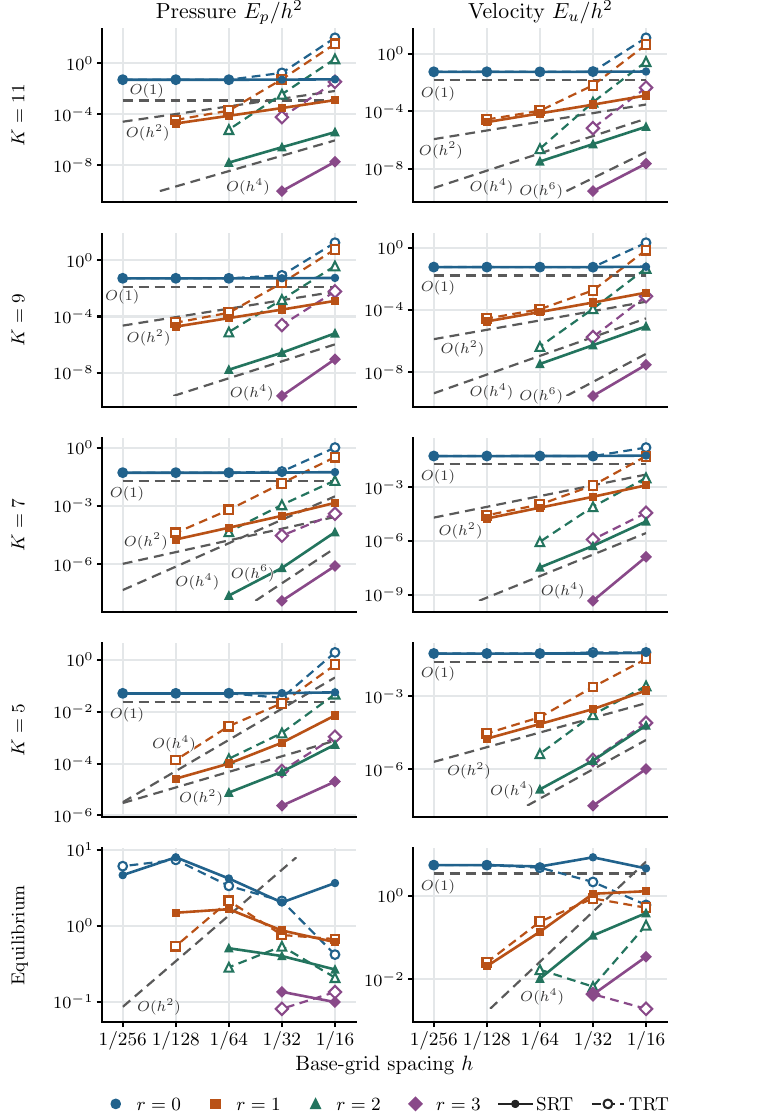}
\caption{Taylor--Green vortex, \(\nu=0.001\), \(T=1/20\),
\(N=16,32,64,128,256\). Plotting conventions are as in
Figure~\ref{supp-fig:manufactured}.}
\label{supp-fig:TG-low-nu}
\end{figure}

At \(\nu=0.001\) (Figure~\ref{supp-fig:TG-low-nu}), SRT with \(K=11\)
retains orders close to two, four, and six through two stages, with a
three-stage pressure order above eight on the last refinement.
For CTRT at \(r=3\), increasing \(K\) does not always reduce the errors
on these grids.

\FloatBarrier

\subsection{Arnold--Beltrami--Childress flow}
\label{supp-sec:numerical-beltrami}
The Arnold--Beltrami--Childress (ABC) flow is a three-dimensional
Beltrami flow with three nonzero velocity components and nonconstant
pressure. We use D3N7 on \(\Omega=[0,1)^3\). Let
\(k=2\pi\), \(A=0.05\), and set
\begin{align}
 \bm V(x,y,z)&=A
 \begin{pmatrix}\sin(kz)+\cos(ky)\\
                 \sin(kx)+\cos(kz)\\
                 \sin(ky)+\cos(kx)\end{pmatrix},\notag\\
 \bm v(x,y,z,t)&=e^{-\nu k^2t}\bm V(x,y,z),\notag\\
 \pressure(x,y,z,t)&=-\tfrac12e^{-2\nu k^2t}
                    (|\bm V|^2-3A^2),\qquad \bm F=\bm0.
 \label{supp-eq:ABC}
\end{align}
The identities \(\nabla\!\cdot\bm V=0\),
\(\nabla\times\bm V=k\bm V\), and \(\Delta\bm V=-k^2\bm V\)
give \((\bm V\cdot\nabla)\bm V=\nabla(|\bm V|^2/2)\), verifying
the unforced Navier--Stokes solution. The constant \(3A^2\) makes
the pressure mean zero.

\begin{figure}[p]\centering
\includegraphics{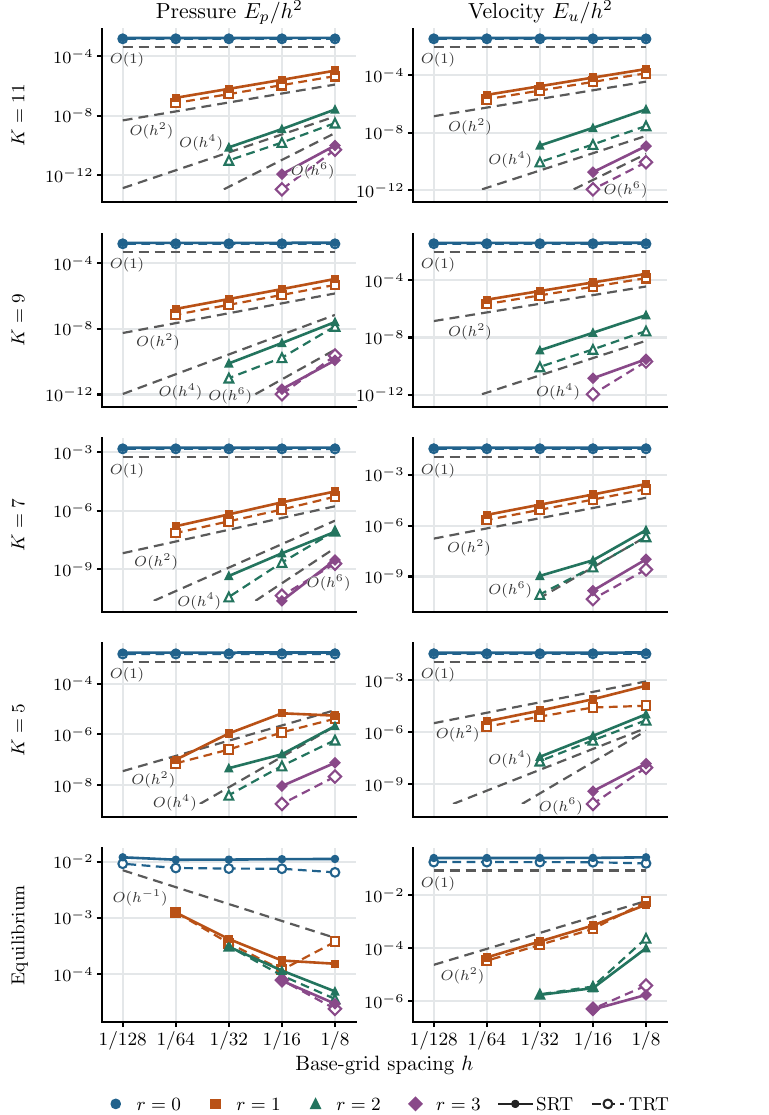}
\caption{ABC flow, \(\nu=0.1\), \(T=1/28\),
\(N=8,16,32,64,128\). Plotting conventions are as in
Figure~\ref{supp-fig:manufactured}.}
\label{supp-fig:ABC}
\end{figure}

\begin{figure}[p]\centering
\includegraphics{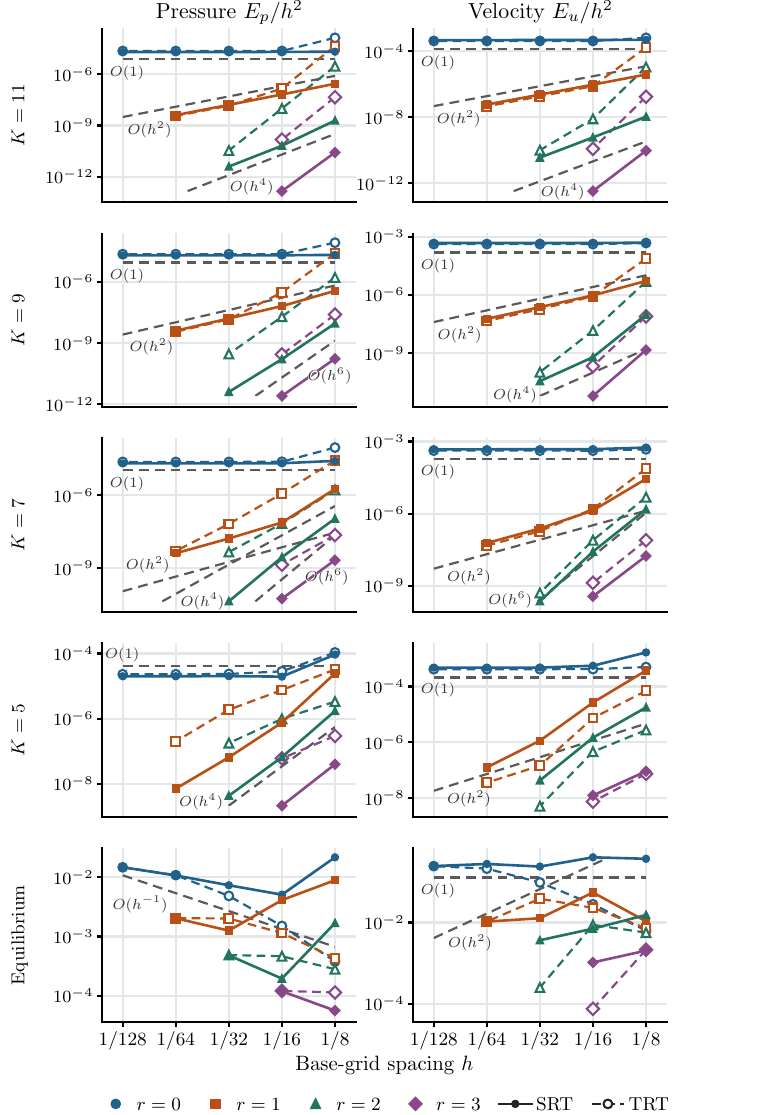}
\caption{ABC flow, \(\nu=0.001\), \(T=1/28\),
\(N=8,16,32,64,128\). Plotting conventions are as in
Figure~\ref{supp-fig:manufactured}.}
\label{supp-fig:ABC-low-nu}
\end{figure}

At \(\nu=0.1\) (Figure~\ref{supp-fig:ABC}), \(K=11\) gives approximately
second-, fourth-, and sixth-order errors through two stages. The
three-stage velocity orders are close to eight for both methods.
The pressure order is close to eight for SRT and larger for CTRT on
the available refinement pair. Equilibrium initialization leaves
much larger pressure errors that decrease only slowly after
extrapolation. At \(\nu=0.001\) (Figure~\ref{supp-fig:ABC-low-nu}), SRT
with \(K=11\) retains the same order pattern through two stages.

For SRT at \(\nu=0.1\), increasing the preparation degree from \(K=9\)
to \(K=11\) changes the observed velocity order after three steps of
extrapolation from \(6.413\) to \(8.026\) on the last pair of base grids.
On the grid sequence ending at \(N_f=128\), the corresponding errors are
\(5.65\times10^{-14}\) and \(6.98\times10^{-14}\). The higher observed
order thus accompanies a slightly larger error at this resolution.

For each of the three flows at \(\nu=0.001\), CTRT with
\(K=11\) gives larger velocity and pressure errors at \(T\) after three
dyadic extrapolation steps than after two when the finest resolution
\(N_f\) is held fixed (Table~\ref{supp-tab:revision-low-viscosity-penalty}).
The two calculations have different costs. The observed error ratios alone
cannot distinguish the effects of initialization, the relaxation rates,
and the higher-order terms on these grids.

\begin{table}[htbp]\centering\small
\caption{Terminal error ratios \(E^{(3)}/E^{(2)}\) for CTRT at \(\nu=0.001\)
and \(K=11\). After \(r\) dyadic extrapolation steps, we measure
\(E^{(r)}\) on the base grid of resolution \(N_f/2^r\).
At fixed finest resolution \(N_f\), the numerator and denominator
therefore use base resolutions \(N_f/8\) and \(N_f/4\), respectively.
A ratio above one means that the three-step error is larger.}
\label{supp-tab:revision-low-viscosity-penalty}
\begin{tabular}{@{}lrrr@{}}\toprule
Flow & $N_f$ & Velocity & Pressure\\\midrule
Manufactured & 256 & 119.05 & 38.83\\
Taylor--Green & 256 & 107.54 & 37.78\\
ABC & 128 & 4.86 & 17.55\\
\bottomrule\end{tabular}
\end{table}

\FloatBarrier

\subsection{Loss of density positivity on a coarse grid}
\label{supp-sec:numerical-density}
To examine the small-\(h\) restriction in Theorem~\ref{thm:finite},
we compute the initial and first-step densities for the manufactured
and Taylor--Green flows at \(\nu=0.001\), with
\(a=\alpha=1/5\), CTRT, and preparation degree
\(K=11\). The same continuous preparation coefficients are
sampled at \(N=8,16,32\). The coarsest grid, \(N=8\), is additional
to the two-dimensional refinement sequences above. We compute the
first step in binary64 arithmetic.

\begin{table}[htbp]\centering\small
\caption{Initial and first-step density for CTRT at
\(\nu=0.001\), \(K=11\). The scalar grid function \(\eta_h^0\) is defined in
\eqref{supp-eq:streamed-density-decomposition}.}
\label{supp-tab:coarse-density}
\begin{tabular}{lcrrr}\toprule
Flow & \(h\) & \(\min\rho_h^0\) & \(\min\rho_h^1\)
     & \(\|\eta_h^0\|_\infty\)\\\midrule
Manufactured & \(1/8\)  & 0.998822 & \(-347.829641\) & \(4.36529\times10^2\)\\
             & \(1/16\) & 0.999948 & 0.935464 & \(6.44990\times10^{-2}\)\\
             & \(1/32\) & 0.999997 & 0.999992 & \(5.93326\times10^{-6}\)\\\midrule
Taylor--Green & \(1/8\)  & 0.992203 & \(-303.482938\) & \(3.04478\times10^2\)\\
              & \(1/16\) & 0.998048 & 0.951488 & \(4.67888\times10^{-2}\)\\
              & \(1/32\) & 0.999512 & 0.999508 & \(1.83687\times10^{-5}\)\\
\bottomrule\end{tabular}
\end{table}

On both \(N=8\) grids, the initial minimum density exceeds \(0.99\),
but the minimum after one step is negative (Table~\ref{supp-tab:coarse-density}).
For the manufactured flow, \eqref{supp-eq:streamed-density-margin} gives lower
bounds of \(0.935457\) and \(0.999991\) at \(N=16,32\), respectively.
For Taylor--Green the corresponding bounds are \(0.951488\) and \(0.999508\).
All four lower bounds exceed \(c_\rho=1/2\) after the first step.

The large corrections depend on the preparation and relaxation
parameters. Here
\[
 s_+=\frac{2\nu}{1+\nu},\qquad
 \tau_+=\frac{1+\nu}{2\nu}=500.5.
\]
For example, \eqref{eq:population-recursion} gives the second-degree
density coefficient
\[
 [\bm f_{\pm i,[2]}]_\rho
       =a\pressure-\frac{\alpha\tau_+}{2}\partial_{x_i}v_i.
\]
Its derivative terms cancel in the local density moment because
\(\nabla\!\cdot\bm v=0\), although individual directional terms
can be large. Higher-degree coefficients contain further
inverse-collision factors and solution derivatives, so the weighted
terms \(h^k\bm\Phi_k^{(0)}\) need not be small on a coarse grid.
Streaming can destroy these local cancellations, as the large values
of \(\|\eta_h^0\|_\infty\) at \(N=8\) illustrate. We stopped both
\(N=8\) calculations after one step and omitted them from extrapolation.
Here we apply \eqref{supp-eq:streamed-density-margin} only at \(n=0\).
Under the assumptions of Theorem~\ref{thm:finite}, the first-exit argument
in Section~\ref{sec:finite-theorem} establishes admissibility up to \(T\)
on every contributing grid for sufficiently small \(h\).
\FloatBarrier

\subsection{A precision comparison for Richardson extrapolation}
\label{supp-sec:revision-precision}
For the manufactured flow at \(\nu=0.1\), we repeat the CTRT experiment
with degree-nine preparation on grids with \(N=16,32,64,128\) up to
\(T=1/20\). Both calculations use the same algorithm and the same decimal
representations of the initial coefficients. We use 53-bit significands
in one calculation and 113-bit significands in the other for initial
sampling, collision, streaming, and recovery of the physical fields.
In binary128 arithmetic we restrict the terminal fields to the coarse
grid, extrapolate, and compute the differences between the two extrapolated
solutions. We subtract the grid mean from the pressure difference before
taking its norm.

\begin{table}[tb]
\centering
\caption{Degree-nine preparation at \(T=1/20\). Each grid sequence ends
at \(N=128\). The errors \(E_u,E_p\) are those of the binary128
extrapolated fields. The quantities \(D_u,D_p\) are discrete norms of
the differences between fields extrapolated from the binary128 and
binary64 solutions. We remove the grid mean of the pressure difference.}
\label{supp-tab:revision-precision}
\small
\begin{tabular}{ccrrrr}
\toprule
Stages & Grid tuple & \(E_u\) & \(D_u\) & \(E_p\) & \(D_p\)\\
\midrule
1 & \(64,128\) & \(1.872\,10^{-7}\) & \(3.688\,10^{-16}\) & \(5.561\,10^{-7}\) & \(3.418\,10^{-15}\)\\
2 & \(32,64,128\) & \(2.422\,10^{-9}\) & \(3.919\,10^{-16}\) & \(1.518\,10^{-8}\) & \(3.626\,10^{-15}\)\\
3 & \(16,32,64,128\) & \(4.162\,10^{-10}\) & \(3.973\,10^{-16}\) & \(2.464\,10^{-9}\) & \(3.725\,10^{-15}\)\\
\bottomrule
\end{tabular}
\end{table}

For three stages, the ratios \(D_u/E_u\) and \(D_p/E_p\) are
\(9.55\times10^{-7}\) and \(1.51\times10^{-6}\), respectively.
On these grids both differences between precisions are therefore much
smaller than the corresponding discretization errors.

For all eight trajectories we checked every initial and streamed state
for finite populations, \(\rho_h\ge1/2\), and \(|\bm q_h|/h\le1\).
All reached \(T\). Over all grid points and time levels the minimum
density was \(0.9999175081\) and the maximum of \(|\bm q_h|/h\) was
\(0.4712010228\).

\section{Grid refinement for higher-order extrapolation}
\label{supp-sec:high-order-details}
The binary128 refinement runs at \(\nu=0.1\) use D2N5 for the forced
flow \eqref{supp-eq:manufactured}--\eqref{supp-eq:manufactured-force} with
\(a=\alpha=1/5\) and \(T=1/20\), and D3N7 for the ABC flow
\eqref{supp-eq:ABC} with \(a=\alpha=1/7\) and \(T=1/28\). Both use
\(s_-=20/11\), with \(s_+=20/11\) for SRT and \(s_+=2/11\) for
complementary TRT. In each binary128 calculation listed in
Table~\ref{supp-tab:high-order-monitoring}, \(\rho_h\ge1/2\) and
\(|\bm q_h|/h\le1\) at every node, both initially and after every
streaming step through \(T\).

For \(K=19\) (Section~\ref{supp-sec:seven-cancellations}), we check that
the density stays positive and the populations remain finite at every update.
We report spatial extrema of \(\rho_h\) and \(|\bm q_h|/h\) only at
initialization and at \(T\). In the \(N=16\) Taylor--Green calculation
with SRT at \(\nu=0.1\),
\(\max_x|\bm q_h^0(x)|/h\simeq1.000414>1\).
We use the terminal errors and adjacent-grid rates defined in
\eqref{eq:high-order-errors}--\eqref{eq:high-order-rate} of the main article.

\subsection{Grid families, initial data, and arithmetic}
We use fixed-ratio Richardson extrapolation
\cite{richardson-gaunt} as defined in \eqref{eq:general-richardson}
of the main article. For \(K=13\), multiplying each base resolution
\(N=8,12,16,20,24\) by \(1,\ldots,6\) gives the distinct resolutions
\[
 8,12,16,20,24,32,36,40,48,60,64,72,80,96,100,120,144.
\]
For \(K=15\), the base resolutions \(N=8,12,16,20\) and factors \(1,\ldots,7\) give
\[
\begin{gathered}
 8,12,16,20,24,32,36,40,48,56,60,64,72,80,84,96,\\
 100,112,120,140.
\end{gathered}
\]
The additional \(K=15\) calculation at \(N=28\) enters the counts in
Table~\ref{supp-tab:high-order-monitoring} but none of the four extrapolations.
A grid of resolution \(N\) takes \(N^2/4\) updates to reach \(T\).
At each node we record the initial density and momentum and the physical
fields at \(T\). The extrema include the initial and final
states. The update uses no clipping or resetting to enforce positivity.

We compute the continuous coefficients through degree fifteen at 280-bit
precision and truncate the resulting polynomial for \(K=13\). We checked
the population moment identities through degree fifteen. A separate
360-bit calculation checked the divergence identities through level seven.
Whenever a Fourier field is formed, both calculations discard coefficients
of magnitude at most \(10^{-65}\) times the largest magnitude in that field.
Let \(\widehat\Phi^{(b)}_{k,j,c}(\ell)\) be the Fourier coefficient of the
degree-\(k\) initial population in direction \(j\) and component \(c\),
computed at \(b\) bits. To compare the two calculations, set
\[
 \mathfrak D_N=\sum_{k=1}^{15}N^{-k}
 \sum_{j\in\{0,\pm1,\pm2\}}\sum_{c=0}^{2}\sum_{\ell\in\mathbb Z^2}
 \left|\widehat\Phi^{(360)}_{k,j,c}(\ell)-\widehat\Phi^{(280)}_{k,j,c}(\ell)\right|.
\]
Here \(c=0\) denotes density and \(c=1,2\) denote momentum. A missing
coefficient in either finite Fourier representation is assigned value
zero. The sum bounds the pointwise difference between the two prepared
population vectors. At \(N=8\) it is approximately \(9.4142\times10^{-86}\)
for SRT and \(3.2763\times10^{-84}\) for CTRT. This comparison cannot
detect errors shared by both calculations, including those caused by
discarding the same Fourier modes.

For the \(K=13,15\) manufactured-flow refinements above and the \(K=11\)
ABC refinements in Table~\ref{supp-tab:high-order-abc-full}, we use
IEEE binary128 arithmetic (113 significand bits) for sampling,
evolution, and physical recovery. Fourier synthesis uses a radix-two
transform when \(N\) is a power of two and a mixed-radix transform
otherwise. After restriction to coincident base-grid nodes, we extrapolate
the stored fields and evaluate the terminal error norms in 256-bit MPFR
arithmetic. We use the same precision for the differences between
extrapolated binary64 and binary128 fields in
Table~\ref{supp-tab:high-order-precision}. We subtract the base-grid mean
from the full pressure error before taking its norm and also record
the mean and the unprojected norm. Section~\ref{supp-sec:seven-cancellations}
gives the \(K=19\) results with 256-bit evolution and their precision
comparisons.

We compared the nonlinear update with an independent MPFR calculation.
We checked Fourier synthesis against direct summation both when \(N\)
is a power of two and when it is not. We also compared the recovered
velocity and pressure at the end of short runs. With prescribed fields,
we checked restriction to coarse grids, Richardson cancellation, and
the pressure norm after subtraction of the grid mean.

For \(r\) cancellations, the weights in \eqref{eq:general-richardson}
satisfy \(\sum_{j=0}^r w_j=1\) and \(\sum_{j=0}^r w_jq_j^{-2s}=0\)
for \(1\le s\le r\). With consecutive integer refinement factors,
\(\sum_{j=0}^r|w_j|\) is approximately \(12.69\), \(26.44\), and \(55.82\)
for \(r=4,5,6\), respectively. Each sum bounds the amplification of
perturbations in the restricted fields.

\subsection{Terminal errors for the manufactured flow}
\begin{samepage}
Table~\ref{supp-tab:high-order-10} gives the complete sequences for four and
five Richardson cancellations with the same \(K=13\) initialization.
The target orders are ten and twelve, respectively. On the finest
base-grid pair, \(N=20\) and \(N=24\), five cancellations give velocity
and pressure orders of \(12.210\) and \(12.887\) for SRT and \(12.516\)
and \(12.341\) for complementary TRT. Table~\ref{supp-tab:high-order-14}
gives the six-cancellation results for \(K=15\) on the four base grids
\(N=8,12,16,20\).\par
\end{samepage}

\begin{table}[htbp]\centering\small
\caption{Terminal D2N5 errors for the manufactured flow at \(\nu=0.1\), \(T=1/20\), and \(K=13\).
For \(r\) cancellations, the 256-bit calculation of \(E_u,E_p\) uses binary128 fields on \(N,2N,\ldots,(r+1)N\).
The rates \(q_u,q_p\) compare successive base resolutions at fixed \(r\) and collision model. TRT denotes complementary TRT.}
\label{supp-tab:high-order-10}\label{supp-tab:high-order-12}
\begin{tabular}{@{}rlrrrrr@{}}\toprule
\(r\) & Collision & Base \(N\) & \(E_u\) & \(q_u\) & \(E_p\) & \(q_p\)\\\midrule
4 & SRT & 8 & \(2.814\times10^{-9}\) & -- & \(6.254\times10^{-8}\) & --\\
 & & 12 & \(7.088\times10^{-11}\) & 9.079 & \(2.813\times10^{-10}\) & 13.328\\
 & & 16 & \(3.438\times10^{-12}\) & 10.519 & \(1.032\times10^{-11}\) & 11.488\\
 & & 20 & \(3.441\times10^{-13}\) & 10.315 & \(8.920\times10^{-13}\) & 10.974\\
 & & 24 & \(5.354\times10^{-14}\) & 10.204 & \(1.318\times10^{-13}\) & 10.489\\
\addlinespace[2pt]
 & TRT & 8 & \(4.528\times10^{-8}\) & -- & \(7.421\times10^{-7}\) & --\\
 & & 12 & \(7.468\times10^{-10}\) & 10.124 & \(2.449\times10^{-9}\) & 14.092\\
 & & 16 & \(3.015\times10^{-11}\) & 11.156 & \(1.420\times10^{-10}\) & 9.898\\
 & & 20 & \(2.787\times10^{-12}\) & 10.671 & \(1.395\times10^{-11}\) & 10.399\\
 & & 24 & \(4.175\times10^{-13}\) & 10.413 & \(2.134\times10^{-12}\) & 10.298\\
\midrule
5 & SRT & 8 & \(8.906\times10^{-11}\) & -- & \(1.359\times10^{-9}\) & --\\
 & & 12 & \(5.824\times10^{-13}\) & 12.405 & \(4.567\times10^{-12}\) & 14.047\\
 & & 16 & \(1.590\times10^{-14}\) & 12.517 & \(1.000\times10^{-13}\) & 13.283\\
 & & 20 & \(1.008\times10^{-15}\) & 12.359 & \(4.911\times10^{-15}\) & 13.506\\
 & & 24 & \(1.089\times10^{-16}\) & 12.210 & \(4.686\times10^{-16}\) & 12.887\\
\addlinespace[2pt]
 & TRT & 8 & \(1.543\times10^{-9}\) & -- & \(2.594\times10^{-8}\) & --\\
 & & 12 & \(1.046\times10^{-11}\) & 12.317 & \(3.060\times10^{-11}\) & 16.630\\
 & & 16 & \(2.587\times10^{-13}\) & 12.859 & \(9.650\times10^{-13}\) & 12.015\\
 & & 20 & \(1.470\times10^{-14}\) & 12.852 & \(5.938\times10^{-14}\) & 12.495\\
 & & 24 & \(1.501\times10^{-15}\) & 12.516 & \(6.258\times10^{-15}\) & 12.341\\
\bottomrule\end{tabular}
\end{table}

For the fourteenth-order formula in Table~\ref{supp-tab:high-order-14},
the observed orders on successive pairs of base grids range from
\(13.20\) to \(17.53\). We estimate these orders from errors at \(T\),
whereas the bound in Corollary~\ref{cor:richardson-accuracy} holds
at all common time levels up to \(T\).

\begin{table}[htbp]\centering\small
\caption{Terminal D2N5 errors at \(T=1/20\) with \(K=15\) and six
cancellations (target order fourteen). Each row uses the binary128
fields on \(N,2N,\ldots,7N\). We evaluate the weights, reference fields,
and errors at 256 bits. Rates compare adjacent base resolutions for
the same collision model.}
\label{supp-tab:high-order-14}
\begin{tabular}{@{}lrrrrr@{}}\toprule
Collision & \(N\) & \(E_u\) & Rate & \(E_p\) & Rate\\\midrule
SRT & 8 & \(2.389\times10^{-12}\) & -- & \(3.648\times10^{-11}\) & --\\
SRT & 12 & \(1.132\times10^{-14}\) & 13.200 & \(1.000\times10^{-13}\) & 14.549\\
SRT & 16 & \(7.315\times10^{-17}\) & 17.526 & \(1.508\times10^{-15}\) & 14.582\\
SRT & 20 & \(3.580\times10^{-18}\) & 13.521 & \(3.044\times10^{-17}\) & 17.490\\
TRT & 8 & \(4.324\times10^{-11}\) & -- & \(6.202\times10^{-10}\) & --\\
TRT & 12 & \(1.482\times10^{-13}\) & 13.998 & \(1.157\times10^{-12}\) & 15.499\\
TRT & 16 & \(2.067\times10^{-15}\) & 14.851 & \(1.052\times10^{-14}\) & 16.340\\
TRT & 20 & \(7.235\times10^{-17}\) & 15.024 & \(3.027\times10^{-16}\) & 15.899\\
\bottomrule\end{tabular}
\end{table}

\subsection{Precision and admissibility}
The binary64 and binary128 calculations start from the same
coefficient data. Initial sampling, evolution, and recovery use the
indicated precision. We extrapolate both sets of terminal fields and
compute the norm of their difference in 256-bit MPFR arithmetic.

\begin{table}[htbp]\centering\footnotesize
\caption{Precision comparisons at \(K=13,r=5,N=24\) and \(K=15,r=6,N=20\).
Both sets of terminal fields are extrapolated with the same 256-bit weights.
The two error columns use the same 256-bit analytic reference. The last
column gives the 256-bit norm of the difference between extrapolated
fields. For pressure we remove the grid mean of the error or difference
before taking its norm.}
\label{supp-tab:high-order-precision}
\begin{tabular}{@{}lrlrrr@{}}\toprule
Collision & \(K\) & Field & Binary128 error & Binary64 error & Field difference\\\midrule
SRT & 13 & Velocity & \(1.089\times10^{-16}\) & \(2.392\times10^{-14}\) & \(2.392\times10^{-14}\)\\
SRT & 13 & Pressure & \(4.686\times10^{-16}\) & \(2.589\times10^{-13}\) & \(2.589\times10^{-13}\)\\
SRT & 15 & Velocity & \(3.580\times10^{-18}\) & \(4.118\times10^{-14}\) & \(4.118\times10^{-14}\)\\
SRT & 15 & Pressure & \(3.044\times10^{-17}\) & \(4.327\times10^{-13}\) & \(4.327\times10^{-13}\)\\
TRT & 13 & Velocity & \(1.501\times10^{-15}\) & \(2.988\times10^{-15}\) & \(2.557\times10^{-15}\)\\
TRT & 13 & Pressure & \(6.258\times10^{-15}\) & \(4.916\times10^{-14}\) & \(4.870\times10^{-14}\)\\
TRT & 15 & Velocity & \(7.235\times10^{-17}\) & \(4.483\times10^{-15}\) & \(4.483\times10^{-15}\)\\
TRT & 15 & Pressure & \(3.027\times10^{-16}\) & \(8.036\times10^{-14}\) & \(8.036\times10^{-14}\)\\
\bottomrule\end{tabular}
\end{table}

\begin{samepage}
The binary64 calculations no longer resolve the smallest errors in
Table~\ref{supp-tab:high-order-precision}. The differences between the fields
measure sensitivity to rounding in sampling, time stepping, and recovery.
Errors in the initial coefficients shared by both calculations also enter
\eqref{eq:preparation-budget} but are invisible in this comparison.\par
\end{samepage}

\begin{table}[htbp]\centering\footnotesize
\caption{Binary128 calculations at \(\nu=0.1\). Every grid reached \(T\).
Each extremum is taken over all runs in the row and all spatial nodes.
The last two columns also range over all time levels from zero to \(T\).
The density lower bound and the bound on \(|\bm q_h|/h\) used in these
calculations are \(1/2\) and \(1\), respectively.}
\label{supp-tab:high-order-monitoring}
\begin{tabular}{@{}llrrrrr@{}}\toprule
Model & Collision & \(K\) & Runs & \(\min\rho_h^0\) & \(\min\rho_h^n\) & \(\max|\bm q_h^n|/h\)\\\midrule
D2N5 & SRT & 13 & 17 & 0.999792728 & 0.999781597 & 0.476538334\\
D2N5 & SRT & 15 & 21 & 0.999789941 & 0.999782775 & 0.476545511\\
D2N5 & TRT & 13 & 17 & 0.998137705 & 0.998137705 & 0.471208976\\
D2N5 & TRT & 15 & 21 & 0.998122006 & 0.998122006 & 0.471207241\\
D3N7 & SRT & 11 & 7 & 0.999941406 & 0.999941406 & 0.122474367\\
D3N7 & TRT & 11 & 7 & 0.999941403 & 0.999941403 & 0.122474368\\
\bottomrule\end{tabular}
\end{table}

\subsection{ABC flow with zero, one, and two extrapolation steps}
The ABC computations use \eqref{supp-eq:ABC}, \(\nu=0.1\), \(K=11\),
\(a=\alpha=1/7\), and \(T=1/28\), with binary128 sampling, evolution, and recovery,
the same 256-bit MPFR postprocessing, and per-step admissibility checks.
For each collision model we use the seven grid resolutions
\(N=8,12,16,24,32,36,48\). Table~\ref{supp-tab:high-order-abc-full} lists the
terminal errors for \(r=0,1,2\). On the two finest base grids
(\(N=12,16\)), the observed orders for velocity are
\(2.019,3.982,6.188\) for SRT and \(1.989,3.999,6.180\) for CTRT.
The corresponding orders for pressure are \(2.017,4.029,6.282\)
and \(1.992,4.005,6.095\), respectively.
Section~\ref{supp-sec:seven-cancellations} reports a separate ABC test
with seven extrapolation steps.
\begin{table}[htbp]\centering\small
\caption{D3N7 ABC refinement sequences, \(K=11\), \(\nu=0.1\), \(T=1/28\). Stage \(r\) uses \(N,2N,\ldots,(r+1)N\). Terminal errors use 256-bit postprocessing of stored binary128 fields.}
\label{supp-tab:high-order-abc-full}
\begin{tabular}{@{}lrrrrrr@{}}\toprule
Collision & \(r\) & \(N\) & \(E_u\) & Rate & \(E_p\) & Rate\\\midrule
SRT & 0 & 8 & \(6.333\times10^{-4}\) & -- & \(2.740\times10^{-5}\) & --\\
SRT & 0 & 12 & \(2.773\times10^{-4}\) & 2.037 & \(1.201\times10^{-5}\) & 2.034\\
SRT & 0 & 16 & \(1.552\times10^{-4}\) & 2.019 & \(6.725\times10^{-6}\) & 2.017\\
SRT & 1 & 8 & \(4.220\times10^{-6}\) & -- & \(1.699\times10^{-7}\) & --\\
SRT & 1 & 12 & \(8.478\times10^{-7}\) & 3.958 & \(3.264\times10^{-8}\) & 4.069\\
SRT & 1 & 16 & \(2.696\times10^{-7}\) & 3.982 & \(1.024\times10^{-8}\) & 4.029\\
SRT & 2 & 8 & \(1.177\times10^{-8}\) & -- & \(7.440\times10^{-10}\) & --\\
SRT & 2 & 12 & \(8.974\times10^{-10}\) & 6.348 & \(5.423\times10^{-11}\) & 6.459\\
SRT & 2 & 16 & \(1.513\times10^{-10}\) & 6.188 & \(8.901\times10^{-12}\) & 6.282\\
TRT & 0 & 8 & \(5.315\times10^{-4}\) & -- & \(2.319\times10^{-5}\) & --\\
TRT & 0 & 12 & \(2.383\times10^{-4}\) & 1.978 & \(1.038\times10^{-5}\) & 1.983\\
TRT & 0 & 16 & \(1.345\times10^{-4}\) & 1.989 & \(5.852\times10^{-6}\) & 1.992\\
TRT & 1 & 8 & \(2.157\times10^{-6}\) & -- & \(7.268\times10^{-8}\) & --\\
TRT & 1 & 12 & \(4.264\times10^{-7}\) & 3.997 & \(1.432\times10^{-8}\) & 4.007\\
TRT & 1 & 16 & \(1.350\times10^{-7}\) & 3.999 & \(4.524\times10^{-9}\) & 4.005\\
TRT & 2 & 8 & \(8.355\times10^{-10}\) & -- & \(9.328\times10^{-11}\) & --\\
TRT & 2 & 12 & \(6.246\times10^{-11}\) & 6.397 & \(6.349\times10^{-12}\) & 6.628\\
TRT & 2 & 16 & \(1.056\times10^{-11}\) & 6.180 & \(1.099\times10^{-12}\) & 6.095\\
\bottomrule\end{tabular}
\end{table}

\subsection{A binary128 first-step density check}
For the manufactured flow at \(\nu=0.001\), complementary TRT,
and \(K=11\), we sample the common coefficients at \(N=8,16,32\)
and perform one binary128 update.
\begin{table}[htbp]\centering\small
\caption{Binary128 first-step results for complementary TRT at \(\nu=0.001\)
and \(K=11\). The minima are spatial minima of density. The maxima are
spatial maxima of the momentum magnitude divided by \(h\).}
\label{supp-tab:high-order-density}
\begin{tabular}{@{}rrrrr@{}}\toprule
\(N\) & \(\min\rho_h^0\) & \(\min\rho_h^1\) & \(\max|\bm q_h^0|/h\) & \(\max|\bm q_h^1|/h\)\\\midrule
8 & 0.998822 & -347.829641 & 0.459126 & 176.388305\\
16 & 0.999948 & 0.935464 & 0.468688 & 0.529012\\
32 & 0.999997 & 0.999992 & 0.470626 & 0.470559\\
\bottomrule\end{tabular}
\end{table}
To measure the density after one step, we start from positive finite
densities on all three grids, without imposing the comparison margins.
At \(N=8\) the minimum exceeds \(0.99\) initially and becomes negative
after one step. We stopped this calculation there and omitted it from
extrapolation. At \(N=16,32\) the minimum remains positive after one
step. Section~\ref{supp-sec:numerical-density} compares the binary64 results
for the manufactured and Taylor--Green flows with the sufficient
first-step density bound.
\FloatBarrier

\subsection{Seven Richardson cancellations}
\label{supp-sec:seven-cancellations}
We initialize through degree \(K=19\) for the forced flow
\eqref{supp-eq:manufactured} with \(\pressure=0\), the Taylor--Green vortex
\eqref{supp-eq:TG}, and the ABC flow \eqref{supp-eq:ABC}. The two D2N5 flows use
\(a=\alpha=1/5\) and \(T=1/20\). For D3N7 we use \(a=\alpha=1/7\)
and \(T=1/28\). At each viscosity \(\nu\in\{0.1,0.001\}\) we set
\(s_-=2/(1+\nu)\), with \(s_+=s_-\) for SRT and \(s_+=2-s_-\) for
complementary TRT. We compute the initial coefficients at 384 bits.
In each Fourier field the cutoff is \(2^{-336}\) times the largest
coefficient magnitude. We use 256-bit arithmetic for sampling,
evolution, recovery, and extrapolation in the results below.

For each base resolution \(N\), the grid of resolution \(jN\) takes
\((jN)^2/4\) steps to reach \(T\), for \(j=1,\ldots,8\). On all eight
grids the terminal fields are sampled at the base-grid nodes. We
extrapolate at these nodes and evaluate the discrete \(L^2\) errors there,
subtracting the base-grid mean of the pressure error as in
\eqref{eq:high-order-errors} of the main article. The two-dimensional
base resolutions are \(16,24,32\), except for complementary TRT at
\(\nu=0.001\), which uses \(32,48,64\). The complete 256-bit ABC refinement sequences use base
resolutions \(8,12,16,24\). We check for positive density and finite
populations at each update. The reported density and scaled-momentum
extrema are taken at initialization and at \(T\).

Table~\ref{supp-tab:seven-cancellations} gives the manufactured-flow results at
both viscosities and the unforced-flow results at \(\nu=0.001\).
Table~\ref{supp-tab:high-order-16} lists the Taylor--Green and ABC errors
plotted in main Figure~\ref{fig:seven-cancellations} at \(\nu=0.1\),
together with their adjacent-grid orders.
\begin{table}[htbp]\centering\small
\caption{Terminal errors after seven Richardson cancellations with \(K=19\) and 256-bit evolution.
The terminal time is \(T=1/20\) for the two D2N5 flows and \(T=1/28\) for the D3N7 ABC flow.
Each base resolution \(N\) represents the eight grids \(N,2N,\ldots,8N\).
The rates \(q_u,q_p\) compare successive base resolutions within each flow, viscosity, and collision choice.
TRT denotes complementary TRT.}
\label{supp-tab:seven-cancellations}
\setlength{\tabcolsep}{4pt}
\begin{tabular}{@{}lrlrrrrr@{}}\toprule
Flow & \(\nu\) & Collision & Base \(N\) & \(E_u\) & \(q_u\) & \(E_p\) & \(q_p\)\\\midrule
Manufactured & 0.1 & SRT & 16 & \(1.126\times10^{-18}\) & -- & \(8.049\times10^{-17}\) & --\\
 & & & 24 & \(2.633\times10^{-21}\) & 14.942 & \(2.055\times10^{-20}\) & 20.404\\
 & & & 32 & \(1.614\times10^{-23}\) & 17.710 & \(1.243\times10^{-22}\) & 17.755\\
\addlinespace[2pt]
 & & TRT & 16 & \(2.133\times10^{-17}\) & -- & \(8.887\times10^{-16}\) & --\\
 & & & 24 & \(3.448\times10^{-20}\) & 15.852 & \(2.246\times10^{-19}\) & 20.428\\
 & & & 32 & \(2.337\times10^{-22}\) & 17.360 & \(1.323\times10^{-21}\) & 17.849\\
\addlinespace[2pt]
 & 0.001 & SRT & 16 & \(5.082\times10^{-17}\) & -- & \(5.292\times10^{-17}\) & --\\
 & & & 24 & \(5.939\times10^{-20}\) & 16.652 & \(6.705\times10^{-21}\) & 22.132\\
 & & & 32 & \(5.565\times10^{-22}\) & 16.234 & \(5.478\times10^{-23}\) & 16.711\\
\addlinespace[2pt]
 & & TRT & 32 & \(8.265\times10^{-14}\) & -- & \(5.255\times10^{-13}\) & --\\
 & & & 48 & \(1.461\times10^{-17}\) & 21.311 & \(3.407\times10^{-16}\) & 18.105\\
 & & & 64 & \(2.894\times10^{-20}\) & 21.636 & \(1.287\times10^{-18}\) & 19.392\\
\midrule
Taylor--Green & 0.001 & SRT & 16 & \(2.091\times10^{-17}\) & -- & \(3.441\times10^{-18}\) & --\\
 & & & 24 & \(1.930\times10^{-20}\) & 17.234 & \(3.083\times10^{-21}\) & 17.307\\
 & & & 32 & \(1.364\times10^{-22}\) & 17.215 & \(2.544\times10^{-23}\) & 16.676\\
\addlinespace[2pt]
 & & TRT & 32 & \(1.880\times10^{-12}\) & -- & \(1.821\times10^{-11}\) & --\\
 & & & 48 & \(3.038\times10^{-16}\) & 21.532 & \(1.202\times10^{-14}\) & 18.060\\
 & & & 64 & \(6.105\times10^{-19}\) & 21.587 & \(3.401\times10^{-17}\) & 20.397\\
\midrule
ABC & 0.001 & SRT & 8 & \(3.932\times10^{-20}\) & -- & \(6.177\times10^{-21}\) & --\\
 & & & 12 & \(3.121\times10^{-23}\) & 17.606 & \(3.681\times10^{-24}\) & 18.313\\
 & & & 16 & \(2.440\times10^{-25}\) & 16.864 & \(2.759\times10^{-26}\) & 17.010\\
 & & & 24 & \(3.106\times10^{-28}\) & 16.441 & \(1.516\times10^{-29}\) & 18.514\\
\addlinespace[2pt]
 & & TRT & 8 & \(1.265\times10^{-13}\) & -- & \(4.534\times10^{-14}\) & --\\
 & & & 12 & \(5.198\times10^{-17}\) & 19.230 & \(2.882\times10^{-17}\) & 18.154\\
 & & & 16 & \(1.761\times10^{-19}\) & 19.769 & \(1.673\times10^{-19}\) & 17.898\\
 & & & 24 & \(3.604\times10^{-23}\) & 20.950 & \(1.212\times10^{-22}\) & 17.833\\
\bottomrule\end{tabular}
\end{table}

\begin{table}[htbp]\centering\small
\caption{Velocity and pressure errors at \(T\) for \(K=19\), \(\nu=0.1\), and
seven cancellations on grids \(N,2N,\ldots,8N\). The rates \(q_u,q_p\)
compare adjacent base grids for each flow and model.}
\label{supp-tab:high-order-16}
\setlength{\tabcolsep}{3pt}
\begin{tabular}{@{}r*{4}{c}@{\hspace{1em}}*{4}{c}@{}}\toprule
 & \multicolumn{4}{c}{SRT} & \multicolumn{4}{c@{}}{Complementary TRT}\\
\cmidrule(lr){2-5}\cmidrule(l){6-9}
Base \(N\) & \(E_u\) & \(q_u\) & \(E_p\) & \(q_p\)
           & \(E_u\) & \(q_u\) & \(E_p\) & \(q_p\)\\\midrule
\multicolumn{9}{@{}l}{Taylor--Green (\(T=1/20\))}\\
16 & \(2.55\times10^{-20}\) & --    & \(2.59\times10^{-19}\) & --
   & \(2.40\times10^{-19}\) & --    & \(6.34\times10^{-19}\) & --\\
24 & \(3.20\times10^{-23}\) & 16.47 & \(2.82\times10^{-22}\) & 16.83
   & \(2.48\times10^{-22}\) & 16.95 & \(6.47\times10^{-22}\) & 16.99\\
32 & \(3.00\times10^{-25}\) & 16.23 & \(2.66\times10^{-24}\) & 16.21
   & \(2.18\times10^{-24}\) & 16.47 & \(5.73\times10^{-24}\) & 16.43\\
\midrule
\multicolumn{9}{@{}l}{ABC (\(T=1/28\))}\\
 8 & \(2.94\times10^{-21}\) & --    & \(3.26\times10^{-21}\) & --
   & \(3.87\times10^{-20}\) & --    & \(1.30\times10^{-19}\) & --\\
12 & \(1.97\times10^{-24}\) & 18.02 & \(9.11\times10^{-25}\) & 20.18
   & \(3.56\times10^{-23}\) & 17.24 & \(1.33\times10^{-22}\) & 16.98\\
16 & \(2.25\times10^{-26}\) & 15.55 & \(1.24\times10^{-26}\) & 14.94
   & \(2.91\times10^{-25}\) & 16.70 & \(1.42\times10^{-24}\) & 15.78\\
24 & \(3.58\times10^{-29}\) & 15.89 & \(8.42\times10^{-30}\) & 17.99
   & \(3.97\times10^{-28}\) & 16.27 & \(1.95\times10^{-27}\) & 16.24\\
\bottomrule\end{tabular}
\end{table}

For each parameter set and base resolution, we compute the velocity and
pressure errors for \(r=0,\ldots,7\) whenever all \(r+1\) required grids
are available. Table~\ref{tab:taylor-green-orders} in the main article
gives the observed orders for velocity at \(T\) for the Taylor--Green
vortex with SRT at \(\nu=0.1\).
For the same flow with complementary TRT at \(\nu=0.001\), increasing
\(r\) from three to seven raises the target order from eight to sixteen.
Yet the observed orders for velocity on the same pair of base grids
(\(N=48,64\)) are nearly identical, \(21.572\) at \(r=3\) and
\(21.587\) at \(r=7\). These two resolutions do not distinguish
the predicted rates.

\paragraph{Sensitivity to arithmetic precision}
For the eight grids \(N,2N,\ldots,8N\), the Richardson weights satisfy
\(\sum_{j=0}^{7}|w_j|\simeq119.03\). Keeping the initial coefficients
fixed, we repeated sampling, evolution, and recovery at 384 bits for
both D2N5 flows with SRT at both viscosities and with complementary
TRT at \(\nu=0.1\). We applied the eight weights to the differences
between the stored 256- and 384-bit fields and took discrete \(L^2\)
norms on the base grid, removing the spatial mean from the pressure
difference. For all 18 complete sets of eight D2N5 grids these norms
were below \(8\times10^{-50}E_u(N)\) for velocity and
\(8\times10^{-50}E_p(N)\) for pressure, with \(E_u,E_p\) evaluated at
256 bits. For each of the four ABC parameter sets we repeated the
evolution at 384 bits only on the individual grids \(N=8,12,16\).

In a separate check, we used the stored final fields from the 256-bit runs
and the complete 384-bit D2N5 repeats. With these fields fixed, we
recomputed only the extrapolations and error norms for \(r=0,\ldots,7\)
at 512-bit precision.
The relative change in each recorded error was below \(6.6\times10^{-49}\).
\FloatBarrier

\section{Verification of the nonlinear acoustic error}
\label{supp-sec:diagnostic-details}
For the stationary pressure and force in
\eqref{eq:equilibrium-acoustic-data} of the main article, the D2N5
moments depend only on \(x_1\), and the transverse momentum vanishes.
We therefore advance the exact reduced nonlinear recurrence
\eqref{eq:equilibrium-acoustic-recurrence}, with \(a=\alpha=1/5\),
\(\nu=1\), and \(s_+=s_-=1\). The initial populations are the equilibria
of the exact physical fields. Binary64 calculations at
\(N=16,32,64,128,256,512\) reach \(T=1/20\). The density exceeds
\(1/2\) at every time level.

\begin{figure}[htbp]
\centering
\includegraphics{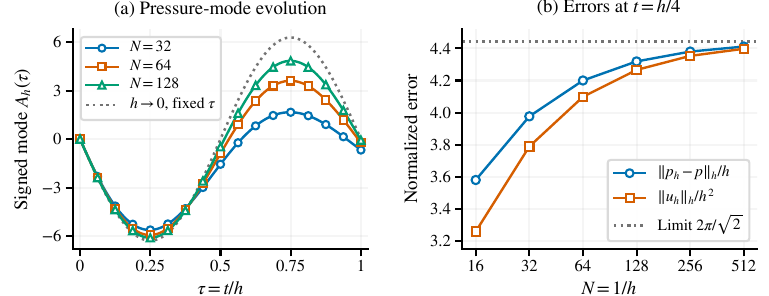}
\caption{Acoustic errors after equilibrium initialization. The left panel plots \((\tau_n,A_h^n)\) from \eqref{supp-eq:acoustic-mode-observable}. The right panel shows the pressure and velocity error norms at \(t_n=h/4\), divided by \(h\) and \(h^2\), respectively. Markers give the nonlinear numerical values. The colored solid curves use the velocity and pressure recovered from the exact solution of the discrete linearized recurrence. The gray dotted curves show \(-2\pi\sin(2\pi\tau)\) (left) and \(2\pi/\sqrt2\) (right). Only selected time levels are marked on the left. Lines connect the reference values at the sampled times or resolutions.}
\label{supp-fig:revision-acoustic}
\end{figure}

Let \(\tau_n=t_n/h\) denote fast time and \(A_h^n\) the scaled cosine
coefficient of the pressure error. With \(\mean{\cdot}_h\) denoting the
grid mean, set
\begin{equation}\label{supp-eq:acoustic-mode-observable}
 \tau_n=t_n/h,\qquad
 A_h^n=2h^{-1}\mean{(p_h^n-\Id_h\pressure)\Id_h\cos(kx_1)}_h,\qquad k=2\pi.
\end{equation}
As \(h\to0\) along time levels with \(t_n/h\to\tau\), the predicted limit
of \(A_h^n\) is \(-2\pi\sin(2\pi\tau)\). The left panel of
Figure~\ref{supp-fig:revision-acoustic} compares the coefficient from
the nonlinear recurrence with both this limit and the corresponding
coefficient from the discrete linearized recurrence.

At \(t_n=h/4\), the pressure error norm divided by \(h\) increases
from \(3.580\) to \(4.411\), and the velocity error norm divided by
\(h^2\) from \(3.259\) to \(4.398\). Both sequences are consistent with convergence to
\(2\pi/\sqrt2\simeq4.443\), as predicted by main
Proposition~\ref{prop:equilibrium-acoustic-sharpness}.

Subtracting the damped profiles in main
\eqref{eq:equilibrium-acoustic-pressure}--\eqref{eq:equilibrium-acoustic-velocity}
gives pressure and velocity remainders. On each grid we take the
discrete norm at every time level, including initialization, and then
take the maximum over time. Over the six grids the pressure maxima
divided by \(h^2\) range from \(27.23\) to \(45.71\), and the velocity
maxima divided by \(h^3\) range from \(18.95\) to \(23.11\), in
agreement with the predicted powers on these grids.
\FloatBarrier

\section{Separate moment and kinetic initialization errors}
\label{supp-sec:auxiliary-initialization}
We separate the effects of the initial moment and kinetic errors.
The main convergence and extrapolation results do not require this estimate.

\label{supp-sec:smooth-initial-budget}\label{supp-sec:initial-kinetic-budget}
Assume the smoothness and fixed-parameter hypotheses of
Theorem~\ref{thm:finite} in the main article. Take the comparison
polynomial \eqref{eq:comparison-family} of degree \(L\ge5\) and the
operators \(\mathcal P,\mathcal Q,\mathcal D_{\rm kin}\) of
Section~\ref{sec:splus-dissipation}. Set
\(\bm e^0=\bm f^0-\widehat{\bm f}_L(0)\) and
\(\bm k^0=\mathcal Q\bm e^0\). Suppose we obtain this zero-moment
kinetic perturbation by sampling a periodic field of \(W^{1,\infty}\)
norm \(O(h^s)\). Under the conditions below, its contribution to
the moment error is \(O(h^{s+1})\).
The extra factor of \(h\) comes from taking the difference between
the field and its lattice translate.

Since \(\mathcal D_{\rm kin}^n\bm k^0\) has zero moment, the proof of
Theorem~\ref{thm:equilibrium-initialization} in the main article
gives, for \(t_n\le T\) up to and including the first step at which the
numerical moments leave the admissible set of Theorem~\ref{thm:stability},
\begin{equation}\label{supp-eq:initial-kinetic-budget}
 \varepsilon_h=\|\mathcal P\bm e^0\|_h+h^{L-1}
 +\sum_{j\ge0}\|(\Id-\mathcal T_h)\mathcal D_{\rm kin}^{j+1}\bm k^0\|_h,\qquad
 \|\bm f^n-\widehat{\bm f}_L(t_n)-\mathcal D_{\rm kin}^n\bm k^0\|_h
 \le C_T\varepsilon_h .
\end{equation}
The remaining initial difference is \(\mathcal P\bm e^0\).
At step \(n\) the additional residual is
\((\Id-\mathcal T_h)\mathcal D_{\rm kin}^{n+1}\bm k^0\). Its norm is
the term with \(j=n\) in the sum. Since \(|1-s_\pm|<1\), these terms
are bounded by a convergent geometric series.

Let \(r\) and \(s\) denote the orders of the initial moment and
kinetic errors, respectively. Suppose that \(\|\mathcal M\bm e^0\|_h=O(h^r)\)
and \(\bm k^0=\Id_h\bm k_h\), where \(\bm k_h\) is a periodic field with
\(\|\bm k_h\|_{W^{1,\infty}}=O(h^s)\). Then
\(\varepsilon_h=O(h^\beta)\), where \(\beta=\min\{r,s+1,L-1\}\).
For arbitrary grid-scale kinetic perturbations, the gain of one
power of \(h\) need not hold.

If \(\beta>1+d/2\), the inverse inequality gives a pointwise moment
error \(O(h^{\beta-d/2})=o(h)\). The numerical moments thus remain
admissible up to \(T\) for sufficiently small \(h\). Since the subtracted
kinetic term has zero moment, the velocity and pressure errors relative
to the comparison fields are \(O(h^{\beta-1})\) and \(O(h^{\beta-2})\).
Thus an \(O_h(h^4)\) mismatch from \(\widehat{\bm f}_5(0)\),
including degree-three preparation, suffices for second-order accuracy
of both fields.
\section{A single initial family for all finite orders}
\label{supp-sec:asymptotic-family}
In Theorem~\ref{thm:finite} we choose the initial polynomial after fixing
the desired order. Here we construct one family of initial data, indexed
by \(h\), that satisfies the initial error condition for every fixed order.
The constants and the threshold for \(h\) may still depend on the order.
Let \(F_{[k]}(0)\), \(k\ge0\), be a sequence of smooth periodic population
coefficient fields. For the application to the theorem we take
\(F_{[k]}(0)=\bm f_{[k]}(0)\) from the compatible hierarchy.

\begin{proposition}[One initial family for all finite orders]
\label{supp-prop:abstract-borel}\label{supp-sec:common-initial-family}
For smooth periodic coefficients \(F_{[k]}(0)\), there is one family
\(\widetilde F_h^0\), sampled as \(F_h^0=\Id_h\widetilde F_h^0\), with
\begin{equation}\label{supp-eq:abstract-borel}
 \left\|\widetilde F_h^0-\sum_{k=0}^Kh^kF_{[k]}(0)\right\|_{C^r}
 \le C_{K,r}h^{K+1}
\end{equation}
for every fixed pair of nonnegative integers \(K,r\) and all
sufficiently small \(h>0\). For the compatible coefficients of
Proposition~\ref{prop:hierarchy} and the fixed parameters of
Theorem~\ref{thm:finite}, the sampled family satisfies the initial-data
hypothesis of that theorem for every fixed order.
\end{proposition}
In \eqref{supp-eq:abstract-borel}, both the constant and the threshold
for \(h\) may depend on \(K\) and \(r\). The number of nonzero terms
in the cutoff sum may grow as \(h\to0\). The formal series without
the cutoffs need not converge.

\begin{proof}
Choose a smooth cutoff \(0\le\chi\le1\), equal to one on
\([-1/2,1/2]\) and zero outside \([-1,1]\), and
\(\varepsilon_k\downarrow0\) with
\(\varepsilon_k\le2^{-k}\) and
\(\varepsilon_k\|F_{[k]}(0)\|_{C^k}\le2^{-k}\). Set
\[
 \widetilde F_h^0=F_{[0]}(0)+
          \sum_{k\ge1}\chi(h/\varepsilon_k)h^kF_{[k]}(0).
\]
The sum is finite for each \(h>0\). Fix \(K,r\). For sufficiently small
\(h\), the cutoffs equal one through degree \(K\), so these terms cancel
exactly in the remainder. For \(k\ge\max\{r,K+2\}\), each nonzero term
has \(h\le\varepsilon_k\) and its \(C^r\) norm is bounded by
\(h^{K+1}\varepsilon_k\|F_{[k]}(0)\|_{C^k}\le2^{-k}h^{K+1}\).
The finitely many remaining terms have \(k\ge K+1\) and together are
\(O(h^{K+1})\) in \(C^r\). Sampling on \(\Lambda_h\) transfers the
\(C^0\) bound to the discrete \(L^2\) norm. For fixed \(m\), take
\(K=2m+3\) and \(L=2m+5\). The sampled remainder and the finite sum of
degrees \(K+1,\ldots,L\) give
\(F_h^0-\widehat{\bm f}_L(0)=O_h(h^{2m+4})\). Main
Theorem~\ref{thm:finite} therefore applies separately at each order,
with its order-dependent constants and mesh threshold.
\end{proof}

\end{document}